\documentclass[11pt]{article}
\usepackage{amsfonts, amsmath, amssymb, amscd, amsthm, color, graphicx, mathrsfs, mathabx, wasysym, setspace, mdwlist, calc,float}
\usepackage{setspace}
\usepackage{hyperref}
\usepackage{url}

\usepackage{tikz-cd} 
\usepackage{tocloft}
\usepackage{xcolor}

\usepackage{hyperref}
\hypersetup{linktocpage}

\hypersetup{colorlinks,
    linkcolor={red!50!black},
    citecolor={blue!80!black},
    urlcolor={blue!80!black}}
\usepackage{float}

\usepackage{comment}

\newcommand{\NN}{\mathbb{N}}
\newcommand{\ZZ}{\mathbb{Z}}

\newcommand{\RR}{\mathbb{R}}

\newcommand{\NNo}{\mathbb{N}\cup\{0\}}

\newcommand{\inj}{\hookrightarrow}

\newcommand{\act}{\curvearrowright}

\newtheorem{thm}{Theorem}[section]
\newtheorem{cor}[thm]{Corollary}
\newtheorem{lem}[thm]{Lemma}
\newtheorem{prop}[thm]{Proposition}

\theoremstyle{definition}
\newtheorem{defn}[thm]{Definition}

\theoremstyle{remark}
\newtheorem{rem}[thm]{Remark}

\newtheorem{claim}[thm]{Claim}

\newcommand{\lk}{\mathrm{Lk}}
\newcommand{\st}{\mathrm{St}}
\newcommand{\diam}{\mathrm{diam}}

\newcommand{\N}{\mathcal{N}}

\renewcommand{\P}{\mathcal{P}}

\begin{document}

\title{7-located 5-systolic groups are biautomatic}

\author{Koichi Oyakawa}
\date{}

\maketitle

\vspace{-10mm}

\begin{abstract}
    We prove that every group acting geometrically on a 7-located 5-systolic simplicial complex is biautomatic. This generalizes biautomaticity of systolic groups by Januszkiewicz-\'Swi\c atkowski.
\end{abstract}

\section{Introduction}\label{sec:Introduction}

Combinatorial nonpositive curvture refers to combinatorial, often local, conditions on combinatorial objects such as simplical complexes and cube complexes that capture certain aspects of nonpositive curvature of Riemannian manifolds or more generally of geodesic metric spaces. This notion has many similar consequences to the classical nonpositive curvature and also helps studying manifolds by triangulation and cubulation. On the other hand, it is an independent notion from the classical nonpositive curvature, neither implying the other. Moreover, it provides examples with new and exotic properties that are not observed in the classical nonpositive curvature.

In their seminal work, Januszkiewicz-\'Swi\c atkowski \cite{JS06} and Haglund \cite{Hag03} introduced the notion of 
$k$-systolicity of simplicial complexes with $k\in\NN$ (see Definition \ref{def:systolic}) and discovered their various geometric properties resembling the classical nonpositive curvature. They proved that finite dimensional 6-systolic (often called systolic omitting 6) complexes are contractible and 7-systolic complexes are hyperbolic. Among many others, Januszkiewicz-\'Swi\c atkowski also proved in \cite{JS06} that 6-systolic groups are biautomatic. (Here, it must also be mentioned that the same condition as the 1-skeletons of 6-systolic complexes was already introduced under the name of bridged graphs in \cite{SC83,FJ87}, which was characterized by Chepoi \cite{Che00}, and was studied from graph theoretic perspective.) These results are often called local-to-global phenomena as local conditions (e.g. systolicity) imply global geometric properties (e.g. contractibility, hyperbolicity, biautomaticity). After their work, many people intensively studied 6-systolic complexes and 6-systolic groups, seeking more of their nonpositive curvature like behaviors, and there are numerous work that cannot all be listed here.

However, 6-systolicity has many 2-dimensional features in the sense that 6-systolic groups cannot contain the fundamental group of any closed nonpositively curved Riemannian manifold of dimension greater than 2 \cite{JS07}. (Here, another 2-dimensional notion called $S^2FRC$ plays a role \cite[Theorem D]{JS07}.) Therefore, it is of great interest to find higher dimensional generalizations of 6-systolicity. To handle this, in \cite{Osa15} Osajda weakened 6-systolicity to 5-systolicity and introduced the notion of $m$-location of simplicial complexes with $m \in \NN$ (see Definition \ref{def:m-location}). Osajda proved that 8-located 5-systolic complexes are hyperbolic, providing a new proof of a Thurston's problem on $5/6^*$-triangulation of 3-manifolds, and expected other nonpositive curvature like properties should hold for 7-located 5-systolicity \cite[Section 5.4]{Osa15}.

Therefore, 7-located 5-systolicity is an important candidate of the higher dimensional generalizations. Known examples of 7-located 5-systolic simplicial complexes include 6-systolic complexes, weakly systolic complexes, the universal covers of $5/6^*$-triangulation of 3-manifolds, the triangulation of the hyperbolic space $\mathbf{H}^4$ whose symmetry group is the Coxeter group with Coxeter diagram being the linear graph of length 4 with consecutive labels 5333, and thickenings of CAT(0) cube complexes whose links don't contain induced 4-cycles. Importantly, the example of the Coxeter group acting on $\mathbf{H}^4$ is in a striking contrast to the Januszkiewicz-\'Swi\c atkowski's result \cite{JS07} above that prevents such an action for 6-systolic groups.

There is something fundamentally different between 6-systolicity and 7-located 5-systolicity. As 6-systolicity implies nonpositive curvature everywhere in a way analogous to Riemanian geometry, it is a pointwise curvature bound in a combinatorial sense. However, 7-located 5-systolicity does not require nonpositive curvature at each vertex. It allows some positive curvature, but then it requires positive curvature to be balanced out by surrounding negative curvature, so in average it is nonpositively curved. This is much harder to handle compared to the 6-sytolic situation.

Furthermore, many properties known for 6-systolicity are still unknown for this candidate except few recent results on quadratic isoperimetric function by Hoda-Lazar \cite{HL25} and contractibility by Goldman-Przytycki \cite{GP25}.  

This paper fills in the large gap here and advances the study of 7-located 5-systolicity, which results in a strong form of local-to-global phenomenon in Theorem \ref{thm:intro main} below. 

\begin{thm}\label{thm:intro main}
    Every group that acts geometrically on a 7-located 5-systolic simplicial complex is biautomatic.
\end{thm}

Biautomaticity is a property of finitely generated groups. It was introduced by Epstein-Cannon-Holt-Levy-Paterson-Thurston in the quest to understand 3-manifold groups by computational methods in the early stage of geometric group theory \cite{ECHLPT92}. Roughly speaking, a group is biautomatic if we can find an algorithm that produces canonical words for every group element and these canonical words are stable under perturbation of group elements by left and right multiplication i.e. fellow traveling property. Note that biautomaticity is a much stronger notion than just having fellow traveling words since all of these words must be produced by finite data that is independent of group elements.

Theorem \ref{thm:intro main} vastly expands the known properties of 7-located 5-systolic groups as in Corollary \ref{cor:intro main} below. It is an independent matter to construct natural examples of 7-located 5-systolic groups. I believe many interesting groups fit in this class, and it is work in progress. In particular, it will be interesting to investigate which 3-manifolds admit 7-located locally 5-large triangulation as it will have application to biautomaticity of 3-manifold groups. Note that Przytycki-\'Swi\c atkowski proved that any polyhedron of dimension $\le 3$ admits a 5-large triangulation \cite{PS09}.

\begin{cor}\label{cor:intro main}
    Let $G$ be a group acting geometrically on a 7-located 5-systolic simplicial complex. Then, $G$ satisfies all of the following.
    \begin{itemize}
        \item[(1)]
        For every $k \in \NN$, the $k$-th Dehn (a.k.a. isoperimetric) function has a Euclidean upper bound.  In particular, $G$ has at most quadratic Dehn function.
        \item[(2)]
        Every asymptotic cone of $G$ is contractible.
        \item[(3)]
        Banach strong Novikov conjecture holds for $G$.
        \item[(4)]
        $G$ has a solvable conjugacy problem.
        \item[(5)]
        $G$ doesn't contain the Baumslag-Solitar group $BS(1,2)$.
        \item[(6)]
        The centralizer of every finitely generated subgroup of $G$ is biautomatic and undistorted.
        \item[(7)]
        Every finitely generated abelian subgroup of $G$ is undistorted.
        \item[(8)] 
        Every polycyclic subgroup $G$ is virtually abelian.
        \item[(9)]
        The commensurator of every finitely generated abelian subgroup $H$ of $G$ centralizes a finite index subgroup of $H$.
    \end{itemize}
\end{cor}

Theorem \ref{thm:intro main} has another important application to biautomaticity of CAT(0) groups. It is a long standing open problem recorded in \cite[Question 43]{FHT11} whether every group acting geometrically on a CAT(0) piecewise Euclidean 2-complex is biautomatic. This problem is particularly interesting because Leary-Minasyan gave a negative answer in the 3-dimensional case \cite{LM21}. Inspired by Gersten-Short's work \cite{GS90}, Levitt-McCammond conjectured that every group acting geometrically on a CAT(0) triangle-square complex is biautomatic \cite{LM12}. Even this simplest case of 2-dimensional CAT(0) polyhedral complexes with more than one shape remains open. We get closer to this conjecture in Corollary \ref{cor:CAT(0) triangle-pentagon} below.

\begin{cor}\label{cor:CAT(0) triangle-pentagon}
    Every group that acts geometrically on a CAT(0) triangle-pentagon complex is biautomatic.
\end{cor}

\noindent\textbf{Main Challenges in the Proof.}
7-located 5-systolic complexes have a particular ill-behavior related to biautomaticity that is absent from previous situations of combinatorial nonpositive curvature. We introduce a new related combinatorial concept to handle this.

The underlying strategy to prove biautomaticity of groups acting geometrically on a space is to find canonical paths from one point to another in the space \cite{JS06,Swi06,CCG23,CCGHO25,OP25}. In the case of 6-systolic complexes \cite{JS06}, this was done by considering the projection of a simplex in a sphere around a 0-simplex onto the sphere around the same 0-simplex whose radius is smaller by 1. Such a projection is again a simplex, hence a sequence of simplices is obtained by repeating the projections. Moreover, the inclusion of two starting simplices results in the reverse inclusion of their projections, which is used in showing fellow traveling property of sequences of simplices. 

In the case of 7-located 5-systolic complexes, none of them are true. This ill-behavior is the source of difficulty in proving Theorem \ref{thm:intro main}. Instead, we will introduce the notion of nebulae, which are subcomplexes whose maximal simplices have non-empty intersection, and the nebular graph of a simplicial complex (see Section \ref{sec:Intersection of maximal simplices}). We then show that the projection of a simplex becomes a nebula and a sequence of nebulae defined by repeating the projection forms a path in the nebular graph. We also discover various regulating behaviors of 7-located 5-systolic complexes (see Section \ref{sec:Regulating behavior of 7-localted 5-systolic complexes} and Section \ref{sec:Geometry of 7-located 5-systolic simplicial complexes with coloring}) and use them to prove fellow traveling property of sequences of nebulae by identifying finitely many patterns of the configurations of nebulae that transition from one to another as we repeat projections. These regulating behaviors will be useful for future studies of 7-located 5-systolic complexes.

This paper is organized as follows. In Section \ref{sec:Preliminaries}, we explain preliminary definitions and known results that are used in this paper. In Section \ref{sec:Regulating behavior of 7-localted 5-systolic complexes} and Section \ref{sec:Geometry of 7-located 5-systolic simplicial complexes with coloring}, we prove various regulating behaviors of 7-located 5-systolic simplicial complexes. In Section \ref{sec:Intersection of maximal simplices}, we introduce nebulae and nebular graphs, study their basic properties, and prove that the projection of a simplex is a nebula. In Section \ref{sec:Local recognizability}, we show that our sequence of nebulae is locally recognizable. This is used to construct a finite automaton for biautomaticity. In Section \ref{sec:Fellow traveling property I: forward direction}, we prove fellow traveling property of nebular paths in the forward direction. In Section \ref{sec:Fellow traveling property II: backward direction}, we prove fellow traveling property of nebular paths in the backward direction. In Section \ref{sec:proof of main theorem}, we prove Theorem \ref{thm:intro main} and its corollaries.

\noindent\textbf{Acknowledgment.}
I would like to thank Piotr Przytycki for introducing this topic to me, sharing his ideas, and many helpful discussions. I would also like to thank Jingyin Huang for pointing out Corollary \ref{cor:CAT(0) triangle-pentagon} and for many helpful comments on an earlier draft that greatly improved the exposition of this paper. No AI was used for proving any results in this paper nor for writing this paper.

\section{Preliminaries}\label{sec:Preliminaries}

In this section, we introduce preliminary definitions and known results that are used in this paper. We start by defining basic terminologies and notations.

\begin{defn}
    Let $(X,d_X)$ be a metric space. For $A\subset X$, we define $\diam_X(A)$ by $\diam_X(A) = \sup\{d_X(x,y) \mid x,y \in A\}$. For $A,B \subset X$, we define $d_X(A,B)$ by $d_X(A,B) = \inf\{d_X(x,y) \mid x \in A, y \in B\}$.
\end{defn}

\begin{defn}
    Let $G$ be a graph. We denote by $X^{(0)}$ the vertex set of $X$. For a path $p$ in $X$. we denote by $p_-$ the initial vertex of $p$ and by $p_+$ the terminal vertex of $p$. We denote by $|p|$ the length of $p$. When $X$ is connected, we denote its graph metric by $d_X$, where every edge has length 1.
\end{defn}

\begin{rem}
When we say a graph, we allow loops and multiple edges. When we say a path in a graph, we always mean a combinatorial path. 
\end{rem}

\begin{defn}
    A simplicial complex $X$ is \emph{finite dimensional} if there exists $D \in \NN$ such that every simplex in $X$ has dimension $\le D$. Let $X$ be a connected simplicial complex. For $n \in \NNo$, we denote by $X^{(n)}$ the set of all $n$-simplices of $X$. We denote by $d_X$ the metric on $X^{(0)}$ defined by the 1-skeleton of $X$. For $o \in X^{(0)}$ and $n \in \NNo$, we define $S_n(o)$ by
    \begin{align*}
        S_n(o)= \{x \in X^{(0)} \mid d_X(x,o)=n\}.
    \end{align*}
    For $A \subset X^{(0)}$ and $n \in \NNo$, define $\N_n(A)$ and $\lk_X(A)$ by
    \begin{align*}
        \N_n (A) &= \{x \in X^{(0)} \mid \exists\,y \in A,\, d_X(x,y) \le n\},\\
        \lk_X(A) &= \{x \in X^{(0)} \mid \forall\,y \in A,\, d_X(x,y)=1\}.
    \end{align*}
\end{defn}

When a simplex $\sigma$ in $X$ satisfies $\sigma^{(0)} \subset S_n(o), \N_n (A), \lk_X(A)$, we denote $\sigma \subset S_n(o), \N_n (A), \lk_X(A)$ by abuse of notation. The notation $\lk_X(A)$ is consistent with the definition of links in Definition \ref{def:prelim of systolicity} below.

The condition of finite dimension of a simplicial complex will be used in the form that there does not exist an infinite subset of vertices that are pairwise adjacent.

\subsection{Systolicity}\label{subsec:Systolicity}

In this section, we define systolicity and its related notions. We follow definitions in \cite{JS06}. See \cite[Definition 1.1, Fact 1.2]{JS06} for details. Note that 1-skeleton of a simplicial complex is a graph.

\begin{defn}\label{def:prelim of systolicity}
    Let $X$ be a simplicial complex. A subcomplex $Y$ in $X$ is \emph{full in} $X$ if for any simplex $\sigma$ in $X$ with $\sigma^{(0)} \subset Y$, we have $\sigma \subset Y$. A subgraph $\Gamma$ of $X$ is \emph{induced in} $X$ if for any $x,y
    \in \Gamma^{(0)}$, we have $d_X(x,y)=1 \iff d_\Gamma(x,y)=1$. A $k$-\emph{cycle} in $X$, where $k \in \NN$ with $k \ge 3$, is a subgraph of $X$ isomorphic to the Cayley graph $\Gamma_k$ of $\ZZ/k\ZZ$ with respect to $1 \in \ZZ/k\ZZ$. When we don't specify $k$, we say a \emph{cycle}, omitting $k$. Let $\sigma$ be a simplex in $X$. The \emph{star} of $\sigma$ in $X$, denoted by $\st_X(\sigma)$, is a subcomplex of $X$ consisting of all the simplices in $X$ containing $\sigma$. The \emph{link} of $\sigma$ in $X$, denoted by $\lk_X(\sigma)$, is a subcomplex of $X$ consisting of all the simplices in $X$ that are disjoint from $\sigma$ and that together with $\sigma$ span a simplex in $X$.
\end{defn}

\begin{rem}
    The star $\st_X(\sigma)$ is spanned by $\sigma$ and $\lk_X(\sigma)$.
\end{rem}

\begin{rem}
Note that the notions of full cycles and induces cycles are different. Indeed, every $3$-cycle in $X$ is induced in $X$, but a $3$-cycle is full in $X$ if and only if it doesn't span a 2-simplex in $X$.
\end{rem}

\begin{defn}\label{def:systolic}
    A simplicial complex $X$ is \emph{flag} if any finite set of vertices that are pairwise connected by edges spans a simplex in $X$. Let $k \in \NN$ with $k \ge 4$. A simplicial complex $X$ is \emph{$k$-large} if $X$ is flag and for any induced cycle $\gamma$ in $X$ with $|\gamma| \ge 4$, we have $|\gamma| \ge k$. A simplicial complex $X$ is \emph{locally $k$-large} if the star of every non-empty simplex of $X$ is $k$-large. A simplicial complex $X$ is \emph{$k$-systolic} if $X$ is connected, simply connected, and locally $k$-large.
\end{defn}

\begin{rem}
    As in \cite{JS06}, we use convention that a simplicial complex is connected when its 1-skeleton is connected and it is simply connected when its 2-skeleton is simply connected.
\end{rem}

\begin{lem}\label{lem:locally k-large}
    Let $X$ be a flag simplicial complex and let $k \in \NN$ with $k \ge 4$. Then, $X$ is locally $k$-large if and only if for any 0-simplex $v$ in $X$ and any induced cycle $\gamma$ in $X$ with $|\gamma|\ge4$ and $\gamma \subset \lk_X(v)$, we have $|\gamma| \ge k$.
\end{lem}

\begin{proof}
    The `only if' direction is trivial. We will prove the `if' direction. Let $\sigma$ be a non-empty simplex in $X$. Since $X$ is flag, the star $\st_X(\sigma)$ is full in $X$ and flag. Let $\gamma$ be an induced cycle in $\st_X(\sigma)$ with $|\gamma|\ge4$. Since $\gamma$ is induced in $\st_X(\sigma)$ and $|\gamma| \ge 4$ is assumed, we have $\gamma^{(0)} \cap
    \sigma^{(0)} = \emptyset$, hence $\gamma \subset \lk_X(\sigma)$. Since $\st_X(\sigma)$ is full in $X$, $\gamma$ is induced in $X$. Fix $v \in \sigma^{(0)}$, then we have $\gamma \subset \lk_X(\sigma) \subset \lk_X(v)$, hence $|\gamma| \ge k$.
\end{proof}

In \cite{GP25}, simplicial complexes are assumed to be flag and the latter condition in Lemma \ref{lem:locally k-large} is used as a definition of local $k$-largeness. We verify in Corollary \ref{cor:equiv condition of 7-loc 5-sys} that by combining with 7-location, flagness follows and the definitions in \cite{JS06} and \cite{GP25} coincide.

By Lemma \ref{lem:locally k-large}, we can see that for flag simplicial complexes, 5-systolicity is the weakest systolicity condition, because 4-systolicity is true for every flag simplicial complex.

\subsection{Location}\label{subsec:Location}

In this section, we define location and its related notions.

\begin{defn}\label{def:dwheel}
    Let $X$ be a simplicial complex. Let $k,\ell \in \NN$ with $k,\ell \ge 4$. A \emph{$k$-wheel} in $X$ is an induced subgraph of $X$ consisting of $v \in X^{(0)}$ and an induced $k$-cycle $\gamma=(x_0,\cdots,x_{k-1})$ in $X$ with $\gamma \subset \lk_X(v)$. We denote this $k$-wheel by $(v;x_0,\cdots,x_{k-1})$. A \emph{$(k,\ell)$-dwheel} $W$ in $X$, denoted by $(W_0,W_1)$, is a pair of a $k$-wheel $W_0=(v;x_0,\cdots,x_{k-1})$ and a $\ell$-wheel $W_1=(w;y_0,\cdots,y_{\ell-1})$ such that $v=y_0$, $w=x_0$, $x_{k-1}=y_{\ell-1}$ and $d_X(x_1,y_1) \le 1$. The dwheel $W$ is called \emph{planar} when $d_X(x_1,y_1)=0$ (i.e. $x_1=y_1$) and \emph{non-planar} when $d_X(x_1,y_1)=1$. The \emph{boundary of} $W$, denoted by $\partial W$, is the cycle $(x_1,\cdots,x_{k-1},y_{\ell-2},\cdots,y_2)$ when $W$ is planar and the cycle $(x_1,\cdots,x_{k-1},y_{\ell-2},\cdots,y_1)$ when $W$ is non-planar.
\end{defn}

\begin{rem}\label{rem:def of dwheel}
    We emphasize that in the definition of dwheels above, we don't require $W_0 \cup W_1$ to be induced in $X$. Therefore, vertices in different wheels (e.g. $x_2$ and $y_2$) can be connected by an edge in $X$. This was not explicitly stated in previous literature, but essential because when we apply $m$-location to a disk diagram and reduce the number of triangles in the diagram, there is no way to guarantee that a pair of wheels in the diagram is induced. This argument allows us to put a condition on the valency of internal vertices in a minimal disk diagram of $m$-located complexes.
\end{rem}

\begin{figure}[htbp]

\begin{minipage}[c]{0.5\hsize}
\begin{center}
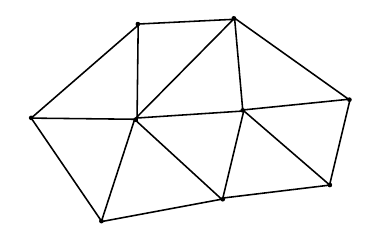
 \caption{planar (6,5)-dwheel} 
 \label{Fig:planardwheel}
\end{center}
\end{minipage} 
\hfill 
\begin{minipage}[c]{0.5\hsize}
\begin{center}
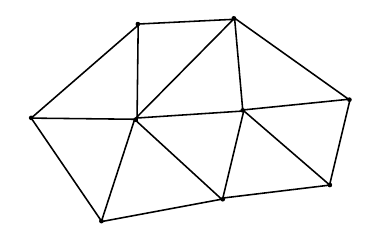
 \caption{non-planar (5,5)-dwheel}
 \label{Fig:nonplanardwheel}
\end{center}
\end{minipage} 
\end{figure}

\begin{defn}\label{def:m-location}
    A simplical complex $X$ is \emph{$m$-located}, where $m\in\NN$, if for any dwheel $W=(W_0,W_1)$ with $|\partial W| \le m$, there exists $z \in X^{(0)}$ such that $W_0 \cup W_1 \subset \lk_X(z)$.
\end{defn}

\begin{rem}
    In \cite{Osa15}, the condition $W_0 \cup W_1 \subset \st_X(z)$ was assumed instead of $W_0 \cup W_1 \subset \lk_X(z)$ as above. Since the cycles in the wheels $W_0$ and $W_1$ in $W=(W_0,W_1)$ are induced in $X$, the condition $W_0 \cup W_1 \subset \st_X(z)$ implies $z \notin W_0^{(0)} \cup W_1^{(0)}$, hence $W_0 \cup W_1 \subset \lk_X(z)$.
\end{rem}

The notion of $m$-location was defined for flag simplicial complexes in previous literature. However, the condition of being flag is not essential, because we can define $m$-location by graph theoretic terms as in Definition \ref{def:m-location} and in flag simplicial complexes, their 1-skeleton completely determines higher dimensional simplices.

\begin{rem}
If $W=(W_0,W_1)$ is a $(k,\ell)$-dwheel, where $k \le \ell$, in a locally 5-large simplicial complex $X$ satisfying $|\partial W| \le 7$, then we have $(k,\ell) \in \{(5,5), (5,6)\}$. Moreover, when $(k,\ell)=(5,6)$, the dwheel $W$ must be planar.
\end{rem}

\begin{defn}
    Let $X$ be a simplicial complex. A \emph{disk diagram} $D$ is a simplicial map from a triangulation of a disk in $\RR^2$ to $X$. Let $\gamma$ be a loop in $X$. A \emph{minimal disk diagram for} $\gamma$ is a disk diagram $D$ with $\partial D = \gamma$ such that the number of 2-simplices is minimum among all disk diagrams whose boundary is $\gamma$.
\end{defn}

\begin{rem}
    If $D$ is minimal, then every 2-simplex in $D$ is mapped injectively.
\end{rem}

In \cite{GP25}, Proposition \ref{prop:Prop 3.2 GP25} was proved for flag simplicial complexes. However, the condition of being flag is used in the proof only for showing that if there is a triangle in the link of a 0-simplex, then it spans a 2-simplex. This actually follows from a weaker condition that stars are flag, which come from the definition of 5-systolicity.

\begin{prop}[{\cite[Proposition 3.2]{GP25}}]\label{prop:Prop 3.2 GP25}
    Let $X$ be a 7-located 5-systolic simplicial complex. Let $o \in X^{(0)}$, $n \in \NN$, and $v \in S_n(o)$. Let $\gamma_1, \gamma_2$ be geodesics in $X$ from $v$ to $o$ and let $D$ be a minimal disk diagram $\gamma_1 \gamma_2^{-1}$. Let $w_1 \in \gamma_1^{(0)}$ and $w_2 \in \gamma_2^{(0)}$ satisfy $d_X(v,w_1)=d_X(v,w_2)=1$ and $w_1 \neq w_2$. Then, either (i) or (ii) below holds.
    \begin{itemize}
        \item[(i)]
        $w_1$ and $w_2$ are connected by an edge in $D$ and there exists $x \in S_{n-2}(o)$ such that $(w_1,w_2,x)$ spans a 2-simplex in $D$.
        \item[(ii)] 
        There exist $w_{1.5} \in S_{n-1}(o)$ and $x_1, x_2 \in S_{n-2}(o)$ such that $(v,w_1,w_{1.5})$, $(v,w_2,w_{1.5})$, $(w_1,w_{1.5},x_1)$, and $(w_2,w_{1.5},x_2)$ span a 2-simplex in $D$.
    \end{itemize}
\end{prop}

Corollary \ref{cor:equiv condition of 7-loc 5-sys} follows from Proposition \ref{prop:Prop 3.2 GP25}. Therefore, we already know that complexes are flag in Proposition \ref{prop:Prop 4.7 GP25} below.

\begin{prop}[{\cite[Proposition 4.7]{GP25}}]\label{prop:Prop 4.7 GP25}
    Let $X$ be a 7-located 5-systolic simplicial complex. Let $o \in X^{(0)}$ and $n \in \NN$. For any simplex $\sigma \subset S_n(o)$, we have $S_{n-1}(o) \cap \lk_X(\sigma) \neq \emptyset$.
\end{prop}

\begin{lem}\label{lem:diam of proj is 2}
    Let $X$ be a 7-located 5-systolic simplicial complex. Let $o \in X^{(0)}$ and $n \in \NN$. For any simplex $\sigma \subset S_n(o)$, we have $\diam_{S_{n-1}(o) \cap \lk_X(\sigma)}(S_{n-1}(o) \cap \lk_X(\sigma)) \le 2$.
\end{lem}

\begin{proof}
    This follows from \cite[Corollary 4.6]{GP25} and \cite[Lemma 4.8]{GP25}.
\end{proof}

\begin{defn}
    We call a group $G$ \emph{7-located 5-systolic} if $G$ acts geometrically (i.e. properly discontinuously and cocompactly) on a 7-located 5-systolic simplicial complex.
\end{defn}

\subsection{Biautomaticity}\label{subsec:Biautomaticity}

In this section, we define biautomaticity and its related notions. We follow terminologies in \cite{Swi06}.

\begin{defn}
    An \emph{automaton} is a triple $(M,S_0,S_\Omega)$ where $M$ is a directed graph and $S_0,S_\Omega \subset M^{(0)}$. Vertices of $M$ are called \emph{states}. Vertices in $S_0$ and $S_\Omega$ are called \emph{start vertices} and \emph{accept vertices} respectively. We denote by $D_M$ the set of directed edges of $M$. An automaton $(M,S_0,S_\Omega)$ is called \emph{finite} if $M$ is a finite graph i.e. both the vertex set and edge set of $M$ are finite.
\end{defn}

\begin{defn}
    For a set $A$, we denote by $A^*$ the set of all finite words over $A$, including the empty word. The set $A$ is called an \emph{alphabet}. An \emph{automaton over} an alphabet $A$, denoted by $(M,A,S_0,S_\Omega)$, is an automaton $(M,S_0,S_\Omega)$ where each directed edge is labeled by an element in $A$. A word $w \in A^*$ is \emph{accepted by} $\mathscr{M}=(M,A,S_0,S_\Omega)$ if there exists a path $\gamma=(v_0,\cdots,v_n)$ in $M$, where $n \in \NN$ and $v_i \in M^{(0)}$, such that we have $v_0 \in S_0$, $v_n \in S_\Omega$, and $(v_{i-1},v_i) \in D_M$ for any $i \in \{1,\cdots,n\}$ and the label of $\gamma$ is $w$. We denote by $\mathcal{L}(\mathscr{M})$ the set of all accepted words by $\mathscr{M}$. For a finite alphabet $\Sigma$, a subset $L \subset \Sigma^*$ is called a \emph{regular language over} $A$ if there exists a finite automaton $\mathscr{M}$ over $\Sigma$ such that $L=\mathcal{L}(\mathscr{M})$.
\end{defn}

\begin{rem}
    The definition of regular languages has various versions such as defining by a deterministic finite automaton, having only one start vertex, and allowing $\varepsilon$-transitions. However, it is a well known fact that these definitions are all equivalent.
\end{rem}

\begin{defn}\label{def:biautomatic groups}
    Let $G$ be a group and $S$ be a generating set of $G$. The \emph{Cayley graph} of $G$ with respect to $S$, denoted by $\Gamma(G,S)$, is a labeled graph defined as follows. The vertex set of $\Gamma(G,S)$ is $G$. Two vertices $g,h \in G$ are connected by an edge if there exists $s \in S$ such that $h=gs$, and the edge from $g$ to $h$ is labeled by $s$. For $w \in S^*$, we denote by $\overline{w}$ the corresponding element in $G$. For $i \in \NN$ and $w=s_1\cdots s_n \in S^*$, where $n \in \NN$ and $s_i \in S$, we define $w(i) \in S^*$ by $w(i)=s_1\cdots s_i$ when $i \le n$ and by $w(i) = w$ when $i > n$. A finitely generated group $G$ is called \emph{biautomatic} if there exist a finite generating set $S$ of $G$ with $S=S^{-1}$, a regular language $L \subset S^*$ over $S$, and $K\ge 0$ that satisfy the three conditions (1) - (3) below.
    \begin{itemize}
        \item[(1)]
        For any $g \in G$, there exists $w \in L$ such that $g=\overline{w}$.
        \item[(2)]
        For any $w_1,w_2 \in L$ and $a \in S$ satisfying $\overline{w_1}=\overline{w_2a}$ and for any $i \in \NN$, we have $d_{\Gamma(G,S)}(\overline{w_1(i)}, \overline{w_2(i)}) \le K$.
        \item[(3)]
        For any $w_1,w_2 \in L$ and $a \in S$ satisfying $\overline{w_1}=\overline{aw_2}$ and for any $i \in \NN$, we have $d_{\Gamma(G,S)}(\overline{w_1(i)}, a \cdot \overline{w_2(i)}) \le K$.
    \end{itemize}
\end{defn}

\begin{defn}
    Let a group $G$ act on a graph $X$. An \emph{automaton over} $(G,X)$ is a quadruple $(M,m,S_0,S_\Omega)$ where $(M,S_0,S_\Omega)$ is an automaton such that $G$ acts on $M$ as graph automorphisms preserving the chosen orientations of edges, the sets $S_0$ and $S_\Omega$ are $G$-invariant, and $m \colon M \to X$ is a $G$-equivariant non-degenerate simplicial map. An automaton $\mathscr{M}$ over $(G,X)$ is called \emph{finite-to-one} if $|m^{-1}(x)|<\infty$ for any $x\in X^{(0)}$. We denote by $P_X$ the set of all finite paths of length $\ge0$ in $X$. A path $p \in P_X$ is \emph{accepted by} $\mathscr{M}=(M,m,S_0,S_\Omega)$ if there exists a path $\gamma=(v_0,\cdots,v_n)$ in $M$, where $n \in \NN$ and $v_i \in M^{(0)}$, such that we have $v_0 \in S_0$, $v_n \in S_\Omega$, and $(v_{i-1},v_i) \in D_M$ for any $i \in \{1,\cdots,n\}$ and we have $p=m \circ \gamma$. We denote by $\mathcal{P}(\mathscr{M})$ the set of all accepted paths by $\mathscr{M}$. A $G$-invariant subset $P \subset P_X$ is called a \emph{regular path system over} $(G,X)$ if there exists a finite-to-one automaton $\mathscr{M}$ over $(G,X)$ such that $P=\mathcal{P}(\mathscr{M})$. For a path $p=(v_0,\cdots,v_n) \in P_X$, where $n \in \NNo$ and $v_i \in X^{(0)}$, we define $p(j) \in X^{(0)}$ with $j \in \NNo$ by $p(j)=v_j$ when $j \le n$ and $p(j) = v_n (\,=p_+)$ when $j>n$.
\end{defn}

\begin{thm}[{\cite[Theorem 1.1]{Swi06}}]\label{thm:Thm1.1 Swi06}
    Let a group $G$ act on a connected graph $X$ properly discontinuously and cocompactly. Suppose that there exists a $G$-invariant regular path system $P \subset P_X$ over $(G,X)$, $v_0 \in X^{(0)}$, and $K \ge 0$ that satisfy the three conditions (1) - (3) below.
    \begin{itemize}
        \item[(1)]
        For any $p \in P$, $p_-,p_+ \in Gv_0$, and for any $x,y \in Gv_0$, there exists $q \in P$ such that $q_-=x$ and $q_+=y$. 
        \item[(2)]
        For any $p_1,p_2 \in P$ satisfying $p_{1-}=p_{2-}$ and for any $j \ge 0$, we have $d_X(p_1(j),p_2(j)) \le Kd_X(p_{1+}, p_{2+})+K$.
        \item[(3)] 
        For any $p_1,p_2 \in P$ satisfying $p_{1+}=p_{2+}$ and for any $j \ge 0$, we have $d_X(p_1(j),p_2(j)) \le Kd_X(p_{1-}, p_{2-})+K$.
    \end{itemize}
    Then, $G$ is biautomatic.
\end{thm}

\begin{rem}
    In Definition \ref{def:biautomatic groups}, groups satisfying the conditions (1) and (2) are called \emph{automatic} and \cite[Theorem 1.1]{Swi06} also proved that if the conditions (1) and (2) in Theorem \ref{thm:Thm1.1 Swi06} are satisfied, then $G$ is automatic.
\end{rem}

\section{Geometry of 7-located 5-systolic simplicial complexes}\label{sec:Regulating behavior of 7-localted 5-systolic complexes}

In this section, we prove various regulating properties of 7-located 5-systolic simplicial complexes. In particular, given two vertices of a complex, we study what geometry of the complex looks like when we go from one vertex to the other. Results in this section play a crucial role throughout the rest of this paper and might be useful for future study as well. We classify these results into three subsections based on how complicated the geometry is. Readers can skip this section first and come back when they become necessary in the proof of Theorem \ref{thm:intro main}.

\subsection{Basic properties}\label{subsec:Basic properties}

We start by showing basic properties. In particular, we give an equivalent simpler characterization of 7-located 5-systolic complexes in Corollary \ref{cor:equiv condition of 7-loc 5-sys}.

\begin{lem}\label{lem:7-loc 5-sys implies 5-large}
    Let $X$ be a 7-located 5-systolic simplicial complex. Then, $X$ is 5-large. In particular, $X$ is flag.
\end{lem}

\begin{proof}
    First, we prove that $X$ is flag. Let $(x_0,x_1,x_2)$ be a 3-cycle in $X$. Define a simplicial complex $\widetilde{X}$ by adding a new 0-simplex $o$ to $X$ such that $d_{\widetilde{X}}(x_1,o) = d_{\widetilde{X}}(x_2,o) = 1$ and $\lk_{\widetilde{X}}(o)=\{x_1,x_1\}$ and adding a new 2-simplex spanned by $\{o,x_1,x_2\}$. The simplicial complex $\widetilde{X}$ is 7-located 5-systolic. Since $\widetilde{X}$ is simply connected, there exists a minimal disk diagram $D$ whose boundary is $(x_0,x_1,o,x_2)$. Note that $(x_0,x_1,o)$ and $(x_0,x_2,o)$ are geodesic from $x_0$ to $o$. By $\lk_{\widetilde{X}}(o)=\{x_1,x_2\}$ and Proposition \ref{prop:Prop 3.2 GP25}, $x_1$ and $x_2$ are connected by an edge in $D$ and $(x_0,x_1,x_2)$ spans a 2-simplex in $D$, hence in $X$.

    Let $n \in \NN$ with $n \ge 3$ and let $(x_i)_{i=0}^n \subset X^{(0)}$ satisfy $d_X(x_i,x_j)=1$ for any $i,j \ge 0$ with $i\neq j$. For any $i,j \ge 1$ with $i \neq j$, $x_i$ and $x_j$ are connected by an edge in $\st_X(x_0)$ since $(x_0,x_i,x_j)$ spans a 2-simplex in $X$ as we have shown above. Hence, $(x_i)_{i=1}^n$ spans a $(n-1)$-simplex in $\st_X(x_0)$ since $\st_X(x_0)$ is flag by local 5-largeness of $X$. Hence, $(x_i)_{i=0}^n \subset X^{(0)}$ spans a $n$-simplex in $X$. Thus, $X$ is flag.
    
    Next, we prove that $X$ is 5-large. Suppose for contradiction that there exists an induced 4-cycle $(x_0,x_1,x_2,x_3)$ in $X$, where $x_i \in X^{(0)}$. Note $x_2 \in S_2(x_0)$ and $x_1,x_3 \in S_1(x_0) \cap \lk_X(x_2)$. By $d_X(x_1,x_3) = 2$ and Proposition \ref{prop:Prop 3.2 GP25}, there exists $y \in S_1(x_0) \cap \lk_X(x_2)$ such that $d_X(x_1,y)=d_X(y,x_3)=1$. Hence, $(x_0,x_1,x_2,x_3)$ is an induced 4-cycle in $\lk_X(y)$, which contradicts that $X$ is locally 5-large.
\end{proof}

\begin{cor}\label{cor:equiv condition of 7-loc 5-sys}
    A simplicial complex $X$ is 7-located 5-systolic if and only if $X$ is flag, connected, simply connected, and 7-located and for any $v \in X^{(0)}$ and any induced cycle $\gamma$ in $X$ with $|\gamma| \ge 4$ and $\gamma\subset \lk_X(v)$, we have $|\gamma| \ge 5$.
\end{cor}

\begin{proof}
    This follows by Lemma \ref{lem:locally k-large} and Lemma \ref{lem:7-loc 5-sys implies 5-large}.
\end{proof}

Lemma \ref{lem:4-cycle in 5 large graph} is straightforward but will be used throughout this paper.

\begin{lem}\label{lem:4-cycle in 5 large graph}
    Let $X$ be a 5-large simplicial complex and let $w,x,y,z \in X^{(0)}$. The following holds.
    \begin{itemize}
        \item[(1)] 
        If $d_X(w,x)=d_X(x,y)=d_X(y,z)=d_X(z,w)=1$ and $d_X(w,y)>1$, then we have $d_X(x,z) \le 1$.
        \item[(2)]
        If $d_X(w,x)=d_X(x,y)=d_X(y,z)=1$ and $\min\{d_X(w,y), d_X(x,z)\}>1$, then we have $d_X(w,z)>1$.
    \end{itemize}
\end{lem}

\begin{proof}
    (1) If $d_X(x,z)>1$, then we have an induced 4-cycle $(w,x,y,z)$, which contradicts 5-largeness of $X$.

    (2) We have $w\neq z$ by $d_X(w,x)=1$ and $d_X(z,x)>1$. If $d_X(w,z)=1$, then we have an induced 4-cycle $(w,x,y,z)$, which contradicts 5-largeness of $X$.
\end{proof}

\begin{lem}\label{lem:find a common neighbor}
    Let $X$ be a 5-large simplicial complex. Let $\sigma$ be a simplex in $X$ and let $f \colon \sigma^{(0)} \to X^{(0)}$ be a map such that $d_X(x,f(x))=1$ for any $x \in \sigma^{(0)}$ and $f(\sigma^{(0)})$ spans a simplex. Then, there exists $y \in f(\sigma^{(0)})$ such that $\sigma \subset \N_1(y)$.
\end{lem}

\begin{proof}
    If there exists $y \in \sigma^{(0)} \cap f(\sigma^{(0)}) \neq \emptyset$, then we have $\sigma \subset \N_1(y)$ since $\sigma$ is a simplex. 
    
    In the following, we assume $\sigma^{(0)} \cap f(\sigma^{(0)}) = \emptyset$. For any distinct $x_1,x_2 \in \sigma^{(0)}$, we have either $d_X(f(x_1),x_2)=1$ or $d_X(f(x_2),x_1)=1$. Indeed, when $f(x_1)=f(x_2)$, this is trivial. When $f(x_1) \neq f(x_2)$, $(x_1,x_2,f(x_2),f(x_1))$ is a 4-cycle. Hence, this follows since $X$ is 5-large. In particular, there exists $k \in \{1,2\}$ such that $\{x_1,x_2\} \subset \lk_X(f(x_k))$.

    By induction, we can see that for any $n \in \NN$ and distinct $x_1,\cdots,x_n \in \sigma^{(0)}$, there exists $k \in \{1,\cdots,n\}$ such that $\{x_1,\cdots,x_n\} \subset \lk_X(f(x_k))$. Indeed, this claim holds in case $n=2$ by the above argument. To run induction on $n$, assume that this claim holds for any $n' \in \NN$ with $n'<n$ and let $x_1,\cdots,x_n \in \sigma^{(0)}$. By our assumption, there exist $i \in \{1,\cdots,n-1\}$ and $j \in \{2,\cdots,n\}$ such that $\{x_1,\cdots,x_{n-1}\} \subset \lk_X(f(x_i))$ and $\{x_2,\cdots,x_n\} \subset \lk_X(f(x_j))$. When $f(x_i)=f(x_j)$, we have $\{x_1,\cdots,x_n\} \subset \lk_X(f(x_i))$. When $f(x_i)\neq f(x_j)$, $(x_1,f(x_i),f(x_j),x_n)$ is a 4-cycle, hence we have either $d_X(f(x_i),x_n)=1$ or $d_X(f(x_j),x_1)=1$ since $X$ is 5-large. Thus, there exists $k \in \{i,j\}$ such that $\{x_1,\cdots,x_n\} \subset \lk_X(f(x_k))$.
\end{proof}

In the rest of Section \ref{subsec:Basic properties}, let $X$ be a 7-located 5-systolic simplicial complex. 

\begin{lem}\label{lem:hexagon has common vert}
    Let $\gamma$ be an induced 5-cycle in $X$, then there exists $y \in X^{(0)}$ such that $\gamma \subset \lk_X(y)$.
\end{lem}

\begin{proof}
    Let $\gamma=(x_0,x_1,x_2,x_3,x_4)$ be an induced 5-cycle in $X$. Define a simplicial complex $\widetilde{X}$ by adding a new vertex $o$ to $X$ such that $d_{\widetilde{X}}(x_2,o) = d_{\widetilde{X}}(x_3,o) = 1$ and $\lk_{\widetilde{X}}(o)=\{x_2,x_3\}$. The flag completion of $\widetilde{X}$ is 7-located 5-systolic. Note $x_0 \in S_3(o)$ and $x_1,x_4 \in S_2(o) \cap \lk_{\widetilde{X}}(x_0)$. By $d_{\widetilde{X}}(x_1,x_4)=2$ and Proposition \ref{prop:Prop 3.2 GP25}, there exists $y \in S_2(o) \cap \lk_X(x_0)$ such that $d_X(x_1,y)=d_X(y,x_4)=1$. By $y \in S_2(o)$ and $\lk_{\widetilde{X}}(o)=\{x_2,x_3\}$, we have either $d_X(y,x_2)=1$ or $d_X(y,x_3)=1$. Assume $d_X(y,x_2)=1$ without loss of generality. Since $(y,x_2,x_3,x_4)$ is a loop without self-intersection and we have $d_X(x_2,x_4)>1$, we have $d_X(y,x_3)=1$ by Lemma \ref{lem:7-loc 5-sys implies 5-large}. Thus, $\gamma \subset \lk_X(y)$.
\end{proof}

Lemma \ref{lem:two floors apart} below is straightforward and will be often used without explicitly being mentioned throughout this paper.

\begin{lem}\label{lem:two floors apart}
    Let $o \in X^{(0)}$. For any $n,m \in \NNo$ with $|n-m|>1$, $a \in S_n(o)$, and $b \in S_m(o)$, we have $d_X(a,b)>1$.
\end{lem}

\begin{proof}
    This follows by $1<|n-m| = |d_X(o,a) - d_X(o,b)| \le d_X(a,b)$.
\end{proof}

\begin{lem}\label{lem:dwheel vertically short}
    Let $o \in X^{(0)}$ and let $(W_0,W_1)$ be a dwheel of boundary length at most 7. Set $n = \min\{d_X(o,x) \mid x \in W_0^{(0)}\cup W_1^{(0)}\}$ and $m = \max\{d_X(o,x) \mid x \in W_0^{(0)}\cup W_1^{(0)}\}$, then we have $|n-m| \le 2$.
\end{lem}

\begin{proof}
    Let $a \in S_n(o) \cap (W_0\cup W_1)$ and $b \in S_m(o) \cap (W_0\cup W_1)$. Since $X$ is 7-located, all 0-simplices of $W_0\cup W_1$ have a common neighbor. Hence, we have $d_X(a,b) \le 2$. This implies $|n-m| = |d_X(o,a) - d_X(o,b)|\le d_X(a,b) \le 2$.
\end{proof}

Lemma \ref{lem:n-gon in 3 floors} below makes it easier to detect whether a subgraph of $X$ is a wheel.

\begin{lem}\label{lem:n-gon in 3 floors}
    Let $o \in X^{(0)}$ and $n \in \NN$. The following holds.
    \begin{itemize}
        \item[(1)]
        Let $v \in S_n(o)$, $w_1,w_2,w_3 \in S_{n-1}(o) \cap \lk_X(v)$, $x_1 \in S_{n-2}(o) \cap \lk_X(w_1,w_2)$, and $x_2 \in S_{n-2}(o) \cap \lk_X(w_2,w_3)$ satisfy $d_X(w_1,w_2)=d_X(w_2,w_3)=d_X(x_1,x_2)=1$ and $d_X(w_1,w_3)>1$. Then, $(w_2;v,w_1,x_1,x_2,w_3)$ is a 5-wheel.
        \item[(2)]
        Let $v_1,v_2 \in S_n(o)$, $w_1 \in S_{n-1}(o) \cap \lk_X(v_1)$, $w_2 \in S_{n-1}(o) \cap \lk_X(v_1,v_2)$, $w_3 \in S_{n-1}(o) \cap \lk_X(v_2)$, and $x \in S_{n-2}(o) \cap \lk_X(w_1,w_2,w_3)$ satisfy $d_X(v_1,v_2)=d_X(w_1,w_2)=d_X(w_2,w_3)=1$ and $d_X(w_1,w_3)>1$. Then, $(w_2;v_1,w_1,x,w_3,v_2)$ is a 5-wheel.
    \end{itemize}
\end{lem}

\begin{proof}
    (1) By Lemma \ref{lem:two floors apart}, we have $d_X(v,x_1)>1$ and $d_X(v,x_2)>1$. By applying Lemma \ref{lem:4-cycle in 5 large graph} (2) to $(w_1,v,w_3,x_2)$ and $(w_3,v,w_1,x_1)$, we have $d_X(w_1,x_2)>1$ and $d_X(w_3,x_1)>1$ respectively. Thus, $(w_2;v,w_1,x_1,x_2,w_3)$ is a 5-wheel.

    (2) This follows by the same argument as Lemma \ref{lem:n-gon in 3 floors} (1).
\end{proof}

Note that in all the following results, we don't assume any condition on non-adjacency of vertices other than those we write down explicitly. For example, in Lemma \ref{lem:regulating behavior 2} below, we don't assume any condition on $d_X(w_1,w_4)$. 

\begin{lem}\label{lem:regulating behavior 1}
    Let $o \in X^{(0)}$, $n \in \NN$, and $v \in S_n(o)$. Let $w_1,w_2,w_3 \in S_{n-1}(o) \cap \lk_X(v)$ satisfy $d_X(w_1,w_2)=d_X(w_2,w_3)=1$ and $d_X(w_1,w_3)>1$. Then, for any $x_1 \in S_{n-2}(o) \cap \lk_X(w_1, w_2)$ and $x_2 \in S_{n-2}(o) \cap \lk_X(w_2, w_3)$, we have $d_X(x_1,x_2)=1$ and $(w_2;v,w_1,x_1,x_2,w_3)$ is a 5-wheel.
\end{lem}

\begin{proof}
    We denote by $\mathcal{A}$ the set of tuples $(n',v',w_1',w_2',w_3',x_1',x_2')$ where $n' \in \NN$ with $n \ge 2$, $v' \in S_{n'}(o)$, $w_1',w_2',w_3' \in S_{n'-1}(o) \cap \lk_X(v')$, $x_1' \in S_{n'-2}(o) \cap \lk_X(w_1',w_2')$, and $x_2' \in S_{n'-2}(o) \cap \lk_X(w_2',w_3')$ satisfy $d_X(w_1',w_2')=d_X(w_2',w_3')=1$, $d_X(w_1',w_3')>1$, and $d_X(x_1',x_2')>1$. Suppose $\mathcal{A} \neq \emptyset$ for contradiction. Take $(n,v,w_1,w_2,w_3,x_1,x_2) \in \mathcal{A}$ such that 
    $$n = \min\{n' \mid (n',v',w_1',w_2',w_3',x_1',x_2') \in \mathcal{A}\}.$$

    Since we have $\{x_1,x_2\} \subset \lk_X(w_2)$ and $d_X(x_1,x_2)>1$, there exist $x_{1.5} \in S_{n-2}(o) \cap \lk_X(w_2)$, $y_1 \in S_{n-3}(o) \cap \lk_X(x_1,x_{1.5})$, and $y_2 \in S_{n-3}(o) \cap \lk_X(x_{1.5}, x_2)$ such that $d_X(x_1,x_{1.5})=d_X(x_{1.5},x_2)=1$ by applying Proposition \ref{prop:Prop 3.2 GP25} to $o,w_2,x_1,x_2$. By minimality of $n$, we have
    \begin{align}\label{eq:regulating behavior (1) -1}
        d_X(y_1,y_2) \le 1.
    \end{align}
    Note $d_X(v,x_i)>1$ for any $i \in \{1,1.5,2\}$ by Lemma \ref{lem:two floors apart} since we have $v \in S_n(o)$ and $x_i \in S_{n-2}(o)$. Similarly, we have $d_X(w_2,y_i)>1$ for any $i \in \{1,2\}$ by Lemma \ref{lem:two floors apart}. We have $d_X(w_1,x_2)>1$ and $d_X(w_3,x_1)>1$ by applying Lemma \ref{lem:4-cycle in 5 large graph} (2) to $(w_1, v, w_3, x_2)$ and $(w_3, v, w_1, x_1)$ respectively.

    If $d_X(w_1,x_{1.5})=d_X(w_3,x_{1.5})=1$, then we have an induced 4-cycle $(v,w_1,x_{1.5},w_3)$, which contradicts 5-largeness of $X$. Hence, either $d_X(w_1,x_{1.5})>1$ or $d_X(w_3,x_{1.5})>1$ holds. Without loss of generality, we assume $d_X(w_3,x_{1.5})>1$.
    
    If $y_1=y_2$, then we have an induced 4-cycle $(w_2,x_2,y_1,x_1)$, which contradicts 5-largeness of $X$. Hence, by \eqref{eq:regulating behavior (1) -1}, we must have
    \begin{align}\label{eq:regulating behavior (1) 1}
        d_X(y_1,y_2)=1.
    \end{align}
    Hence, $(x_{1.5};w_2,x_1,y_1,y_2,x_2)$ is a 5-wheel by Lemma \ref{lem:n-gon in 3 floors} (1).
    
    If $d_X(w_1,x_{1.5})=1$, then the pair $(w_2;x_{1.5},w_1,v,w_3,x_2)$ and $(x_{1.5};w_2,x_1,y_1,y_2,x_2)$ is a $(5,5)$-dwheel. This contradicts Lemma \ref{lem:dwheel vertically short} by $v \in S_n(o)$ and $y_1 \in S_{n-3}(o)$. 
    
    If $d_X(w_1,x_{1.5})>1$, then the pair $(w_2;x_{1.5},x_1,w_1,v,w_3,x_2)$ and $(x_{1.5};w_2,x_1,y_1,y_2,x_2)$ is a planar $(6,5)$-dwheel. This again contradicts Lemma \ref{lem:dwheel vertically short} by $v \in S_n(o)$ and $y_1 \in S_{n-3}(o)$. 

    Thus, we have shown $\mathcal{A}=\emptyset$. Hence, for any $v,w_1,w_2,w_3,x_1,x_2$ as in the the statement, we have $d_X(x_1,x_2) \le 1$. We can show $d_X(x_1,x_2)=1$ in the same way as \eqref{eq:regulating behavior (1) 1}. Hence, $(w_2;v,w_1,x_1,x_2,w_3)$ is a 5-wheel by Lemma \ref{lem:n-gon in 3 floors} (1).
\end{proof}

\begin{lem}\label{lem:diverging}
    Let $o \in X^{(0)}$ and $n \in \NN$. Let $v \in S_n(o)$, $w_1,w_2,w_3 \in S_{n-1}(o) \cap \lk_X(v)$, $x_1 \in S_{n-2}(o) \cap \lk_X(w_1)$, $x_2 \in S_{n-2}(o) \cap \lk_X(w_1,w_2)$, and $x_3 \in S_{n-2}(o) \cap \lk_X(w_2,w_3)$ satisfy $d_X(w_1,w_2)=d_X(w_2,w_3)=d_X(x_1,x_2)=d_X(x_2,x_3)=1$ and $\min\{d_X(w_1,w_3), d_X(x_1,x_3)\}>1$. Then, (1) and (2) below holds.
    \begin{itemize}
        \item[(1)]
        $d_X(w_3,x_1)>1$.
        \item[(2)]
        For any $y_1 \in S_{n-3}(o) \cap \lk_X(x_1,x_2)$ and $y_2 \in S_{n-3}(o) \cap \lk_X(x_2,x_3)$, we have $\min\{d_X(y_1,y_2), d_X(x_1,y_2), d_X(x_3,y_1)\}>1$. Moreover, for any $y_{1.5} \in S_{n-3}(o)$ with $d_X(y_1,y_{1.5})=d_X(y_{1.5},y_2)=1$, we have $y_{1.5} \in \lk_X(x_2)$ and $\min\{d_X(x_1,y_{1.5}), d_X(x_3,y_{1.5})\}>1$.
    \end{itemize}
\end{lem}

\begin{proof}
    (1) Note $d_X(v,x_1)>1$ by Lemma \ref{lem:two floors apart}. Hence, we have $d_X(w_3,x_1)>1$ by applying Lemma \ref{lem:4-cycle in 5 large graph} (2) to $(x_1,w_1,v,w_3)$.
    
    (2) If there exist $y' \in S_{n-3}(o) \cap \lk_X(x_1,x_2,x_3)$, then the pair $(w_2;x_2,w_1,v,w_3,x_3)$ and $(x_2;w_2,w_1,x_1,y',x_3)$ becomes a $(5,5)$-dwheel by Lemma \ref{lem:two floors apart} and Lemma \ref{lem:n-gon in 3 floors}, which contradicts Lemma \ref{lem:dwheel vertically short} by $v \in S_n(o)$ and $y' \in S_{n-3}(o)$. Hence, we have
    \begin{align}\label{eq:diverging (2) 0}
        S_{n-3}(o) \cap \lk_X(x_1,x_2,x_3) = \emptyset.
    \end{align}
    
    Let $y_1 \in S_{n-3}(o) \cap \lk_X(x_1,x_2)$ and $y_2 \in S_{n-3}(o) \cap \lk_X(x_2,x_3)$. By \eqref{eq:diverging (2) 0}, we have $d_X(x_1,y_2)>1$ and $d_X(x_3,y_1)>1$.
    
    Suppose $d_X(y_1,y_2)=1$ for contradiction. If $d_X(w_2,x_1)>1$, then the pair $(w_2;x_2,w_1,v,w_3,x_3)$ and $(x_2;w_2,w_1,x_1,y_1,y_2,x_3)$ becomes a planar $(5,6)$-dwheel by Lemma \ref{lem:two floors apart} and Lemma \ref{lem:n-gon in 3 floors} (1). This contradicts Lemma \ref{lem:dwheel vertically short}. If $d_X(w_2,x_1)=1$, then the pair $(w_2;x_2,w_1,v,w_3,x_3)$ and $(x_2;w_2,x_1,y_1,y_2,x_3)$ becomes a $(5,5)$-dwheel by Lemma \ref{lem:two floors apart} and Lemma \ref{lem:n-gon in 3 floors} (1). This again contradicts Lemma \ref{lem:dwheel vertically short}. Hence, we have $d_X(y_1,y_2)>1$.

    To prove the second statement, let $y_{1.5} \in S_{n-3}(o)$ with $d_X(y_1,y_{1.5})=d_X(y_{1.5},y_2)=1$. By applying Lemma \ref{lem:4-cycle in 5 large graph} (1) to $(y_1,x_2,y_2,y_{1.5})$, we have $d_X(x_2,y_{1.5})=1$. Hence, $y_{1.5} \in \lk_X(x_2)$. If $d_X(x_1,y_{1.5})=1$, then it implies $y_{1.5} \in S_{n-3}(o) \cap \lk_X(x_1,x_2)$, which contradicts the first statement by $d_X(y_{1.5},y_2)=1$. Hence, $d_X(x_1,y_{1.5})>1$. We can see $d_X(x_3,y_{1.5})>1$ in the same way using the first statement and $d_X(y_1,y_{1.5})=1$.
\end{proof}

\subsection{Depth 1}\label{subsec:Depth 1}

Throughout Section \ref{subsec:Depth 1}, let $X$ be a 7-located 5-systolic simplicial complex.

\begin{lem}\label{lem:regulating behavior 2}
    Let $o \in X^{(0)}$ and $n \in \NN$. Let $v \in S_n(o)$ and let $w_1,w_2,w_3,w_4 \in S_{n-1}(o) \cap \lk_X(a)$ satisfy $d_X(w_1,w_2)=d_X(w_2,w_3)=d_X(w_3,w_4)=1$. Then, we cannot have $\min\{d_X(w_1,w_3),d_X(w_2,w_4)\}>1$.
\end{lem}

\begin{proof}
    Suppose $\min\{d_X(w_1,w_3),d_X(w_2,w_4)\}>1$ for contradiction. Fix $x_1 \in S_{n-2}(0) \cap \lk_X(w_1,w_2)$, $x_2 \in S_{n-2}(0) \cap \lk_X(w_2,w_3)$, and $x_3 \in S_{n-2}(0) \cap \lk_X(w_3,w_4)$, which is possible by Proposition \ref{prop:Prop 4.7 GP25}. By Lemma \ref{lem:regulating behavior 1}, we have $d_X(x_1,x_2)=d_X(x_2,x_3)=1$ and the pair $(W_0,W_1)$ of $W_0=(w_2;w_3,v,w_1,x_1,x_2)$ and $W_1=(w_3;w_2,v,w_4,x_3,x_2)$ is a $(5,5)$-dwheel. By 7-location of $X$, all of $v,\{w_i\}_{i=1}^4,\{x_i\}_{i=1}^3$ have a common neighbor $w \in X^{(0)}$. By $\max\{d_X(w,v), d_X(w,x_1)\} \le 1$, $v\in S_n(o)$, and $x_1 \in S_{n-2}(o)$, we have $w \in S_{n-1}(o)$. 
    
    Note $d_X(x_1,x_3)>1$ and $d_X(w_1,x_3)>1$ by applying Lemma \ref{lem:4-cycle in 5 large graph} (2) to $(x_1,w_2,w_3,x_3)$ and $(w_1,w_2,w_3,x_3)$ respectively. Fix $y_1 \in S_{n-3}(0) \cap \lk_X(x_1,x_2)$ and $y_2 \in S_{n-3}(0) \cap \lk_X(x_2,x_3)$, which is possible by Proposition \ref{prop:Prop 4.7 GP25}. By applying Lemma \ref{lem:regulating behavior 1} to $(w,x_1,x_2,x_3,y_1,y_2)$, we have $d_X(y_1,y_2)=1$ and $(x_2;w,x_1,y_1,y_2,x_3)$ is a 5-wheel. In particular, we have $\min\{d_X(x_1,y_2), d_X(x_3,y_1)\}>1$. Note $d_X(w_3,x_1)>1$ since $w_3$ and $x_1$ are in the 5-wheel $W_0$. Similarly, $d_X(w_2,x_3)>1$ by $w_2,x_3 \in W_1$. Hence, the pair $(w_2;w_3,v,w_1,x_1,x_2)$ and $(x_2;w_3,x_3,y_2,y_1,x_1,w_2)$ is a planar $(5,6)$-dwheel (note also Lemma \ref{lem:two floors apart}). This contradicts Lemma \ref{lem:dwheel vertically short} by $v \in S_n(o)$ and $y_1 \in S_{n-3}(o)$.
\end{proof}

\begin{lem}\label{lem:regulating behavior 3}
    Let $o \in X^{(0)}$ and $n \in \NN$. Let $v_1,v_2 \in S_n(o)$, $w_1 \in S_{n-1}(o) \cap \lk_X(v_1)$, $w_2,w_3 \in S_{n-1}(o) \cap \lk_X(v_1,v_2)$, and $w_4 \in S_{n-1}(o) \cap \lk_X(v_2)$ satisfy $d_X(v_1,v_2)=d_X(w_1,w_2)=d_X(w_2,w_3)=d_X(w_3,w_4)=1$. Then, we cannot have $\min\{d_X(w_1,w_3),d_X(w_2,w_4)\}>1$.
\end{lem}

\begin{proof}
    Suppose $\min\{d_X(w_1,w_3),d_X(w_2,w_4)\}>1$ for contradiction. We have $d_X(v_1,w_4)>1$ by applying Lemma \ref{lem:regulating behavior 2} to $(v_1,w_1,w_2,w_3,w_4)$. Similarly, we also have $d_X(v_2,w_1)>1$. 
    
    Fix $x_1 \in S_{n-2}(0) \cap \lk_X(w_1,w_2)$, $x_2 \in S_{n-2}(0) \cap \lk_X(w_2,w_3)$, and $x_3 \in S_{n-2}(0) \cap \lk_X(w_3,w_4)$, which is possible by Proposition \ref{prop:Prop 4.7 GP25}. By Lemma \ref{lem:regulating behavior 1}, we have $d_X(x_1,x_2)=d_X(x_2,x_3)=1$ and the pair $(w_2;v_1,w_1,x_1,x_2,w_3)$ and $(w_3;v_2,w_4,x_3,x_2,w_2)$ is a $(5,5)$-dwheel. By 7-location of $X$, all of $\{v_i\}_{i=1}^2, \{w_i\}_{i=1}^4, \{x_i\}_{i=1}^3$ have a common neighbor $w \in X^{(0)}$. By $\max\{d_X(w,v_1), d_X(w,x_1)\} \le 1$, $v_1\in S_n(o)$, and $x_1 \in S_{n-2}(o)$, we have $w \in S_{n-1}(o)$. 

    Fix $y_1 \in S_{n-3}(0) \cap \lk_X(x_1,x_2)$ and $y_2 \in S_{n-3}(0) \cap \lk_X(x_2,x_3)$, which is possible by Proposition \ref{prop:Prop 4.7 GP25}. By the same argument as the proof of Lemma \ref{lem:regulating behavior 2}, we have $d_X(y_1,y_2)=1$ and the pair of $(w_2;w_3,v_1,w_1,x_1,x_2)$ and $(x_2;w_3,x_3,y_2,y_1,x_1,w_2)$ becomes a planar $(5,6)$-dwheel, which contradicts Lemma \ref{lem:dwheel vertically short}.
\end{proof}

\subsection{Depth 3}\label{subsec:Depth 3}

Throughout Section \ref{subsec:Depth 3}, let $X$ be a 7-located 5-systolic simplicial complex.

Lemma \ref{lem:regulating behavior 4} below will be improved later in Lemma \ref{lem:absorbing} but is used in its proof.

\begin{lem}\label{lem:regulating behavior 4}
    Let $o \in X^{(0)}$ and $n \in \NN$. Let $v_1,v_2 \in S_n(o)$, $w_1 \in S_{n-1}(o) \cap \lk_X(v_1)$, $w_2 \in S_{n-1}(o) \cap \lk_X(v_1,v_2)$, and $w_3,w_4 \in S_{n-1}(o) \cap \lk_X(v_2)$ satisfy $d_X(v_1,v_2)=d_X(w_1,w_2)=d_X(w_2,w_3)=d_X(w_3,w_4)=1$ and $\min\{d_X(w_1,w_3),d_X(w_2,w_4)\}>1$. Then, we have 
        \begin{align}\label{eq:regulating behavior (4)}
            \min\{d_X(v_1,w_3), d_X(v_1,w_4), d_X(v_2,w_1), d_X(w_1,w_4)\} > 1.
        \end{align}
        Moreover, for any $x_2 \in S_{n-2}(o) \cap \lk_X(w_3,w_4)$, we have $d_X(w_1,x_2)>1$ and there exists $x_1 \in S_{n-2}(o) \cap \lk_X(w_1,w_2,w_3)$ such that $d_X(x_1,x_2)=1$ and all of $\{v_i\}_{i=1}^2, \{w_i\}_{i=1}^4, \{x_i\}_{i=1}^2$ have a common neighbor $\alpha \in S_{n-1}(o)$.
\end{lem}

\begin{proof}
    We have $d_X(v_2,w_1)>1$ by Lemma \ref{lem:regulating behavior 2} and $d_X(v_1,w_3)>1$ by Lemma \ref{lem:regulating behavior 3}. Hence, we also have $d_X(v_1,w_4)>1$ and $d_X(w_1,w_4)>1$ by applying Lemma \ref{lem:4-cycle in 5 large graph} (2) to $(v_1,w_2,w_3,w_4)$ and $(w_1,w_2,w_3,w_4)$ respectively.

    To show the latter statement, define $\mathcal{B}$ as the set of all tuples $(n',v_1',v_2',w_1',w_2',w_3',w_4',x_2')$ where $n' \in \NN$ with $n' \ge 2$, $v_1',v_2' \in S_{n'}(o)$, $w_1' \in S_{n'-1}(o) \cap \lk_X(v_1')$, $w_2' \in S_{n'-1}(o) \cap \lk_X(v_1',v_2')$, $w_3',w_4' \in S_{n'-1}(o) \cap \lk_X(v_2')$, and $x_2' \in S_{n-2}(o) \cap \lk_X(w_3',w_4')$ satisfy (i) and (ii) below;
    \begin{itemize}
        \item[(i)]
        $d_X(v_1',v_2')=d_X(w_1',w_2')=d_X(w_2',w_3')=d_X(w_3',w_4')=1$ and $\min\{d_X(w_1',w_3'),d_X(w_2',w_4')\}>1$
        \item[(ii)] 
        $\{x_1' \in S_{n'-2}(o) \cap \lk_X(w_1',w_2',w_3') \mid d_X(x_1',x_2')=1\} = \emptyset$.
    \end{itemize}
    Suppose $\mathcal{B} \neq \emptyset$ for contradiction. Take $(n,v_1,v_2,w_1,w_2,w_3,w_4,x_2) \in \mathcal{B}$ such that $n=\min\{n' \mid (n',v_1',v_2',w_1',w_2',w_3',w_4',x_2') \in \mathcal{B}\}$. Fix $x_0 \in S_{n-2}(o) \cap \lk_X(w_1,w_2)$ and $x_1 \in S_{n-2}(o) \cap \lk_X(w_2,w_3)$. By Lemma \ref{lem:regulating behavior 1}, we have $d_X(x_1,x_2)=1$ and $(w_3;w_2,v_2,w_4,x_2,x_1)$ is a 5-wheel. Hence, we have $d_X(w_1,x_1)>1$ by the condition (ii). By the condition (ii), we also have $x_0 \neq x_1$. We have $d_X(x_0,w_4)>1$ and $d_X(w_1,x_2)>1$ by applying Lemma \ref{lem:4-cycle in 5 large graph} (2) to $(x_0,w_2,v_2,w_4)$ and $(w_1,w_2,w_3,x_2)$ respectively.

    We have $x_0 \neq x_2$ by $d_X(w_2,x_0)=1$ and $d_X(w_2,x_2)>1$. Moreover, we have $d_X(x_0,x_2)>1$. Indeed, if $d_X(x_0,x_2)=1$, then we have a 4-cycle $(w_2,w_3,x_2,x_0)$. This implies $d_X(w_3,x_0)=1$ by Lemma \ref{lem:4-cycle in 5 large graph} (1), hence $x_0 \in S_{n-2}(o) \cap \lk_X(w_1,w_2,w_3)$, which contradicts the condition (ii).

    (I) When $d_X(x_0,x_1)=1$, we claim that all of $\{v_i\}_{i=1}^2, \{w_i\}_{i=1}^4, \{x_i\}_{i=1}^3$ have a common neighbor $w \in X^{(0)}$. Indeed, if $d_X(w_3,x_0)>1$, then the pair $(w_3;x_1,x_2,w_4,v_2,w_2)$ and $(w_2;w_3,x_1,x_0,w_1,v_1,v_2)$ is a planar $(5,6)$-dwheel. If $d_X(w_3,x_0)=1$, then the pair $(w_3;x_1,x_2,w_4,v_2,w_2)$ and $(w_2;w_3,x_0,w_1,v_1,v_2,w_3)$ is a $(5,5)$-dwheel. Hence, the claim follows by 7-location of $X$. By $w_1 \in S_n(o)$ and $x_0 \in S_{n-2}(o)$, we have $w \in S_{n-1}(o)$. 

    Fix $y_1 \in S_{n-3}(o) \cap \lk_X(x_0,x_1)$ and $y_2 \in S_{n-3}(o) \cap \lk_X(x_1,x_2)$. By applying Lemma \ref{lem:regulating behavior 1} to $w,\{x_i\}_{i=0}^2, \{y_i\}_{i=1}^2$, we have $d_X(y_1,y_2)=1$ and $(x_1;w,x_0,y_1,y_2,x_2)$ is a 5-wheel. In particular, we have $d_X(x_0,y_2)>1$ and $d_X(x_2,y_1)>1$.

    Hence, if $d_X(w_3,x_0)>1$, then the pair of $(w_3;w_2,v_2,w_4,x_2,x_1)$ and $(x_1;w_3,w_2,x_0,y_1,y_2,x_2)$ is a planar $(5,6)$-dwheel, and if $d_X(w_3,x_0)=1$, then the pair of $(w_3;w_2,v_2,w_4,x_2,x_1)$ and $(x_1;w_3,x_0,y_1,y_2,x_2)$ is a $(5,5)$-dwheel. In either case, it contradicts Lemma \ref{lem:dwheel vertically short} by $v_2 \in S_n(o)$ and $y_1 \in S_{n-3}(o)$.

    (II) When $d_X(x_0,x_1)>1$, by applying Proposition \ref{prop:Prop 3.2 GP25} to $(w_2,x_0,x_1)$, there exists $x_{0.5} \in S_{n-2}(o) \cap \lk_X(w_2)$ such that $d_X(x_0,x_{0.5})=d_X(x_{0.5},x_1)=1$. We have $x_{0.5} \neq x_2$ by $d_X(w_2,x_{0.5})=1$ and $d_X(w_2,x_2)>1$.

    Moreover, we claim $d_X(x_{0.5},x_2)>1$. Suppose $d_X(x_{0.5},x_2)=1$ for contradiction. This implies $d_X(w_3,x_{0.5})=1$ by applying Lemma \ref{lem:4-cycle in 5 large graph} (1) to $(w_2,w_3,x_2,x_{0.5})$. Hence, $x_{0.5} \in S_{n-2}(o) \cap \lk_X(w_2,w_3)$. Note $d_X(w_1,x_{0.5})>1$ by the condition (ii). Thus, by $d_X(x_0,x_{0.5})=1$, we can argue in the same way as case (I) replacing $x_1$ by $x_{0.5}$ and reach to a contradiction. Hence, $d_X(x_{0.5},x_2)>1$ follows.

    Hence, $(n-1,w_3,w_2,,x_2,x_1,x_{0.5},x_0)$ satisfies the condition (i). Fix $y_1 \in S_{n-3}(o) \cap \lk_X(x_0,x_{0.5})$. By minimality of $n$, there exists $y_2 \in S_{n-3}(o) \cap \lk_X(x_{0.5},x_1,x_2)$ such that $d_X(y_1,y_2)=1$. In particular, $(x_1;w_3,w_2,x_{0.5},y_2,x_2)$ is a 5-wheel by Lemma \ref{lem:n-gon in 3 floors} (2). Hence, the pair of $(w_3;w_2,v_2,w_4,x_2,x_1)$ and $(x_1;w_3,w_2,x_{0.5},y_2,x_2)$ is a $(5,5)$-dwheel. This contradicts Lemma \ref{lem:dwheel vertically short} by $v_2 \in S_n(o)$ and $y_2 \in S_{n-3}(o)$.

    By (I) and (II), we have $\mathcal{B}=\emptyset$. This implies the existence of $x_1 \in S_{n-2}(o) \cap \lk_X(w_1,w_2,w_3)$ such that $d_X(x_1,x_2)=1$ in the latter statement. By Lemma \ref{lem:n-gon in 3 floors}, the pair of $(w_2;v_2,v_1,w_1,x_1,w_3)$ and $(w_3;v_2,w_4,x_2,x_1,w_2)$ is a $(5,5)$-dwheel. By 7-location of $X$, all of $\{v_i\}_{i=1}^2, \{w_i\}_{i=1}^4, \{x_i\}_{i=1}^2$ have a common neighbor $\alpha \in X^{(0)}$. By $\max\{d_X(v_2,\alpha), d_X(x_2,\alpha)\} \le 1$, $v_2 \in S_n(o)$, and $x_2 \in S_{n-2}(o)$, we have $\alpha \in S_{n-1}(o)$.
\end{proof}

\begin{lem}\label{lem:regulating behavior 5}
    Let $o \in X^{(0)}$ and $n \in \NN$. Let $v \in S_n(o)$, $w_1,w_2,w_3 \in S_{n-1}(o) \cap \lk_X(v)$, and $x_1 \in S_{n-2}(o) \cap \lk_X(w_1,w_2)$ satisfy $d_X(w_1,w_2)=d_X(w_2,w_3)=1$ and $d_X(w_1,w_3)>1$. Then, for any $x_0 \in S_{n-2}(o) \cap \lk_X(w_1)$, we have $d_X(x_0,x_1) \le 1$.
\end{lem}

\begin{proof}
    Fix $x_2 \in S_{n-2}(o) \cap \lk_X(w_2,w_3)$, which is possible by Proposition \ref{prop:Prop 4.7 GP25}. By applying Lemma \ref{lem:regulating behavior 1} to $v,\{w_i\}_{i=1}^3,\{x_i\}_{i=1}^2$, we have $d_X(x_1,x_2)=1$ and $(w_2;v,w_1,x_2,x_2,w_3)$ is a 5-wheel. We have $x_0 \neq x_2$ by $d_X(w_1,x_0)=1$ and $d_X(w_1,x_2)>1$. 
    
    If $d_X(x_0,x_2)=1$, then we have $d_X(x_0,x_1) \le 1$ and $d_X(x_0,w_2)=1$ by $d_X(w_1,x_2)>1$ and by applying Lemma \ref{lem:4-cycle in 5 large graph} (1) to $(w_1,x_1,x_2,x_0)$ and $(w_1,w_2,x_2,x_0)$ respectively.

    In the following, we assume $d_X(x_0,x_2)>1$. Suppose $d_X(x_0,x_1)>1$ for contradiction. By applying Proposition \ref{prop:Prop 3.2 GP25} to $(w_1,x_0,x_1)$, there exists $x_{0.5} \in S_{n-2}(o) \cap \lk_X(w_1)$ such that $d_X(x_0,x_{0.5})=d_X(x_{0.5},x_1)=1$. We have $x_{0.5} \neq x_2$ by $d_X(w_1,x_{0.5})=1$ and $d_X(w_1,x_2)>1$.

    (I) When $d_X(x_{0.5},x_2)>1$, fix $y_1 \in S_{n-3}(o) \cap \lk_X(x_0,x_{0.5})$. By applying Lemma \ref{lem:regulating behavior 4} to $(w_2,w_1,x_2,x_1,x_{0.5},x_0)$, there exists $y_2 \in S_{n-3}(o) \cap \lk_X(x_{0.5},x_1,x_2)$ such that $d_X(y_1,y_2)=1$. By $d_X(x_{0.5},x_2)>1$ and Lemma \ref{lem:n-gon in 3 floors} (2), $(x_1;w_1,x_{0.5},y_2,x_2,w_2)$ is a 5-wheel. Hence, the pair of $(w_2;w_1,v,w_3,x_2,x_1)$ and $(x_1;w_1,x_{0.5},y_2,x_2,w_2)$ is a $(5,5)$-dwheel. This contradicts Lemma \ref{lem:dwheel vertically short} by $v \in S_n(o)$ and $y_2 \in S_{n-3}(o)$.

    (II) When $d_X(x_{0.5},x_2)=1$, we have $d_X(w_2,x_{0.5})=1$ by applying Lemma \ref{lem:4-cycle in 5 large graph} (1) to $(w_1,w_2,x_2,x_{0.5})$. Hence, $x_{0.5} \in \lk_X(w_1,w_2)$. Fix $y_1 \in S_{n-3}(o) \cap \lk_X(x_0,x_{0.5})$ and $y_2 \in S_{n-3}(o) \cap \lk_X(x_{0.5},x_1,x_2)$. Note that such $y_2$ exists by Proposition \ref{prop:Prop 4.7 GP25} since $(x_{0.5},x_1,x_2)$ span a simplex. By $d_X(x_0,x_1)>1$ and by applying Lemma \ref{lem:regulating behavior 1} to $(w_1,x_0,x_{0.5},x_1,y_1,y_2)$, we have $d_X(y_1,y_2)=1$. On the other hand, by $d_X(x_0,x_2)>1$ and by applying Lemma \ref{lem:diverging} to $(v,w_1,w_2,w_3,x_0,x_{0.5},x_2,y_1,y_2)$, we have $d_X(y_1,y_2)>1$. This contradicts $d_X(y_1,y_2)=1$.
\end{proof}

\begin{lem}\label{lem:absorbing}
    Let $o \in X^{(0)}$ and $n \in \NN$. Let $v_1,v_2 \in S_n(o)$, $w_1 \in S_{n-1}(o) \cap \lk_X(v_1)$, $w_2 \in S_{n-1}(o) \cap \lk_X(v_1,v_2)$, and $w_3,w_4 \in S_{n-1}(o) \cap \lk_X(v_2)$ satisfy $d_X(v_1,v_2)=d_X(w_1,w_2)=d_X(w_2,w_3)=d_X(w_3,w_4)=1$ and $\min\{d_X(w_1,w_3),d_X(w_2,w_4)\}>1$. Then, for any $x_1 \in S_{n-2}(o) \cap \lk_X(w_1,w_2)$, $x_2 \in S_{n-2}(o) \cap \lk_X(w_2,w_3)$, and $x_3 \in S_{n-2}(o) \cap \lk_X(w_3,w_4)$, either (i) or (ii) holds.
    \begin{itemize}
        \item[(i)] 
        $d_X(w_1,x_2)=1$.
        \item[(ii)]
        $d_X(x_1,w_3)=d_X(x_1,x_3)=1$ and $d_X(x_1,x_2) \le 1$.
    \end{itemize}
\end{lem}

\begin{proof}
    Note that we have $d_X(x_2,x_3)=1$ and $(w_3;v_2,w_2,x_2,x_3,w_4)$ is a 5-wheel by Lemma \ref{lem:regulating behavior 1}. By applying Lemma \ref{lem:regulating behavior 5} to $(v_2,w_2,w_3,w_4,x_1,x_2,x_3)$, we have $d_X(x_1,x_2) \le 1$. In the following, we assume $d_X(w_1,x_2)>1$ and prove (ii).

    Suppose $d_X(x_1,x_3)>1$ for contradiction. This and $d_X(x_2,x_3)=1$ imply $x_1 \neq x_2$. Hence, we have $d_X(x_1,x_2)=1$ by $d_X(x_1,x_2) \le 1$. If $d_X(x_1,w_3)=1$, then the pair of $(w_3;x_2,x_3,w_4,v_2,w_2)$ and $(w_2;x_1,w_1,v_1,v_2,w_3)$ is a $(5,5)$-dwheel, and if $d_X(x_1,w_3)>1$, then the pair $(w_3;x_2,x_3,w_4,v_2,w_2)$ and $(w_2;x_2,x_1,w_1,v_1,v_2,w_3)$ is a planar $(5,6)$-dwheel. (Here, we also used Lemma \ref{lem:two floors apart} and the inequality \eqref{eq:regulating behavior (4)} of Lemma \ref{lem:regulating behavior 4}.) In either case, all of $\{v_i\}_{i=1}^2, \{w_i\}_{i=1}^4, \{x_i\}_{i=1}^3$ have a common neighbor $w \in X^{(0)}$ by 7-location of $X$. By $\max\{d_X(w,v_1),d_X(w,x_1)\} \le 1$, $v_1 \in S_n(o)$, and $x_1\in S_{n-2}(o)$, we have $w \in S_{n-1}(o)$. 
    
    Fix $y_1 \in S_{n-3}(o) \cap \lk_X(x_1,x_2)$ and $y_2 \in S_{n-3}(o) \cap \lk_X(x_2,x_3)$, which is possible by Proposition \ref{prop:Prop 4.7 GP25}. By $d_X(x_1,x_3)>1$ and by applying Lemma \ref{lem:regulating behavior 1} to $(w,x_1,x_2,x_3,y_1,y_2)$, we have $d_X(y_1,y_2)=1$ and $(x_2;w,x_1,y_1,y_2,x_3)$ is a 5-wheel. In particular, we have $d_X(x_1,y_2)>1$ and $d_X(x_3,y_1)>1$.

    Hence, if $d_X(x_1,w_3)=1$, then the pair of $(w_3;w_2,v_2,w_4,x_3,x_2)$ and $(x_2;x_1,y_1,y_2,x_3,w_3)$ is a $(5,5)$-dwheel, and if $d_X(x_1,w_3)>1$, then the pair of $(w_3;w_2,v_2,w_4,x_3,x_2)$ and $(x_2;w_2,x_1,y_1,y_2,x_3,w_3)$ is a planar $(5,6)$-dwheel. In either case, this contradicts Lemma \ref{lem:dwheel vertically short} by $v_2 \in S_n(o)$ and $y_1 \in S_{n-3}(o)$.

    Thus, we have $d_X(x_1,x_3) \le 1$. This implies $d_X(x_1,x_3)=1$ since we have $x_1 \neq x_3$ by $d_X(w_2,x_1)=1$ and $d_X(w_2,x_3)>1$. Hence, we also have $d_X(x_1,w_3)=1$ and $d_X(x_1,x_2) \le 1$ by applying Lemma \ref{lem:4-cycle in 5 large graph} (1) to $(w_2,w_3,x_3,x_1)$ and $(w_2,x_2,x_3,x_1)$ respectively.
\end{proof}

\begin{lem}\label{lem:two pentagons}
    Let $o \in X^{(0)}$ and $n \in \NN$. Let $v_1,v_2 \in S_n(o)$, $w_1,w_2 \in S_{n-1}(o) \cap \lk_X(v_1)$, $w_3 \in S_{n-1}(o) \cap \lk_X(v_1,v_2)$, and $w_4,w_5 \in S_{n-1}(o) \cap \lk_X(v_2)$ satisfy $d_X(v_1,v_2)=d_X(w_1,w_2)=d_X(w_2,w_3)=d_X(w_3,w_4)=d_X(w_4,w_5)=1$ and $\min\{d_X(w_1,w_3),d_X(w_2,w_4),d_X(w_3,w_5)\}>1$. Then, for any $x_1 \in S_{n-2}(o) \cap \lk_X(w_1,w_2)$, $x_2 \in S_{n-2}(o) \cap \lk_X(w_2,w_3)$, $x_3 \in S_{n-2}(o) \cap \lk_X(w_3,w_4)$, $x_4 \in S_{n-2}(o) \cap \lk_X(w_4,w_5)$, the following holds.
    \begin{itemize}
        \item[(1)]
        $\min\{d_X(v_1,w_4), d_X(v_1,w_5), d_X(v_2,w_1), d_X(v_2,w_2), d_X(w_1,w_4),d_X(w_1,w_5),d_X(w_2,w_5)\} > 1$.
        \item[(2)]
        $\min\{d_X(w_1,x_3), d_X(w_1,x_4), d_X(w_2,x_4), d_X(w_4,x_1), d_X(w_5,x_1), d_X(w_5,x_2)\} > 1$.
        \item[(3)] 
        $d_X(w_2,x_3)=d_X(w_4,x_2)=1$.
        \item[(4)]
        All of $\{v_i\}_{i=1}^2, \{w_i\}_{i=1}^5, \{x_i\}_{i=1}^4$ have a common neighbor $\alpha \in S_{n-1}(o)$.
        \item[(5)]
        $d_X(x_1,x_2)=d_X(x_1,x_3)=d_X(x_2,x_4)=d_X(x_3,x_4)=1$ and $d_X(x_2,x_3) \le 1$.
    \end{itemize}
\end{lem}

\begin{proof}
    First, we verify (1). We have $d_X(v_1,w_4)>1$ and $d_X(v_2,w_2)>1$ by applying Lemma \ref{lem:regulating behavior 2} to $(v_1,w_1,w_2,w_3,w_4)$ and $(v_2,w_2,w_3,w_4,w_5)$ respectively. This implies $d_X(v_1,w_5)>1$ and $d_X(v_2,w_1)>1$ by applying Lemma \ref{lem:4-cycle in 5 large graph} (2) to $(v_1,w_3,w_4,w_5)$ and $(v_2,w_3,w_2,w_1)$ respectively. Hence, we have $d_X(w_1,w_4)>1$, $d_X(w_2,w_5)>1$, and $d_X(w_1,w_5)>1$ by applying Lemma \ref{lem:4-cycle in 5 large graph} (2) to $(w_1,v_1,v_2,w_4)$, $(w_2,v_1,v_2,w_5)$, and $(w_1,v_1,v_2,w_5)$ respectively. 
    
    By Lemma \ref{lem:regulating behavior 1}, we have $d_X(x_1,x_2)=d_X(x_3,x_4)=1$ and $(w_2;v_1,w_1,x_1,x_2,w_3)$ and $(w_4;v_2,w_3,x_3,x_4,w_5)$ are 5-wheels. Hence, we have $d_X(w_2,x_4)>1$ and $d_X(w_4,x_1)>1$ by applying Lemma \ref{lem:4-cycle in 5 large graph} (2) to $(w_2,w_3,w_4,x_4)$ and $(w_4,w_3,w_2,x_1)$. Also, we have $d_X(x_2,x_3) \le 1$ by applying Lemma \ref{lem:regulating behavior 5} to $(v_1,w_1,w_2,w_3,x_1,x_2,x_3)$.

    Next prove the following auxiliary claim.
    \begin{claim}\label{claim:two pentagons}
        If $d_X(x_2,x_4)=1$, then we have $\min\{d_X(w_1,x_4),d_X(w_5,x_1)\}>1$ and (4) holds.
    \end{claim}
    \begin{proof}[Proof of Claim \ref{claim:two pentagons}]
        By applying Lemma \ref{lem:4-cycle in 5 large graph} (1) to $(w_3,w_4,x_4,x_2)$, we have $d_X(w_4,x_2)=1$. By Lemma \ref{lem:n-gon in 3 floors}, the pair of $(w_4;v_2,w_5,x_4,x_2,w_3)$ and $(w_3;v_2,v_1,w_2,x_2,w_4)$ is a $(5,5)$-dwheel. Hence, all of $\{v_i\}_{i=1}^2,\{w_i\}_{i=2}^5, x_2, x_4$ have a common neighbor $w \in X^{(0)}$ by 7-location of $X$. By $\max\{d_X(v_1,w),d_X(x_2,w)\}\le1$, $v_1 \in S_n(o)$, and $x_2 \in S_{n-2}(o)$, we have $w \in S_{n-1}(o)$. By applying Lemma \ref{lem:4-cycle in 5 large graph} (1) to $(w_3,x_3,x_4,w)$, we have $d_X(w,x_3) \le 1$.

        We have $d_X(w_1,x_4)>1$ and $d_X(w_5,x_1)>1$ by applying Lemma \ref{lem:4-cycle in 5 large graph} (2) to $(w_1,w_2,x_2,x_4)$ and $(w_5,w_4,x_2,x_1)$ respectively.

        If $d_X(w,w_1) \le 1$, then by applying Lemma \ref{lem:4-cycle in 5 large graph} (1) to $(w_1,x_1,x_2,w)$, we have $d_X(w,x_1) \le 1$. Hence, (4) holds with $w$.
        
        If $d_X(w,x_1) \le 1$, then by applying Lemma \ref{lem:4-cycle in 5 large graph} (1) to $(v_1,w_1,x_1,w)$, we have $d_X(w,w_1) \le 1$. Hence, (4) holds with $w$.

        In the following, we assume $d_X(w,w_1) > 1$ and $d_X(w,x_1) > 1$. Then, the pair of $(w_2;v_1,w_1,x_1,x_2,w)$ and $(w;v_1,v_2,w_5,x_4,x_2,w_2)$ is a planar $(5,6)$-dwheel. Hence, all of $v_1,v_2,w_1,w_2,w,w_5,x_1,x_2,x_4$ have a common neighbor $\beta \in X^{(0)}$ by 7-location of $X$. By $\max\{d_X(v_1,\beta),d_X(x_1,\beta)\}\le1$, $v_1 \in S_n(o)$, and $x_1 \in S_{n-2}(o)$, we have $\beta\in S_{n-1}(o)$.

        By applying Lemma \ref{lem:4-cycle in 5 large graph} (1) to $(v_2,w_3,w_2,\beta)$, we have $d_X(\beta,w_3) \le 1$. Hence, we also have $d_X(\beta,w_4) \le 1$ and $d_X(\beta,x_3) \le 1$ by applying Lemma \ref{lem:4-cycle in 5 large graph} (1) to $(w_3,w_4,x_4,\beta)$ and $(w_3,x_3,x_4,\beta)$. Thus, (4) holds with $\beta$.
    \end{proof}

    Next, we prove $d_X(w_2,x_3)=1$. Suppose $d_X(w_2,x_3)>1$ for contradiction. Note $x_2\neq x_3$ by $d_X(w_2,x_2)=1$ and $d_X(w_2,x_3)>1$. Hence, we have $d_X(x_2,x_3)=1$ by $d_X(x_2,x_3)\le 1$. By applying Lemma \ref{lem:4-cycle in 5 large graph} (2) to $(x_1,w_2,w_3,x_3)$, we have $d_X(x_1,x_3)>1$. 
    
    Fix $y_1 \in S_{n-3}(o) \cap \lk_X(x_1,x_2)$ and $y_2 \in S_{n-3}(o) \cap \lk_X(x_2,x_3)$. By applying Lemma \ref{lem:diverging} to $(v_1,w_1,w_2,w_3,x_1,x_2,x_3,y_1,y_2)$, we have $d_X(y_1,y_2)>1$. On the other hand, by applying Lemma \ref{lem:absorbing} to $(v_1,v_2,w_2,w_3,w_4,w_5,x_2,x_3,x_4)$, we have $d_X(x_2,w_4)=d_X(x_2,x_4)=1$. Hence, by Claim \ref{claim:two pentagons}, all of $\{v_i\}_{i=1}^2, \{w_i\}_{i=1}^5, \{x_i\}_{i=1}^4$ have a common neighbor $\alpha \in S_{n-1}(o)$. In particular, we have $\{x_1,x_2,x_3\} \subset \lk_X(\alpha)$. Hence, by applying Lemma \ref{lem:regulating behavior 1} to $(\alpha,x_1,x_2,x_3,y_1,y_2)$, we have $d_X(y_1,y_2)=1$, which contradicts $d_X(y_1,y_2)>1$.

    Thus, we have shown $d_X(w_2,x_3)=1$. In the same way, we can also show $d_X(w_4,x_2)=1$. Hence, (3) holds. Also, since this implies $x_2,x_3 \in S_{n-1}(o) \cap \lk_X(w_2,w_3,w_4)$, we have $d_X(x_1,x_3)=1$ and $d_X(x_2,x_4)=1$ and $(w_2;v_1,w_1,x_1,x_3,w_3)$ and $(w_3;v_2,w_3,x_2,x_4,w_5)$ are 5-wheels by applying Lemma \ref{lem:regulating behavior 1} to $(v_1,w_1,w_2,w_3,x_1,x_3)$ and $(v_2,w_3,w_4,w_5,x_2,x_4)$ respectively. In particular, (5) holds and we have $d_X(w_1,x_3)>1$ and $d_X(w_5,x_2)>1$. Also, (4) holds by Claim \ref{claim:two pentagons}. We also have $d_X(w_1,x_4)>1$ and $d_X(w_5,x_1)>1$ by applying Lemma \ref{lem:4-cycle in 5 large graph} (2) to $(w_1,w_2,x_2,x_4)$ and $(w_5,w_4,x_3,x_1)$ respectively. Hence, (2) holds.
\end{proof}

\begin{cor}\label{cor:one floor down of edge}
    Let $o \in X^{(0)}$ and $n \in \NN$. For any $v_1,v_2 \in S_n(o)$ with $d_X(v_1,v_2)=1$ and any $w_1 \in S_{n-1}(o) \cap \lk_X(v_1)$ and $w_2 \in S_{n-1}(o) \cap \lk_X(v_2)$, one of (1), (2), and (3) holds.
    \begin{itemize}
        \item[(1)]
        $w_1 \in \lk_X(v_1,v_2)$.
        \item[(2)]
        $w_2 \in \lk_X(v_1,v_2)$.
        \item[(3)]
        There exists $w_{1.5} \in S_{n-1}(o) \cap \lk_X(v_1,v_2)$ such that $\{w_1,w_2\} \subset \N_1(w_{1.5})$.
    \end{itemize} 
    In particular, we have $d_X(w_1,w_2) \le 2$.
\end{cor}

\begin{proof}
    When $w_1 \in \lk_X(v_1,v_2)$ or $w_2 \in \lk_X(v_1,v_2)$, we have $d_X(w_1,w_2) \le 2$ by Proposition \ref{prop:Prop 3.2 GP25}. In the following, assume $\{w_1,w_2\} \cap \lk_X(v_1,v_2) = \emptyset$ i.e. $d_X(v_1,w_2)>1$ and $d_X(v_2,w_1)>1$. By Proposition \ref{prop:Prop 4.7 GP25}, there exists $w_{1.5} \in S_{n-1}(o) \cap \lk_X(v_1,v_2)$. Note $\max\{d_X(w_1,w_{1.5}), d_X(w_{1.5},w_2)\} \le 2$ by Proposition \ref{prop:Prop 3.2 GP25}.
    
    (I) When $d_X(w_1,w_{1.5}) \le 1$ and $d_X(w_{1.5},w_2) \le 1$, the case (3) holds with $w_{1.5}$.

    (II) When $d_X(w_1,w_{1.5}) > 1$ and $d_X(w_{1.5},w_2) \le 1$, there exists $w_{1.25} \in S_{n-1}(o) \cap \lk_X(v_1)$ such that $d_X(w_1,w_{1.25})=d_X(w_{1.25},w_{1.5})=1$ by Proposition \ref{prop:Prop 3.2 GP25}. By $d_X(v_1,w_2)>1$, we have $w_2 \notin \{w_{1.25}, w_{1.5}\}$. In particular, $d_X(w_{1,5},w_2)=1$. If $d_X(w_{1.25},w_2) \le 1$, then by applying Lemma \ref{lem:4-cycle in 5 large graph} (1) to $(v_1,v_2,w_2,w_{1.25})$, we have $d_X(v_2,w_{1.25})=1$, hence the case (3) holds with $w_{1.25}$. If $d_X(w_{1.25},w_2) > 1$, then by Proposition \ref{prop:Prop 4.7 GP25} and Lemma \ref{lem:regulating behavior 4}, $v_1,v_2,w_1,w_{1.25},w_{1.5},w_2$ have a common neighbor $\alpha \in S_{n-1}(o)$, hence the case (3) holds with $\alpha$. The case $d_X(w_1,w_{1.5}) \le 1$ and $d_X(w_{1.5},w_2) > 1$ can be shown similarly.
    
    (III) When $d_X(w_1,w_{1.5}) > 1$ and $d_X(w_{1.5},w_2) > 1$, there exist $w_{1.25} \in S_{n-1}(o) \cap \lk_X(v_1)$ and $w_{1.75} \in S_{n-1}(o) \cap \lk_X(v_2)$ such that $d_X(w_1,w_{1.25})=d_X(w_{1.25},w_{1.5})=d_X(w_{1.5},w_{1.75})=d_X(w_{1.75},w_2)=1$ by Proposition \ref{prop:Prop 3.2 GP25}. If $d_X(v_1,w_{1.75})=1$ (resp. $d_X(v_2,w_{1.25})=1$), then we have $w_{1.75} \in \lk_X(v_1,v_2)$ (resp. $w_{1.25} \in \lk_X(v_1,v_2)$), hence we can discuss in the same way as (II) by replacing $w_{1.5}$ by $w_{1.75}$ (resp. $w_{1.25}$). If $d_X(v_1,w_{1.75})>1$ and $d_X(v_2,w_{1.25})>1$, then by applying Lemma \ref{lem:4-cycle in 5 large graph} (2) to $(w_{1.25},v_1,v_2,w_{1.75})$, we have $d_X(w_{1.25},w_{1.75})>1$. Hence, by Proposition \ref{prop:Prop 4.7 GP25} and Lemma \ref{lem:two pentagons}, $v_1,v_2,w_1,w_{1.25},w_{1.5},w_{1.75},w_2$ have a common neighbor $\beta \in S_{n-1}(o)$. Thus, the case (3) holds with $\beta$.
\end{proof}

\begin{lem}\label{lem:3 pentagons on two floors}
    Let $o \in X^{(0)}$ and $n \in \NN$. Let $v_1,v_2 \in S_n(o)$, $w_1 \in S_{n-1}(o) \cap \lk_X(v_1)$, $w_2 \in S_{n-1}(o) \cap \lk_X(v_1,v_2)$, $w_3 \in S_{n-1}(o) \cap \lk_X(v_2)$, $x_1,x_2 \in S_{n-2}(o) \cap \lk_X(w_1)$, $x_3 \in S_{n-2}(o) \cap \lk_X(w_1,w_2,w_3)$, and $x_4,x_5 \in S_{n-2}(o) \cap \lk_X(w_3)$ satisfy $d_X(v_1,v_2)=d_X(w_1,w_2)=d_X(w_2,w_3)=d_X(x_1,x_2)=d_X(x_2,x_3)=d_X(x_3,x_4)=d_X(x_4,x_5)=1$ and $d_X(w_1,w_3)>1$. Then, we cannot have $\min\{d_X(x_1,x_3),d_X(x_2,x_4),d_X(x_3,x_5)\}>1$.
\end{lem}

\begin{proof}
    Suppose $\min\{d_X(x_1,x_3),d_X(x_2,x_4),d_X(x_3,x_5)\}>1$ for contradiction. By Lemma \ref{lem:n-gon in 3 floors} (2), $(w_2;v_1,w_1,x_3,w_3,v_2)$ is a 5-wheel. We have $d_X(w_1,x_4)>1$ and $d_X(w_3,x_2)>1$ by applying Lemma \ref{lem:regulating behavior 2} to $(w_1,x_1,x_2,x_3,x_4)$ and $(w_3,x_2,x_3,x_4,x_5)$ respectively. 
    
    Fix $y_1 \in S_{n-3}(o) \cap \lk_X(x_1,x_2)$, $y_2 \in S_{n-3}(o) \cap \lk_X(x_2,x_3)$, $y_3 \in S_{n-3}(o) \cap \lk_X(x_3,x_4)$, and $y_4 \in S_{n-3}(o) \cap \lk_X(x_4,x_5)$. By Lemma \ref{lem:regulating behavior 1}, we have $d_X(y_1,y_2)=d_X(y_3,y_4)=1$ and $(x_2;w_1,x_1,y_1,y_2,x_3)$ and $(x_4;w_3,x_3,y_3,y_4,x_5)$ are 5-wheels. By applying Lemma \ref{lem:regulating behavior 5} to $(w_1,x_1,x_2,x_3,y_1,y_2,y_3)$, we have $d_X(y_2,y_3) \le 1$.

    We will show $d_X(y_1,y_3)>1$. Suppose $d_X(y_1,y_3) \le 1$ for contradiction. By $d_X(x_3,y_1)>1$ and $d_X(x_3,y_3)=1$, we have $y_1 \neq y_3$, hence $d_X(y_1,y_3)=1$. By applying Lemma \ref{lem:4-cycle in 5 large graph} (1) to $(y_1,x_2,x_3,y_3)$, we have $d_X(x_2,y_3)=1$, hence $y_3 \in S_{n-3}(o) \cap \lk_X(x_2,x_3,x_4)$.    
    
    If $d_X(w_2,x_2)=1$ and $d_X(w_2,x_4)=1$, then it contradicts Lemma \ref{lem:regulating behavior 3} applied to $(w_1,w_2,x_1,x_2,x_3,x_4)$. Hence, we have either $d_X(w_2,x_2)>1$ or $d_X(w_2,x_4)>1$.

    Assume $d_X(w_2,x_2)>1$ without loss of generality. If $d_X(w_2,x_4)>1$, then the pair of $(w_2;w_3,v_2,v_1,w_1,x_3)$ and $(x_3;w_3,x_4,y_3,x_2,w_1,w_2)$ is a planar $(5,6)$-dwheel, and if $d_X(w_2,x_4)=1$, then the pair of $(w_2;w_3,v_2,v_1,w_1,x_3)$ and $(x_3;x_4,y_3,x_2,w_1,w_2)$ is a $(5,5)$-dwheel. In either case, this contradicts Lemma \ref{lem:dwheel vertically short} by $v_1 \in S_n(o)$ and $y_3 \in S_{n-3}(o)$.

    Hence, we have shown $d_X(y_1,y_3)>1$. We also have $d_X(y_2,y_4)>1$ in the same way. In particular, we have $y_2 \neq y_3$ by $d_X(y_1,y_2)=1$ and $d_X(y_1,y_3)>1$. Hence, $d_X(y_2,y_3)=1$ by $d_X(y_2,y_3) \le 1$.

    Fix $z_1 \in S_{n-4}(o) \cap \lk_X(y_1,y_2)$, $z_2 \in S_{n-4}(o) \cap \lk_X(y_2,y_3)$, $z_3 \in S_{n-4}(o) \cap \lk_X(y_3,y_4)$. We have $d_X(z_1,z_2)>1$ and $d_X(z_2,z_3)>1$ by applying Lemma \ref{lem:diverging} to $(w_1,x_1,x_2,x_3,y_1,y_2,y_3,z_1,z_2)$ and $(w_3,x_3,x_4,x_5,y_2,y_3,y_4,z_2,z_3)$ respectively. By applying Proposition \ref{prop:Prop 3.2 GP25} to $(y_2,z_1,z_2)$ and $(y_3,z_2,z_3)$ respectively, there exist $z_{1.5} \in S_{n-4}(o) \cap \lk_X(y_2)$, $z_{2.5} \in S_{n-4}(o) \cap \lk_X(y_3)$ such that $d_X(z_1,z_{1.5})=d_X(z_{1.5},z_2)=d_X(z_2,z_{2.5})=d_X(z_{2.5},z_3)=1$. By Lemma \ref{lem:diverging}, we have $\min\{d_X(y_1,z_{1.5}), d_X(z_{1.5},y_3)\}>1$ and $\min\{d_X(y_2,z_{2.5}), d_X(z_{2.5},y_4)\}>1$. Hence, we also have $d_X(z_{1.5},z_{2.5})>1$ by applying Lemma \ref{lem:4-cycle in 5 large graph} (2) to $(z_{1.5},y_2,y_3,z_{2.5})$.

    By applying Lemma \ref{lem:two pentagons} to $(y_2,y_3,z_1,z_{1.5},z_2,z_{2.5},z_3)$, all of $y_2,y_3,z_1,z_{1.5},z_2,z_{2.5},z_3$ have a common neighbor $z \in S_{n-4}(o)$. In particular, we have $z \in S_{n-4} \cap \lk_X(y_2,y_3)$ and $d_X(z_1,z) \le 1$. This contradicts Lemma \ref{lem:diverging} applied to $(w_1,x_1,x_2,x_3,y_1,y_2,y_3,z_1,z)$. 
\end{proof}

\section{Geometry of 7-located 5-systolic simplicial complexes with coloring}
\label{sec:Geometry of 7-located 5-systolic simplicial complexes with coloring}

In this section, we continue proving regulating properties of 7-located 5-systolic simplicial complexes. A difference from Section \ref{sec:Regulating behavior of 7-localted 5-systolic complexes} is that we color vertices by $A$ and $B$ based on the distance from a certain vertex as in Definition \ref{def:coloring}. This coloring puts a new regularity on the geometry when we go from one vertex to another. Results here will be used in Section \ref{sec:Fellow traveling property II: backward direction}. Readers can skip this section first and come back when they become necessary in Section \ref{sec:Fellow traveling property II: backward direction}.

\begin{defn}\label{def:coloring}
    Let $o \in X^{(0)}$, $p \in S_1(o)$, and $n \in \NN$. Define $A_n(o;p), B_n(o;p)$ by
    \begin{align*}
        A_n(o;p)&= \{v \in S_n(o)\mid d_X(v,p)>n-1\}\\
        B_n(o,p)&= \{v \in S_n(o)\mid d_X(v,p)=n-1\}.
    \end{align*}
\end{defn}

\begin{rem}\label{rem:S  =A cup B}
    Note $S_n(o) = A_n(o;p) \sqcup B_n(o;p)$ by $d_X(v,p) \ge d_X(v,o) - d_X(o,p) =n-1$ for any $v \in S_n(o)$.
\end{rem}

\begin{lem}\label{lem:basics of A_op B_op 1}
    Let $o \in X^{(0)}$, $p \in S_1(o)$, and $n \in \NN$ with $n \ge 2$. Let $v \in A_n(o;p)$. Then, for any $w \in S_{n-1}(o) \cap \lk_X(v)$, we have $w \in A_{n-1}(o;p)$.
\end{lem}

\begin{proof}
    Suppose $w \in B_{n-1}(o;p)$ for contradiction, then $d_X(w,p)=n-2$. By this and $d_X(v,w)=1$ (note $w \in \lk_X(v)$), we have $d_X(v,p) \le d_X(v,w)+d_X(w,p) \le n-1$. This contradicts $d_X(v,p)>n-1$ by $v \in A_n(o;p)$.
\end{proof}

\begin{lem}\label{lem:basics of A_op B_op 2}
    Let $o \in X^{(0)}$, $p \in S_1(o)$, and $n \in \NN$ with $n \ge 2$. Let $v \in B_n(o;p)$. Then, we have $B_{n-1}(o;p) \cap \lk_X(v) \neq \emptyset$.
\end{lem}

\begin{proof}
    Let $\gamma$ be a geodesic in $X$ from $v$ to $p$ and $e$ be the edge in $X$ from $p$ to $o$. By $d_X(v,o)=n$ and $|\gamma|=d_X(v,p)=n-1$, the path $\gamma \cdot e$ is geodesic. Let $w \in \gamma^{(0)}$ satisfy $d_X(v,w)=1$. Since $\gamma \cdot e$ is geodesic, we have $d_X(w,o)=n-1$ and $d_X(w,p)=n-2$. Hence, $w \in B_{n-1}(o;p) \cap \lk_X(v)$.
\end{proof}

\begin{lem}\label{lem:basics of A_op B_op 3}
    Let $o \in X^{(0)}$, $p \in S_1(o)$, and $n \in \NN$ with $n \ge 2$. Let $v_1 \in A_n(o;p)$, $v_2 \in S_n(o)$, $w_1 \in S_{n-1}(o) \cap \lk_X(v_1)$, and $w_2 \in B_{n-1}(o;p) \cap \lk_X(v_2)$ satisfy $d_X(v_1,v_2)=1$ and $d_X(w_1,v_2)>1$. Then, we have $d_X(w_1,w_2)>1$.
\end{lem}

\begin{proof}
    Note $w_2 \in A_{n-1}(o;p)$ by applying Lemma \ref{lem:basics of A_op B_op 1} to $v_1$. We have $w_1 \neq w_2$ by $A_{n-1}(o;p) \cap B_{n-1}(o;p) = \emptyset$. Suppose $d_X(w_1,w_2)=1$ for contradiction. By applying Lemma \ref{lem:4-cycle in 5 large graph} (1) to $(w_1,v_1,v_2,w_2)$, we have $d_X(v_1,w_2)=1$, hence $w_2 \in S_{n-1}(o) \cap \lk_X(v_1)$. By applying Lemma \ref{lem:basics of A_op B_op 1} to $v_1$, we have $w_2 \in A_{n-1}(o;p)$, which contradicts $w_2 \in B_{n-1}(o;p)$. Thus, $d_X(w_1,w_2)>1$.
\end{proof}

\begin{lem}\label{lem:basics of A_op B_op 5}
    Let $o \in X^{(0)}$, $p \in S_1(o)$, and $n \in \NN$ with $n \ge 2$. For any $v \in B_n(o;p)$, we have 
    $$B_{n-1}(o;p)\cap \lk_X(v) = S_{n-2}(p) \cap \lk_X(v) \neq \emptyset.$$
\end{lem}

\begin{proof}
    The inclusion $B_{n-1}(o;p)\cap \lk_X(v) \subset S_{n-2}(p) \cap \lk_X(v)$ follows by the definition of $B_{n-1}(o;p)$, and $S_{n-2}(p) \cap \lk_X(v) \neq \emptyset$ follows by $v \in B_n(o;p)$. To show the converse inclusion $B_{n-1}(o;p)\cap \lk_X(v) \supset S_{n-2}(p) \cap \lk_X(v)$, let $w \in S_{n-2}(p) \cap \lk_X(v)$. We have $d_X(w,o) \le d_X(w,p) + d_X(p,o)=(n-2)+1=n-1$. By $v \in B_n(o;p)$ and $w \in \lk_X(v)$, we also have $d_X(w,o)\ge d_X(v,o)-d_X(v,w)=n-1$. Hence, $d_X(w,o)=n-1$. This implies $w \in B_{n-1}(o;p)$.
\end{proof}

\begin{lem}\label{lem:basics of A_op B_op 4}
    Let $o \in X^{(0)}$, $p \in S_1(o)$, and $n \in \NN$. Let $v \in S_n(o)$, $w_1 \in A_{n-1}(o;p) \cap \lk_X(v)$, and $w_2 \in B_{n-1}(o;p) \cap \lk_X(v)$ satisfy $d_X(w_1,w_2)=1$. Then, for any $w_0 \in S_{n-1}(o) \cap \lk_X(v)$ with $d_X(w_0,w_1) \le 1$, we have $d_X(w_0,w_2) \le 1$.
\end{lem}

\begin{proof}
    Since the case $w_0=w_1$ is trivial, we assume $w_0\neq w_1$ in the following. Hence, $d_X(w_0,w_1)=1$. Suppose $d_X(w_0,w_2)>1$ for contradiction.

    Fix $x_1 \in S_{n-2}(o) \cap \lk_X(w_0,w_1)$ and $x_2 \in S_{n-2}(o) \cap \lk_X(w_1,w_2)$. By applying Lemma \ref{lem:regulating behavior 1} to $(v,w_0,w_1,w_2,x_1,x_2)$, we have $d_X(x_1,x_2)=1$ and $(w_1;v,w_0,x_1,x_2,w_2)$ is a 5-wheel. In particular, $n \ge 3$. By applying Lemma \ref{lem:basics of A_op B_op 1} to $w_1$, we have $\{x_1,x_2\} \subset A_{n-2}(o;p)$.

    Fix $x_3 \in B_{n-2}(o;p) \cap \lk_X(w_2)$, which is possible by applying Lemma \ref{lem:basics of A_op B_op 2} to $w_2$. Note $x_3 \notin \{x_1,x_2\}$ by $A_{n-2}(o;p) \cap B_{n-2}(o;p) = \emptyset$. By applying Lemma \ref{lem:regulating behavior 5} to $(v,w_0,w_1,w_2,x_1,x_2,x_3)$, we have $d_X(x_2,x_3) \le 1$, hence $d_X(x_2,x_3)=1$. By applying Lemma \ref{lem:basics of A_op B_op 3} to $(w_1,w_2,x_1,x_3)$, we have $d_X(x_1,x_3)>1$. Note $n-2 \ge 2$ by Lemma \ref{lem:diverging}.

    Fix $y_1 \in S_{n-3}(o) \cap \lk_X(x_1,x_2)$. Fix $y_2 \in B_{n-3}(o;p) \cap \lk_X(x_3)$, which is possible by applying Lemma \ref{lem:basics of A_op B_op 2} to $x_3$. If $d_X(x_2,y_2)=1$, then we have $y_2 \in A_{n-3}(o;p)$ by applying Lemma \ref{lem:basics of A_op B_op 1} to $x_2$, which contradicts $y_2 \in B_{n-3}(o;p)$. Hence, by applying Corollary \ref{cor:one floor down of edge} to $(x_2,x_3,y_1,y_2)$, there exists $y_{1.5} \in S_{n-3}(o) \cap \lk_X(x_2,x_3)$ such that $d_X(y_1,y_{1.5}) \le 1$. This contradicts $d_X(y_1,y_{1.5}) > 1$, which follows by applying Lemma \ref{lem:diverging} to $(v,w_0,w_1,w_2,x_1,x_2,x_3,y_1,y_{1.5})$. 
\end{proof}

\begin{cor}\label{cor:basics of A_op B_op 4}
    Let $o \in X^{(0)}$, $p \in S_1(o)$, and $n \in \NN$ with $n \ge 2$. Let $v \in B_n(o;p)$, then for any $w_1 \in S_{n-1}(o) \cap \lk_X(v)$, there exists $w_2 \in B_{n-1}(o) \cap \lk_X(v)$ such that $d_X(w_1,w_2) \le 1$.
\end{cor}

\begin{proof}
    By Lemma \ref{lem:basics of A_op B_op 2}, there exists $w_2' \in B_{n-1}(o;p) \cap \lk_X(v)$. If $d_X(w_1,w_2') \le 1$, then we can set $w_2=w_2'$.

    Assume $d_X(w_1,w_2') > 1$ in the following. By applying Proposition \ref{prop:Prop 4.7 GP25} to $(v,w_1,w_2)$, there exists $w_{1.5} \in S_{n-1}(o) \cap \lk_X(v)$ such that $d_X(w_1,w_{1.5}) = d_X(w_{1.5},w_2')=1$. If $w_{1.5} \in A_{n-1}(o;p)$, then we have $d_X(w_1,w_2') \le 1$ by applying Lemma \ref{lem:basics of A_op B_op 4} to $(v,w_1,w_{1.5},w_2')$, which contradicts the assumption $d_X(w_1,w_2') > 1$. Hence, $w_{1.5} \in B_{n-1}(o;p)$. Thus, we can set $w_2=w_{1.5}$.
\end{proof}

\begin{lem}\label{lem:basics of A_op B_op 6}
    Let $o \in X^{(0)}$, $p \in S_1(o)$, and $n \in \NN$. Let $v_1,v_2 \in S_n(o)$, $w_1 \in S_{n-1}(o) \cap \lk_X(v_1)$, $w_2 \in A_{n-1}(o;p) \cap \lk_X(v_1,v_2)$, and $w_3 \in B_{n-1}(o;p) \cap \lk_X(v_2)$ satisfy $d_X(v_1,v_2) = d_X(w_1,w_2) = d_X(w_2,w_3) = 1$ and $d_X(w_1,w_3)>1$. Then, for any $x_1 \in S_{n-2}(o) \cap \lk_X(w_1,w_2)$, we have $d_X(x_1,w_3)=1$. Also, $\min\{d_X(v_1,w_3), d_X(v_2,w_1) \} > 1$.
\end{lem}

\begin{proof}
    Define $\mathcal{A}$ as the set of all tuples $(n',v_1',v_2',w_1',w_2',w_3',x_1')$ where $n' \in \NN$ with $n' \ge 2$, $v_1',v_2' \in S_{n'}(o)$, $w_1' \in S_{n'-1}(o) \cap \lk_X(v_1')$, $w_2' \in A_{n'-1}(o;p) \cap \lk_X(v_1',v_2')$, $w_3' \in B_{n'-1}(o;p) \cap \lk_X(v_2')$, and $x_1' \in S_{n'-2}(o) \cap \lk_X(w_1',w_2')$ satisfy $d_X(v_1',v_2') = d_X(w_1',w_2') = d_X(w_2',w_3') = 1$, $d_X(w_1',w_3')>1$, and $d_X(x_1',w_3')>1$.
     
     Suppose $\mathcal{A} \neq \emptyset$ for contradiction and let $(n,v_1,v_2,w_1,w_2,w_3,x_1) \in \mathcal{A}$ satisfy $n = \min\{n' \mid (n',v_1',v_2',w_1',w_2',w_3',x_1') \in \mathcal{A}\}$. If $d_X(v_1,w_3)=1$, then it contradicts Lemma \ref{lem:basics of A_op B_op 4} applied to $(v_1,w_1,w_2,w_3)$ by $d_X(w_1,w_3)>1$. Hence, we have $d_X(v_1,w_3)>1$. Similarly, we have $d_X(v_2,w_1)>1$ by applying Lemma \ref{lem:basics of A_op B_op 4} to $(v_2,w_1,w_2,w_3)$.

     (I) When there exists $x_2 \in S_{n-2}(o) \cap \lk_X(w_2,w_3)$ such that $d_X(x_1,x_2)\le1$. By $d_X(x_1,w_3)>1$ and $d_X(x_2,w_3)=1$, we have $x_1 \neq x_2$, hence $d_X(x_1,x_2)=1$. By applying Lemma \ref{lem:basics of A_op B_op 1} to $w_2$, we have $x_2 \in A_{n-2}(o;p)$. By Corollary \ref{cor:basics of A_op B_op 4}, there exists $x_3 \in B_{n-2}(o;p) \cap \lk_X(w_3)$ such that $d_X(x_2,x_3) \le 1$. By $x_2 \in A_{n-2}(o;p)$ and $x_3 \in B_{n-2}(o;p)$, we have $x_2 \neq x_3$, which implies $d_X(x_2,x_3)=1$.
     
     We have $d_X(w_2,x_3)>1$. Indeed, if $d_X(w_2,x_3)=1$, then we have $x_3 \in A_{n-2}(o;p)$ by applying Lemma \ref{lem:basics of A_op B_op 1} to $w_2$, which contradicts $x_3 \in B_{n-2}(o;p)$. Hence, we also have $d_X(x_1,x_3)>1$ by applying Lemma \ref{lem:4-cycle in 5 large graph} (2) to $(x_1,w_2,w_3,x_3)$ respectively.

     Fix $y \in S_{n-3}(o) \cap \lk_X(x_1,x_2)$. By $(n-1,w_2,w_3,x_1,x_2,x_3,y) \in \mathcal{A}$ and by minimality of $n$, we have $d_X(y,x_3) = 1$. By Lemma \ref{lem:n-gon in 3 floors} (2) and Lemma \ref{lem:two floors apart}, if $d_X(w_1,x_2)>1$, then the pair of $(w_2;x_1,w_1,v_1,v_2,w_3,x_2)$ and $(x_2;x_1,y,x_3,w_3,w_2)$ is a planar $(6,5)$-dwheel, and if $d_X(w_1,x_2)=1$, then the pair of $(w_2;w_1,v_1,v_2,w_3,x_2)$ and $(x_2;x_1,y,x_3,w_3,w_2)$ is a $(5,5)$-dwheel. In either case, this contradicts Lemma \ref{lem:dwheel vertically short}.

     (II) When there exists no $x_2' \in S_{n-2}(o) \cap \lk_X(w_2,w_3)$ such that $d_X(x_1,x_2')\le1$. Fix $\widetilde{x}_2 \in B_{n-2}(o;p) \cap \lk_X(w_3)$, which is possible by Lemma \ref{lem:basics of A_op B_op 2}. By the assumption of case (II) and by applying Corollary \ref{cor:one floor down of edge} to $(w_2,w_3,x_1,\widetilde{x}_2)$, we have $\widetilde{x}_2 \in \lk_X(w_2,w_3)$. By applying Lemma \ref{lem:basics of A_op B_op 1} to $w_2$, we have $\widetilde{x}_2 \in A_{n-2}(o;p)$, which contradicts $\widetilde{x}_2 \in B_{n-2}(o;p)$.
\end{proof}

\begin{lem}\label{lem:basics of A_op B_op 7}
    Let $o \in X^{(0)}$, $p \in S_1(o)$, and $n \in \NN$. Let $v_1 \in A_n(o;p)$, $v_2 \in S_n(o)$, $w_1 \in S_{n-1}(o) \cap \lk_X(v_1)$, $w_2 \in S_{n-1}(o) \cap \lk_X(v_1,v_2)$, and $w_3 \in B_{n-1}(o;p) \cap \lk_X(v_2)$ satisfy $d_X(v_1,v_2) = d_X(w_1,w_2) = d_X(w_2,w_3) = 1$ and $d_X(w_1,w_3)>1$. Then, for any $x_1 \in S_{n-2}(o) \cap \lk_X(w_1)$, there exists $x_2 \in S_{n-2}(o) \cap \lk_X(w_1,w_2,w_3)$ such that $d_X(x_1,x_2) \le 1$.
\end{lem}

\begin{proof}
    Define $\mathcal{B}$ as the set of all tuples $(n',v_1',v_2',w_1',w_2',w_3',x_1')$ where $n' \in \NN$ with $n'\ge2$, $v_1' \in A_{n'}(o;p)$, $v_2' \in S_{n'}(o)$, $w_1' \in S_{n'-1}(o) \cap \lk_X(v_1')$, $w_2' \in S_{n'-1}(o) \cap \lk_X(v_1',v_2')$, $w_3' \in B_{n'-1}(o;p) \cap \lk_X(v_2')$, and $x_1' \in S_{n'-2}(o) \cap \lk_X(w_1')$ such that we have $d_X(v_1',v_2') = d_X(w_1',w_2') = d_X(w_2',w_3') = 1$ and $d_X(w_1',w_3')>1$, and for any $x_2' \in S_{n'-2}(o) \cap \lk_X(w_1',w_2',w_3')$, $d_X(x_1',x_2')>1$.

     Suppose $\mathcal{B} \neq \emptyset$ for contradiction and let $(n,v_1,v_2,w_1,w_2,w_3,x_1) \in \mathcal{B}$ satisfy $n = \min\{n' \mid (n',v_1',v_2',w_1',w_2',w_3',x_1') \in \mathcal{B}\}$. By applying Lemma \ref{lem:basics of A_op B_op 1} to $v_1$, we have $w_1,w_2 \in A_{n-2}(o;p)$.

     Fix $x_2 \in S_{n-2}(o) \cap \lk_X(w_1,w_2,w_3)$, which is possible by Lemma \ref{lem:basics of A_op B_op 6}. We have $d_X(x_1,x_2)>1$ by the definition of $\mathcal{B}$. Hence, there exists $x_{1.5} \in S_{n-2}(o) \cap \lk_X(w_1)$ such that $d_X(x_1,x_{1.5})=d_X(x_{1.5},x_2)=1$ by applying Proposition \ref{prop:Prop 3.2 GP25} to $(w_1,x_1,x_2)$. By applying Lemma \ref{lem:basics of A_op B_op 1} to $w_1$, we have $x_2 \in A_{n-2}(o;p)$.

     By Corollary \ref{cor:basics of A_op B_op 4}, there exists $x_3 \in B_{n-2}(o;p) \cap \lk_X(w_3)$ such that $d_X(x_2,x_3)\le 1$. By $x_2 \in A_{n-2}(o;p)$ and $x_3 \in B_{n-2}(o;p) \cap \lk_X(w_3)$, we have $x_2 \neq x_3$, hence $d_X(x_2,x_3) = 1$. We have $d_X(w_2,x_3)>1$. Indeed, if $d_X(w_2,x_3)=1$, then we have $x_3 \in A_{n-2}(o;p)$ by applying Lemma \ref{lem:basics of A_op B_op 1} to $w_2$, which contradicts $x_3 \in B_{n-2}(o;p)$. Hence, we also have $d_X(w_1,x_3)>1$ by applying Lemma \ref{lem:4-cycle in 5 large graph} (2) to $(w_1,w_2,w_3,x_3)$. We have $d_X(w_2,x_{1.5})>1$. Indeed, if $d_X(w_2,x_{1.5})=1$, then we have $x_{1.5} \in S_{n-2}(o) \cap \lk_X(w_1,w_2)$, hence $x_{1.5} \in \lk_X(w_1,w_2,w_3)$ by applying Lemma \ref{lem:basics of A_op B_op 6} to $(v_1,v_2,w_1,w_2,w_3,x_{1.5})$, which contradicts $(n,v_1,v_2,w_1,w_2,w_3,x_1) \in \mathcal{B}$ by $d_X(x_1,x_{1.5})=1$. Hence, we also have $d_X(x_{1.5},w_3)>1$ by applying Lemma \ref{lem:4-cycle in 5 large graph} (2) to $(x_{1.5},w_1,w_2,w_3)$.

     We claim $d_X(x_{1.5},x_3)>1$. Suppose $d_X(x_{1.5},x_3) \le 1$ for contradiction. By applying Lemma \ref{lem:basics of A_op B_op 1} to $w_1$, we have $x_{1.5} \in A_{n-2}(o,p)$. This and $x_3 \in B_{n-2}(o,p)$ imply $x_{1.5} \neq x_3$, hence $d_X(x_{1.5},x_3)=1$. Hence, the pair of $(w_2;w_1,v_1,v_2,w_3,x_2)$ and $(x_2;w_1,x_{1.5},x_3,w_3,w_2)$ is a $(5,5)$-dwheel. By 7-location of $X$, all of $v_1,v_2,w_1,w_2,w_3,x_{1.5},x_2,x_3$ have a common neighbor $w \in X^{(0)}$. By $v_1 \in S_n(o)$ and $x_{1.5} \in S_{n-2}(o)$, we have $w \in S_{n-1}(o) \cap \lk_X(v_1)$, hence $w \in A_{n-1}(o;p)$ by applying Lemma \ref{lem:basics of A_op B_op 1} to $v_1$. By $x_3 \in S_{n-2}(o) \cap \lk_X(w)$ and by applying Lemma \ref{lem:basics of A_op B_op 1} to $w$, we have $x_3 \in A_{n-1}(o;p)$, which contradicts $w_3 \in B_{n-1}(o;p)$. Thus, $d_X(x_{1.5},x_3)>1$.

     We next claim $S_{n-3}(o) \cap \lk_X(x_{1.5},x_2,x_3) = \emptyset$. Indeed, if there exists $y' \in S_{n-3}(o) \cap \lk_X(x_{1.5},x_2,x_3)$, then the pair $(w_2;w_1,v_1,v_2,w_3,x_2)$ and $(x_2;w_1,x_{1.5},y',x_3,w_3,w_2)$ is a planar $(5,6)$-wheel, which contradicts Lemma \ref{lem:dwheel vertically short}.

     Fix $y_1 \in S_{n-3}(o)\cap \lk_X(x_1,x_{1.5})$, $y_2 \in S_{n-3}(o)\cap \lk_X(x_{1.5},x_2)$, and $y_3 \in S_{n-3}(o)\cap \lk_X(x_2,x_3)$, which is possible by Proposition \ref{prop:Prop 4.7 GP25}. By applying Lemma \ref{lem:regulating behavior 1} to $(w_1,x_1,x_{1.5},x_2,y_1,y_2)$, we have $d_X(y_1,y_2)=1$ and $(x_{1.5};w_1,x_1,y_1,y_2,x_2)$ is a 5-wheel. Hence, by applying Lemma \ref{lem:regulating behavior 5} to this 5-wheel and $y_3$, we have $d_X(y_2,y_3) \le 1$. By this and $S_{n-3}(o) \cap \lk_X(x_{1.5},x_2,x_3) = \emptyset$, we have $d_X(y_2,y_3) = 1$. By $S_{n-3}(o) \cap \lk_X(x_{1.5},x_2,x_3) = \emptyset$, we also have $d_X(x_{1.5},y_3)>1$ and $d_X(x_3,y_2)>1$. Hence, $d_X(y_1,y_3)>1$ by applying Lemma \ref{lem:4-cycle in 5 large graph} (2) to $(y_1,x_{1.5},x_2,y_3)$. By applying Lemma \ref{lem:basics of A_op B_op 1} to $x_2$, we have $y_3 \in A_{n-3}(o;p)$.

     By using Corollary \ref{cor:basics of A_op B_op 4} as above, there exists $y_4 \in B_{n-3}(o;p) \cap \lk_X(x_3)$ such that $d_X(y_3,y_4)=1$. We have $d_X(x_2,y_4)>1$ by $x_2 \in A_{n-2}(o;p)$ and Lemma \ref{lem:basics of A_op B_op 1}. Hence, we also have $d_X(y_2,y_4)>1$ by applying Lemma \ref{lem:4-cycle in 5 large graph} (2) to $(y_2,x_2,x_3,y_4)$.

     Fix $z_1 \in S_{n-4}(o)\cap \lk_X(y_1,y_2)$. If for any $z_2' \in S_{n-4}(o)\cap \lk_X(y_2,y_3,y_4)$, we have $d_X(z_1,z_2') > 1$, then $(n-2,x_2,x_3,y_2,y_3,y_4,z_1) \in \mathcal{B}$, which contradicts the minimality of $n$. Hence, there exists $z_2 \in S_{n-4}(o)\cap \lk_X(y_2,y_3,y_4)$ such that $d_X(z_1,z_2) \le 1$. On the other hand, by applying Lemma \ref{lem:diverging} to $(w_1,x_1,x_{1.5},x_2,y_1,y_2,y_3,z_1,z_2)$, we have $d_X(z_1,z_2) > 1$, which contradicts $d_X(z_1,z_2) \le 1$.
\end{proof}

\begin{lem}\label{lem:basics of A_op B_op 8}
    Let $o \in X^{(0)}$, $p \in S_1(o)$, and $n \in \NN$. Let $v_1,v_2 \in S_n(o)$, $w_1 \in S_{n-1}(o) \cap \lk_X(v_1)$, $w_2 \in A_{n-1}(o;p) \cap \lk_X(v_1,v_2)$, $w_3 \in S_{n-1}(o) \cap \lk_X(v_2)$, $x_1,x_2 \in S_{n-2}(o) \cap \lk_X(w_1)$, $x_3 \in S_{n-2}(o) \cap \lk_X(w_1,w_2,w_3)$, $x_4 \in B_{n-2}(o;q) \cap \lk_X(w_3)$ satisfy $d_X(v_1,v_2) = d_X(w_1,w_2) = d_X(w_2,w_3) = d_X(x_1,x_2) = d_X(x_2,x_3) = d_X(x_3,x_4) = 1$. Then, we cannot have $\min\{d_X(w_1,w_3), d_X(x_1,x_3), d_X(x_2,x_4)\}>1$.
\end{lem}

\begin{proof}
    Suppose $\min\{d_X(w_1,w_3), d_X(x_1,x_3), d_X(x_2,x_4)\}>1$ for contradiction. We have $d_X(w_2,x_4)>1$. Indeed, if $d_X(w_2,x_4)=1$, then we have $x_4 \in A_{n-2}(o;p)$ by applying Lemma \ref{lem:basics of A_op B_op 1} to $w_2$, which contradicts $x_4 \in B_{n-2}(o;p)$. Hence, we also have $d_X(w_1,x_4)>1$ by applying Lemma \ref{lem:4-cycle in 5 large graph} (2) to $(w_1,w_2,w_3,x_4)$. By applying Lemma \ref{lem:basics of A_op B_op 1} to $w_2$, we have $x_3 \in A_{n-2}(o;p)$. This implies $d_X(w_3,x_2)>1$. Indeed, if $d_X(w_3,x_2)=1$, then it contradicts Lemma \ref{lem:basics of A_op B_op 4} applied to $(w_3,x_2,x_3,x_4)$.

     We have $S_{n-3}(o) \cap \lk_X(x_2,x_3,x_4) = \emptyset$. Indeed, if there exists $y' \in S_{n-3}(o) \cap \lk_X(x_2,x_3,x_4)$, then when $d_X(w_2,x_2)>1$ the pair $(w_2;w_1,v_1,v_2,w_3,x_3)$ and $(x_3;w_1,x_2,y',x_4,w_3,w_2)$ is a planar $(5,6)$-dwheel and when $d_X(w_2,x_2)=1$ the pair $(w_2;w_1,v_1,v_2,w_3,x_3)$ and $(x_3;x_2,y',x_4,w_3,w_2)$ is a $(5,5)$-dwheel, which contradicts Lemma \ref{lem:dwheel vertically short}.

     Fix $y_1 \in S_{n-3}(o)\cap \lk_X(x_1,x_2)$, $y_2 \in S_{n-3}(o)\cap \lk_X(x_2,x_3)$, and $y_3 \in S_{n-3}(o)\cap \lk_X(x_3,x_4)$, which is possible by Proposition \ref{prop:Prop 4.7 GP25}. By applying Lemma \ref{lem:regulating behavior 1} to $(w_1,x_1,x_2,x_3,y_1,y_2)$, we have $d_X(y_1,y_2)=1$ and $(x_2;w_1,x_1,y_1,y_2,x_3)$ is a 5-wheel. Hence, by applying Lemma \ref{lem:regulating behavior 5} to this 5-wheel and $y_3$, we have $d_X(y_2,y_3) \le 1$. By this and $S_{n-3}(o) \cap \lk_X(x_2,x_3,x_4) = \emptyset$, we have $y_2\neq y_3$, hence $d_X(y_2,y_3) = 1$. By $S_{n-3}(o) \cap \lk_X(x_2,x_3,x_4) = \emptyset$, we also have $d_X(x_4,y_2)>1$ and $d_X(x_2,y_3)>1$. Hence, $d_X(y_1,y_3)>1$ by applying Lemma \ref{lem:4-cycle in 5 large graph} (2) to $(y_1,x_2,x_3,y_3)$. By applying Lemma \ref{lem:basics of A_op B_op 1} to $x_3$, we have $y_3 \in A_{n-3}(o;p)$.

     By Corollary \ref{cor:basics of A_op B_op 4}, there exists $y_4 \in B_{n-3}(o;p) \cap \lk_X(x_4)$ such that $d_X(y_3,y_4)\le 1$. By $y_3 \in A_{n-3}(o;p)$ and $y_4 \in B_{n-3}(o;p)$, we have $y_3 \neq y_4$, hence $d_X(y_3,y_4) = 1$. By $x_3 \in A_{n-2}(o;p)$ and Lemma \ref{lem:basics of A_op B_op 4}, we have $d_X(x_3,y_4)>1$. Hence, we also have $d_X(y_2,y_4)>1$ by applying Lemma \ref{lem:4-cycle in 5 large graph} (2) to $(y_2,x_3,x_4,y_4)$.

     Fix $z_1 \in S_{n-4}(o) \cap \lk_X(y_1,y_2)$. By applying Lemma \ref{lem:basics of A_op B_op 7} to $(x_3,x_4,y_2,y_3,y_4,z_1)$, there exists $z_2 \in S_{n-4}(o) \cap \lk_X(y_2,y_3,y_4)$ such that $d_X(z_1,z_2) \le 1$. On the other hand, by applying Lemma \ref{lem:diverging} to $(w_1,x_1,x_2,x_3,y_1,y_2,y_3,z_1,z_2)$, we have $d_X(z_1,z_2) > 1$, which contradicts $d_X(z_1,z_2) \le 1$.
\end{proof}

\begin{lem}\label{lem:basics of A_op B_op 9}
    Let $o \in X^{(0)}$, $p \in S_1(o)$, and $n \in \NN$. Let $v_1 \in A_n(o;p)$, $v_2 \in S_n(o)$, $w_1,w_2 \in S_{n-1}(o) \cap \lk_X(v_1)$, $w_3 \in S_{n-1}(o) \cap \lk_X(v_1,v_2)$, $w_4 \in B_{n-1}(o;p) \cap \lk_X(v_2)$ satisfy $d_X(v_1,v_2) = d_X(w_1,w_2) = d_X(w_2,w_3) = d_X(w_3,w_4) = 1$. Then, we cannot have $\min\{d_X(w_1,w_3), d_X(w_2,w_4)\} >1$.
\end{lem}

\begin{proof}
    Suppose $\min\{d_X(w_1,w_3), d_X(w_2,w_4)\} >1$ for contradiction. Note $d_X(v_1,w_4)>1$ by applying Lemma \ref{lem:regulating behavior 2} to $(v_1,w_1,w_2,w_3,w_4)$. Fix $x_1 \in S_{n-2}(o) \cap \lk_X(w_1,w_2)$, which is possible by Proposition \ref{prop:Prop 4.7 GP25}. By Lemma \ref{lem:regulating behavior 4}, there exists $x_2 \in S_{n-2}(o) \cap \lk_X(w_2,w_3,w_4)$ such that $d_X(x_1,x_2)=1$ and all of $\{v_i\}_{i=1}^2, \{w_i\}_{i=1}^4, \{x_i\}_{i=1}^2$ have a common neighbor $w \in S_{n-1}(o)$. Note $w \in S_{n-1}(o) \cap \lk_X(v_1)$ and $x_1,x_2 \in S_{n-2}(o) \cap \lk_X(w)$. Also, $d_X(w,w_4)=1$ since we have $w \neq w_4$ by $d_X(v_1,w_4)>1$ and $d_X(v_1,w)=1$. By applying Lemma \ref{lem:basics of A_op B_op 1} to $v_1$, we have $\{w,w_1,w_2,w_3\} \subset A_{n-1}(o;p)$. By applying Lemma \ref{lem:basics of A_op B_op 1} to $w_2$, we have $\{x_1,x_2\} \subset A_{n-2}(o;p)$. 
     
    By Corollary \ref{cor:basics of A_op B_op 4}, there exists $x_3 \in B_{n-2}(o;p)\cap \lk_X(w_4)$ such that $d_X(x_2,x_3)\le 1$. By $x_2 \in A_{n-2}(o;p)$ and $x_3 \in B_{n-2}(o;p)$, we have $x_2 \neq x_3$, hence $d_X(x_2,x_3) = 1$. We have $d_X(w,x_3)>1$. Indeed, if $d_X(w,x_3)=1$, then we have $x_3 \in A_{n-2}(o;p)$ by applying Lemma \ref{lem:basics of A_op B_op 1} to $w$, which contradicts $x_3 \in B_{n-2}(o;p)$. Also, $d_X(w_4,x_1)>1$ by Lemma \ref{lem:regulating behavior 4}. Hence, we have $d_X(x_1,x_3)>1$ by applying Lemma \ref{lem:4-cycle in 5 large graph} (2) to $(x_1,w,w_4,x_3)$. Similarly, we have $d_X(w_3,x_3)>1$ by $w_3 \in A_{n-1}(o;p)$ and Lemma \ref{lem:basics of A_op B_op 1} and this also implies $d_X(w_2,x_3)>1$ by applying Lemma \ref{lem:4-cycle in 5 large graph} (2) to $(w_2,w_3,w_4,x_3)$.

     By applying Lemma \ref{lem:basics of A_op B_op 6} to $(w,w_4,x_1,x_2,x_3)$, there exists $y \in S_{n-3}(o) \cap \lk_X(x_1,x_2,x_3)$. The pair of $(w_3;w_2,v_1,v_2,w_4,x_2)$ and $(x_2;w_2,x_1,y,x_3,w_4,w_3)$ is a planar $(5,6)$-dwheel. This contradicts Lemma \ref{lem:dwheel vertically short}.
\end{proof}

\section{Nebulae of simplicial complexes}
\label{sec:Intersection of maximal simplices}

In this section, we introduce nebulae and nebular graphs and study their basic properties. We then show that the projection of a simplex is a nebula in Lemma \ref{lem:basics of P_o(sigma)}. This allows us apply the projection to its core and repeat this procedure. Hence, we get a sequence of nebulae, which becomes a path in the nebular graph as in Remark \ref{rem:nebular path}.

We start by defining nebulae.

\begin{defn}\label{def:nebula}
    Let $X$ be a simplical complex. For a subcomplex $A$ of $X$, we denote by $C(A)$ the intersection of all maximal simplices of $A$. We call a subcomplex $A$ of $X$ a \emph{nebula} if $C(A) \neq \emptyset$. We call $C(A)$ the \emph{core} of the nebula $A$.
\end{defn}

\begin{rem}\label{rem:0-skeleton of C(A)}
    We will often identify $C(A)$ with its 0-simplices and denote $C(A)^{(0)}$ by $C(A)$ by abuse of notation.
\end{rem}

Lemma \ref{lem:interseciton of maximal simplices} below is an important characterization of the core of a nebula, which will be used throughout the rest of this paper.

\begin{lem}\label{lem:interseciton of maximal simplices}
    Let $X$ be a simplicial complex and $A$ is a finite dimensional subcomplex of $X$. Then, $C(A) = \{a \in A^{(0)} \mid \forall\,b \in A^{(0)},\, d_X(a,b) \le 1\}$.
\end{lem}

\begin{proof}
Let $a \in C(A)$ and $b \in A$ be 0-simplices. Since $A$ is finite dimensional, there exists a maximal simplex $\tau$ in $A$ such that $b \in \tau$. By the definition of $C(A)$, we have $a \in C(A) \subset \tau$. Thus, $d_X(a,b) \le 1$ by $\{a,b\} \subset \tau$.

To show the converse inclusion, let a 0-simplex $a \in A$ satisfy $d_X(a,b) \le 1$ for any 0-simplex $b \in A$. Then, for any maximal simplex $\tau$ in $A$, $\{a\} \cup \tau$ span a simplex. By maximality of $\tau$, we have $a \in \tau$. Thus, $a \in C(A)$.
\end{proof}

Next, we define the nebular graph of a simplicial complex, which we will use to extract automatic structures of 7-located 5-systolic groups in Remark \ref{rem:nebular path}.

\begin{defn}\label{def:nebular graph}
    Let $X$ be a simplical complex. Define an undirected simple (i.e. no loop or multiple edges) graph $Y$ as follows. The vertex set $Y^{(0)}$ is the set of all nebulae of $X$. For distinct $\alpha, \beta \in Y^{(0)}$, $\alpha$ and $\beta$ are connected by an edge if and only if $C(\alpha)\cup C(\beta)$ spans a simplex in $X$. We call the graph $Y$ the \emph{nebular graph} of $X$.
\end{defn}

Note that $C(\alpha)$ and $C(\beta)$ above don't need to be disjoint.

\begin{rem}\label{rem:embed into nebular graph}
    We have a natural injection $\iota \colon X^{(0)} \to Y^{(0)}$ since simplices of $X$ are nebulae. The map $\iota$ naturally extends to a graph embedding from the 1-skeleton of $X$ to $Y$.
\end{rem}

Lemma \ref{lem:nebular graph connected} and Lemma \ref{lem:nebular graph} below are basic properties of the nebular graph.

\begin{lem}\label{lem:nebular graph connected}
    Let $X$ be a simplicial complex and $Y$ be the nebular graph of $X$. Then, $X$ is connected if and only if $Y$ is connected.
\end{lem}

\begin{proof}
    Suppose that $X$ is connected. For any $\alpha, \beta \in Y^{(0)}$, fix $x \in C(\alpha)$ and $y \in C(\beta)$ and take a path $x=x_0,\cdots,x_n=y$ from $x$ to $y$ in $X$, where $x_i \in X^{(0)}$, then $(\alpha,x_0.\cdots,x_n,\beta)$ is a path in $Y$. Hence, $Y$ is connected.

Conversely, suppose that $Y$ is connected. For any $x,y \in X^{(0)}$, there exists a path $\iota(x) = \alpha_0,\cdots,\alpha_n=\iota(y)$ in $Y$. For each $i$, fix $x_i \in C(\alpha_i)$, then $x=x_0,\cdots,x_n=y$ is a path $X$. Hence, $X$ is connected.
\end{proof}

In Lemma \ref{lem:nebular graph} below, $\alpha^{(0)}, \beta^{(0)}$ are subsets of $X$ in $d_X(\alpha^{(0)},\beta^{(0)})$ and $\alpha, \beta$ are vertices of $Y$ in $d_Y(\alpha,\beta)$.

\begin{lem}\label{lem:nebular graph}
    Let $X$ be a connected simplicial complex and $Y$ be the nebular graph of $X$. The following holds.
    \begin{itemize}
        \item[(1)]
        For any $\alpha, \beta \in Y^{(0)}$, we have $d_X(\alpha^{(0)},\beta^{(0)}) \le d_Y(\alpha,\beta)$. If $\alpha$ and $\beta$ are finite dimensional, then we also have $d_Y(\alpha,\beta) \le 4+ d_X(\alpha^{(0)},\beta^{(0)})$.
        \item[(2)]
        The graph embedding $\iota \colon X \to Y$ is isometric and we have $Y=\N_1(\iota(X))$.
        \item[(3)]
        If a group $G$ acts geometrically on $X$, then $G$ acts geometrically on $Y$.
    \end{itemize}
\end{lem}

\begin{proof}
(1) For any $\alpha, \beta \in Y^{(0)}$, let $\alpha=\alpha_0,\cdots,\alpha_n=\beta$ be a geodesic path in $Y$, where $\alpha_i \in Y^{(0)}$. Fix $c_i \in C(\alpha_i)$ for each $i$, then $d_X(c_i,c_{i+1}) \le 1$ for any $i$ since $C(\alpha_i)\cup C(\alpha_{i+1})$ spans a simplex in $X$. This implies $d_X(\alpha^{(0)},\beta^{(0)}) \le d_Y(\alpha,\beta)$.

    On the other hand, for any $\alpha, \beta \in Y^{(0)}$, there exist $x_0 \in \alpha^{(0)}$ and $y_0 \in \beta^{(0)}$ such that $d_X(x_0, y_0) = d_X(\alpha^{(0)},\beta^{(0)})$. Fix 0-simplices $x_1 \in C(\alpha)$ and $y_1 \in C(\beta)$. Since $\alpha$ and $\beta$ are finite dimensional, we have $d_X(x_0,x_1) \le 1$ and $d_X(y_0,y_1) \le 1$ by Lemma \ref{lem:interseciton of maximal simplices}. Hence, we have
    \begin{align}\label{eq:main thm 2}
    \begin{array}{rcl}
        d_Y(\alpha,\beta) 
        &\le& d_Y(\alpha,x_1) + d_Y(x_1,y_1) + d_Y(y_1,\beta)
        \le 1+d_X(x_1,y_1)+1 \\
        &\le& 2+d_X(x_1,x_0) + d_X(x_0,y_0) + d_X(y_0,y_1) \\
        &\le& 4+ d_X(\alpha^{(0)},\beta^{(0)}).
    \end{array}
    \end{align}
    Here, $d_Y(x_1,y_1) \le d_X(x_1,y_1)$ follows from the proof of Lemma \ref{lem:nebular graph} (2) just below.

    (2) For any $x,y \in X^{(0)}$ and a path $x=x_0,\cdots,x_n=y$ in $X$, $(\iota(x_0),\cdots,\iota(x_n))$ is a path in $Y$. This implies $d_Y(\iota(x),\iota(y)) \le d_X(x,y)$. The inequality $d_X(x,y) \le d_Y(\iota(x),\iota(y))$ follows from Lemma \ref{lem:nebular graph} (1). Hence, $\iota \colon X \to Y$ is isometric. For any $\alpha \in Y^{(0)}$ and $x \in C(\alpha)$, we have $d_Y(\iota(x),\alpha) \le 1$. This implies $Y=\N_1(\iota(X))$.

    (3) Since the action $G \act X$ is geometric, the 1-skeleton of $X$ is uniformly locally finite. In particular, $X$ is finite dimensional. Hence, every nebula of $X$ is finite by Lemma \ref{lem:interseciton of maximal simplices}, and $Y$ is locally finite. Hence, properness of $G \act X$ implies properness of $G \act Y$. 
    
    Fix $x_0 \in X^{(0)}$. By cocompactness of $G\act X$, there exists $R \in \NN$ such that $X=\N_{R_1}(Gx_0)$. By Lemma \ref{lem:nebular graph} (2), we have $Y = \N_1 (\iota(X))$. Hence, we have $Y=\N_{R+1}(G\iota(x_0))$, which implies that $G \act Y$ cocompact.
\end{proof}

Now, we show that the projection of a simplex is a nebula. Lemma \ref{lem:regulating behavior 2} is the new key result that upgrades Lemma \ref{lem:diam of proj is 2} to Lemma \ref{lem:basics of P_o(sigma)}.

\begin{lem}\label{lem:basics of P_o(sigma)}
Let $X$ be a finite dimensional 7-located 5-systolic simplicial complex. Let $o \in X^{(0)}$ and $n \in \NN$ and let $\sigma$ be a simplex in $X$ such that $\sigma \subset S_n(o)$. Then, $S_{n-1}(o) \cap \lk_X(\sigma)$ is a nebula.
\end{lem}

\begin{proof}
Fix $v \in \sigma^{(0)}$. Suppose $C(S_{n-1}(o) \cap \lk_X(\sigma)) = \emptyset$ for contradiction, then for any $a \in S_{n-1}(o) \cap \lk_X(\sigma)$, there exists $b \in S_{n-1}(o) \cap \lk_X(\sigma)$ such that $d_X(a,b) > 1$. We will construct $(a_j)_{j=0}^\infty \subset  S_{n-1}(o) \cap \lk_X(\sigma)$ satisfying the conditions (i) and (ii) below by induction;
\begin{itemize}
    \item[(i)]
    For any $i \in \NN$ and $j < 2i$, $d_X(a_j,a_{2i})=1$,
    \item[(ii)]
    For any $i \in \NN$ and $j < 2i-1$, $d_X(a_j,a_{2i-1})>1$.
\end{itemize}
 Fix $a_0 \in S_{n-1}(o) \cap \lk_X(\sigma)$, which is possible by Proposition \ref{prop:Prop 4.7 GP25}. By our assumption, there exists $a_1 \in S_{n-1}(o) \cap \lk_X(\sigma)$ such that $d_X(a_0,a_1) > 1$. By Lemma \ref{lem:diam of proj is 2}, there exists $a_2 \in S_{n-1}(o) \cap \lk_X(\sigma)$ such that $d_X(a_0,a_2) = d_X(a_2,a_1) = 1$. Hence, the conditions (i) and (ii) hold for $i=1$.
 
 Next, assume that $(a_j)_{j=0}^{2i} \subset  S_{n-1}(o) \cap \lk_X(\sigma)$ satisfying the conditions (i) and (ii) was constructed for $i \in \NN$. By applying the same argument as $a_0$ to $a_{2i}$, there exist $a_{2i+1},a_{2i+2} \in S_{n-1}(o) \cap \lk_X(\sigma)$ such that $d_X(a_{2i},a_{2i+1}) > 1$ and $d_X(a_{2i},a_{2i+2})=d_X(a_{2i+2},a_{2i+1})=1$. 
 
 We first show the condition (i) for $(a_j)_{j=0}^{2i+2}$. Suppose for contradiction that there exists $j \in \NNo$ with $j<2i$ such that $a_{2i+2} = a_j$. If $j=2j'$ with $j'\in\NNo$, then it contradicts Lemma \ref{lem:regulating behavior 2} applied to $v,a_{2i+1},a_{2i+2}(=a_{2j'}),a_{2i},a_{2j'+1}$ since we have $d_X(a_{2i},a_{2j'+1})=1$ and $d_X(a_{2j'},a_{2j'+1})>1$ by $2j'<2j'+1<2i$. If $j=2j'-1$ with $j'\in\NN$, then it contradicts Lemma \ref{lem:regulating behavior 2} applied to $v,a_{2i+1},a_{2i+2}(=a_{2j'-1}),a_{2i},a_{2j'-2}$ since we have $d_X(a_{2i},a_{2j'-2})=1$ and $d_X(a_{2j'-1},a_{2j'-2})>1$ by $2j'-2<2j'-1<2i$. Hence, we have $a_{2i+2} \neq a_j$ for any $j<2i$. Given $j \in \NNo$ with $j<2i$, if $d_X(a_{2i+2},a_j)>1$, then it contradicts Lemma \ref{lem:regulating behavior 2} applied to $v,a_{2i+1},a_{2i+2},a_{2i},a_j$ since we have $d_X(a_{2i},a_j)=1$ by $j<2i$. Hence, we have $d_X(a_{2i+2},a_j)=1$ for any $j<2i$. By this and $d_X(a_{2i},a_{2i+2})=d_X(a_{2i+2},a_{2i+1})=1$, the condition (i) holds for $(a_j)_{j=0}^{2i+2}$.
 
We next show the condition (ii) for $(a_j)_{j=0}^{2i+2}$. Note $a_{2i+1} \neq a_j$ for any $j \in \NNo$ with $j<2i$ since we have $d_X(a_{2i+1},a_{2i})>1$ and $d_X(a_j,a_{2i})=1$. Suppose for contradiction that there exists $j \in \NNo$ with $j<2i$ such that $d_X(a_{2i+1},a_j)=1$. If $j=2j'$ with $j'\in\NNo$, then it contradicts Lemma \ref{lem:regulating behavior 2} applied to $v,a_{2i+1},a_{2j'},a_{2i},a_{2j'+1}$, since we have $d_X(a_{2j'},a_{2i})=d_X(a_{2j'+1},a_{2i})=1$ and $d_X(a_{2j'},a_{2j'+1})>1$ by $2j'<2j'+1<2i$ and also have $d_X(a_{2i},a_{2i+1})>1$. If $j=2j'-1$ with $j'\in\NN$, then it contradicts Lemma \ref{lem:regulating behavior 2} applied to $v,a_{2i+1},a_{2j'-1},a_{2i},a_{2j'-2}$ since we have $d_X(a_{2j'-1},a_{2i})=d_X(a_{2i},a_{2j'-2})=1$ and $d_X(a_{2j'-1},a_{2j'-2})>1$ by $2j'-2<2j'-1<2i$. Hence, we have $d_X(a_{2i+1},a_j)>1$ for any $j<2i$. By this and $d_X(a_{2i},a_{2i+1})>1$, the condition (i) holds for $(a_j)_{j=0}^{2i+2}$.

Thus, we get an infinite sequence of 0-cubes $(a_{2i})_{i=0}^\infty$ that are pairwise adjacent. This contradicts that $X$ is finite dimensional. Thus, there exists $a \in S_{n-1}(o) \cap \lk_X(\sigma)$ such that for any $b \in S_{n-1}(o) \cap \lk_X(\sigma)$, we have $d_X(a,b) \le 1$. Hence, $C(S_{n-1}(o) \cap \lk_X(\sigma)) \neq \emptyset$ by Lemma \ref{lem:interseciton of maximal simplices}.
\end{proof}

Lemma \ref{lem:basics of P_o(sigma)} above allows us to repeat applying the projection to the core of a nebula as in Definition \ref{def:P_o(sigma)} and construct a nebular path.

\begin{defn}\label{def:P_o(sigma)}
Let $X$ be a finite dimensional 7-located 5-systolic simplicial complex. Let $o \in X^{(0)}$ and $n \in \NN$ and let $\sigma$ be a simplex in $X$ such that $\sigma \subset S_n(o)$. We define $P_o(\sigma) \subset X^{(0)}$ by
\begin{align*}
    P_o(\sigma)=C(S_{n-1}(o) \cap \lk_X(\sigma)).
\end{align*}
For $k \in \NNo$ with $k \le n$, we define $P_o^k(\sigma)$ by $P_o^k(\sigma) = P(P_o^{k-1}(\sigma))$ inductively on $k$, where we set $P_o^0(\sigma)=\sigma$. For $k > n$, we set $P_o^k(\sigma)=o$ for convenience.
\end{defn}

\begin{rem}
     By Lemma \ref{lem:basics of P_o(sigma)}, we have $P_o(\sigma) \neq \emptyset$. By Lemma \ref{lem:interseciton of maximal simplices}, we also have
     \begin{align*}
         P_o(\sigma)
        =
        \{a \in S_{n-1}(o) \cap \lk_X(\sigma) \mid \forall\,b \in S_{n-1}(o) \cap \lk_X(\sigma),\, d_X(a,b) \le 1\}.
     \end{align*}
\end{rem}

\begin{rem}\label{rem:nebular path}
    For $x,y \in X^{(0)}$ with $d_X(x,y)=n$, the sequence of nebulae 
    \begin{align*}
    \big\{S_{n-k-1}(o) \cap \lk_X(P_y^k(x))\big\}_{k=0}^n
    \end{align*}
    is a path from $x$ of $y$ in the nebular graph of $X$.
\end{rem}

In the following, we will prove that the nebular paths as in Remark \ref{rem:nebular path} form a regular path system satisfying fellow traveling property in Theorem \ref{thm:Thm1.1 Swi06}.

\section{Local recognizability}\label{sec:Local recognizability}

In this section, we show that the nebular paths introduced in Remark \ref{rem:nebular path} are locally recognizable, meaning that they are completely characterized by local conditions in Definition \ref{def:Property (L)}. The goal of this section is to prove Proposition \ref{prop:locally recognizable}, which we will combine with Proposition \ref{prop:regular path system} to get a regular path system.

In the rest of this section, let $X$ be a finite dimensional 7-located 5-systolic simplicial complex. Note that $X$ is 5-large by Lemma \ref{lem:7-loc 5-sys implies 5-large}.

\begin{defn}\label{def:Property (L)}
    Let $\alpha_0,\alpha_1,\alpha_2,\alpha_3$ be nebulae of $X$. We say that the tuple $(\alpha_0,\alpha_1,\alpha_2,\alpha_3)$ satisfies the \emph{Property (L)} if it satisfies the 3 conditions below.
    \begin{itemize}
        \item[(1)]
        For any $i,j$ with $0 \le i < j \le 3$, $x \in \alpha_i$, and $y \in \alpha_j$, we have $d_X(x,y) \ge j-i$.
        \item[(2)]
        For any $i \in \{0,1\}$, $\alpha_{i+1}=\lk_X(C(\alpha_i)) \cap \N_1(\alpha_{i+2})$ and $C(\alpha_{i+1})=\lk_X(C(\alpha_i)) \cap \lk_X(\alpha_{i+2})$.
        \item[(3)]
        $\alpha_1=\lk_X(C(\alpha_0)) \cap \N_2(\alpha_3)$.
    \end{itemize}
\end{defn}

\begin{rem}
    If a tuple $(\alpha_i)_{i=0}^3$ of nebulae satisfies Property (L), then $(\alpha_i)_{i=0}^3$ is a path in the nebular graph $Y$ of $X$ by Definition \ref{def:Property (L)} (2).
\end{rem}

\begin{rem}\label{rem:Property (L)}
    For any $i,j$ with $0 \le i < j \le 3$ and any $x \in \alpha_i$, there exists $y \in \alpha_j$ such that $d_X(x,y) \le j-i$ by Definition \ref{def:Property (L)} (2). by this and Definition \ref{def:Property (L)} (2), we have $d_X(x,y)=j-i$.
\end{rem}

\begin{prop}\label{prop:locally recognizable}
    Let $n \in \NN$ with $n \ge 3$ and let $(\alpha_i)_{i=0}^n$ be nebulae of $X$ such that $\alpha_0$ is a simplex and $\alpha_n$ is a 0-simplex. Then, (1) and (2) below are equivalent.
    \begin{itemize}
        \item[(1)]
        $(\alpha_k)_{k = i}^{i+3}$ satisfies Property (L) for any $i$ with $0 \le i \le n-3$.
        \item[(2)] 
        $\alpha_0 \subset S_n(\alpha_n)$ and for any $i \ge 0$, $\alpha_{i+1} = S_{n-i-1}(\alpha_{n}) \cap  \lk_X(C(\alpha_i))$ and $C(\alpha_i)=P_{\alpha_n}^i(\alpha_0)$.
    \end{itemize}
\end{prop}

\begin{proof}
    This follows by Lemma \ref{lem:proj is admissible} and Lemma \ref{lem:directed admissible seq. is proj.}.
\end{proof}

First, we prove that (2) implies (1).

\begin{lem}\label{lem:proj is admissible}
    Let $n \in \NN$ with $n \ge 3$ and $o \in X^{(0)}$. Let $\sigma \subset S_n(o)$ be a simplex. Let $(\alpha_i)_{i = 0}^n$ be defined by $\alpha_0=\sigma$ and $\alpha_i=S_{n-i}(o) \cap \lk_X(P^{i-1}_o(\sigma))$ for $i \ge 1$. Then, $(\alpha_k)_{k = i}^{i+3}$ satisfies Property (L) for any $i$ with $0 \le i \le n-3$.
\end{lem}

\begin{proof}
    The subcomplexes $(\alpha_i)_{i = 0}^n$ are nebulae by Lemma \ref{lem:basics of P_o(sigma)}. For any $i,j$ with $0 \le i < j \le n$, $x \in \alpha_i$, and $y \in \alpha_j$, we have $d_X(x,y) \ge d_X(x,o) - d_X(y,o) = (n-i) - (n-j) = j-i$. Hence, Definition \ref{def:Property (L)} (1) holds. Note for any $i \ge 0$, we have
    \begin{align}\label{eq:proj is admissible 0}
        C(\alpha_i)=P_o^i(\sigma).
    \end{align}

    Let $i \in \{0,\cdots,n-1\}$. For any $x \in \alpha_i$, $\{x\} \cup P_o^i(\sigma)$ spans a simplex by Lemma \ref{lem:interseciton of maximal simplices}. Hence, there exists $y \in S_{n-i-1}(o)\cap \lk_X(\{x\} \cup P_o^i(\sigma))$ by Proposition \ref{prop:Prop 4.7 GP25}. By $y \in S_{n-i-1}(o)\cap \lk_X(P_o^i(\sigma)) = \alpha_{i+1}$, we have 
    \begin{align}\label{eq:proj is admissible 1}
        \alpha_i \subset \N_1(\alpha_{i+1}).
    \end{align}
    
    By \eqref{eq:proj is admissible 0} and \eqref{eq:proj is admissible 1}, we have $\alpha_{i+1} \subset \lk_X(C(\alpha_i)) \cap \N_1(\alpha_{i+2})$ for any $i \ge 0$. The converse inclusion follows from $\N_1(S_{n-i}(o)) \cap \N_1(S_{n-i-2}(o)) \subset S_{n-i-1}(o)$. Hence, $\alpha_{i+1} = \lk_X(C(\alpha_i)) \cap \N_1(\alpha_{i+2})$.

    Let $w \in \lk_X(C(\alpha_i)) \cap \lk_X(\alpha_{i+2})$. Note $w \in S_{n-i-1}(o) \cap \lk_X(P_o^i(\sigma))$ by \eqref{eq:proj is admissible 0}. Fix $v \in C(\alpha_i)=P_o^i(\sigma)$. For any $w_1 \in \alpha_{i+1}\,(= S_{n-i-1}(o) \cap \lk_X(P_o^i(\sigma)))$, we have $d_X(v,w_1)=1$ by $\alpha_{i+1} \subset \lk_X(C(\alpha_i))$ and there exists $x \in \alpha_{i+2}$ such that $d_X(w_1,x)=1$ by \eqref{eq:proj is admissible 1}. We have $d_X(v,w)=d_X(w,x)=1$ by $w \in \lk_X(C(\alpha_i)) \cap \lk_X(\alpha_{i+2})$. Note $d_X(v,x)>1$ by Lemma \ref{lem:two floors apart}. By applying Lemma \ref{lem:4-cycle in 5 large graph} (1) to $(v,w,x,w_1)$, we have $d_X(w,w_1) \le 1$. This implies $w \in P_o^{i+1}(\sigma) = C(\alpha_{i+1})$ by Lemma \ref{lem:interseciton of maximal simplices}. Hence, $\lk_X(C(\alpha_i)) \cap \lk_X(\alpha_{i+2}) \subset C(\alpha_{i+1})$. The converse inclusion follows from \eqref{eq:proj is admissible 0}. Thus, $C(\alpha_{i+1}) = \lk_X(C(\alpha_i)) \cap \lk_X(\alpha_{i+2})$ and Definition \ref{def:Property (L)} (2) holds.

    For any $v' \in \alpha_{i+1}$, there exist $w' \in \alpha_{i+2}$ and $x' \in \alpha_{i+3}$ such that $d_X(v',w')=d_X(w',x')=1$, which is possible by applying \eqref{eq:proj is admissible 1} to $v'$ and then $w'$. This implies $\alpha_{i+1} \subset \lk_X(C(\alpha_i)) \cap \N_2(\alpha_{i+3})$. The converse inclusion follows by $\N_1(S_{n-i}(o)) \cap \N_2(S_{n-i-3}(o)) \subset S_{n-i-1}(o)$. Hence, $\alpha_{i+1} = \lk_X(C(\alpha_i)) \cap \N_2(\alpha_{i+3})$ and Definition \ref{def:Property (L)} (3) holds.
\end{proof}

Next, we prove that (1) implies (2).

\begin{lem}\label{lem:directed admissible seq. is proj.}
    Let $n \in \NN$ with $n \ge 3$ and let $(\alpha_i)_{i=0}^n$ be nebulae of $X$. Suppose that $\alpha_0$ is a simplex, $\alpha_n$ is a 0-simplex, and $(\alpha_k)_{k = i}^{i+3}$ satisfies Property (L) for any $i$ with $0 \le i \le n-3$. Then, $\alpha_0 \subset S_n(\alpha_n)$ and for any $i \ge 0$, $\alpha_{i+1} = S_{n-i-1}(\alpha_{n}) \cap  \lk_X(C(\alpha_i))$ and $C(\alpha_i)=P_{\alpha_n}^i(\alpha_0)$.
\end{lem}

\begin{proof}
Set $o=\alpha_n$. By Remark \ref{rem:Property (L)} (3), for any $i \in \{0,\cdots,3\}$, we have $\alpha_{n-i} \subset S_i(o)$. In particular, $\alpha_{n-1} \subset S_1(o) \cap \lk_X(C(\alpha_{n-2}))$. By $o=\alpha_n$, we also have
\begin{align*}
    S_1(o) \cap \lk_X(C(\alpha_{n-2})) = \lk_X(C(\alpha_{n-2})) \cap \lk_X(\alpha_n) = C(\alpha_{n-1}) \subset \alpha_{n-1}.
\end{align*}
Hence, $\alpha_{n-1} = C(\alpha_{n-1}) = S_1(o) \cap \lk_X(C(\alpha_{n-2}))$. The equality $\alpha_{n} = o = S_0(o) \cap \lk_X(C(\alpha_{n-1}))$ is straightforward.

Let $i \in \{2,\cdots,n\}$ and assume that for any $j$ with $0 \le j \le i$, we have $C(\alpha_{n-j}) \subset S_j(o)$ and $\alpha_{n-(j-1)} = S_{j-1}(o) \cap \lk_X(C(\alpha_{n-j}))$.

We first show $C(\alpha_{n-(i+1)}) \subset S_{i+1}(o)$. Let $v \in C(\alpha_{n-(i+1)})$. Note $C(\alpha_{n-i}) \subset S_i(o)$ by our assumption. By this and $v \in \lk_X(\alpha_{n-i})$ (see Definition \ref{def:Property (L)} (2)), we have $i-1 \le d_X(v,o) \le i+1$.

Suppose $d_X(v,o)=i-1$ for contradiction. This implies $v \in S_{i-1}(o) \cap \lk_X(\alpha_{n-i}) \subset S_{i-1}(o) \cap \lk_X(C(\alpha_{n-i})) = \alpha_{n-(i-1)}$, where the last equality is by our assumption. Hence, $v \in C(\alpha_{n-(i+1)}) \cap \alpha_{n-(i-1)}$, which contradicts Definition \ref{def:Property (L)} (1).

Suppose $d_X(v,o)=i$ for contradiction. Then, $\{v\}\cup C(\alpha_{n-i})$ is a simplex in $S_i(o)$. By Proposition \ref{prop:Prop 4.7 GP25}, there exists $\widetilde{w} \in S_{i-1}(o) \cap \lk_X(\{v\}\cup C(\alpha_{n-i}))$. This implies $\widetilde{w} \in S_{i-1}(o) \cap \lk_X(C(\alpha_{n-i})) = \alpha_{n-(i-1)}$ by our assumption. Note $d_X(v,\widetilde{w})=1$. This contradicts that Definition \ref{def:Property (L)} (1) implies $d_X(v,\widetilde{w}) \ge 2$ by $v \in C(\alpha_{n-(i+1)})$ and $\widetilde{w} \in \alpha_{n-(i-1)}$.

Thus, we have shown $d_X(v,o)=i+1$. Hence, $C(\alpha_{n-(i+1)}) \subset S_{i+1}(o)$. This also implies $\alpha_{n-i} \subset S_i(o)$. 

Indeed, let $w' \in \alpha_{n-i}$. By $\alpha_{n-i} \subset \lk_X(C(\alpha_{n-(i+1)})))$ and $C(\alpha_{n-(i+1)})) \subset S_{i+1}(o)$, we have $d_X(w',o) \ge i$. Since we have $\alpha_{n-i} \subset \N_1(\alpha_{n-(i-1)})$ by Definition \ref{def:Property (L)} (2) and $\alpha_{n-(i-1)} = S_{i-1}(o) \cap \lk_X(C(\alpha_{n-i})) \subset S_{i-1}(o)$ by our assumption, we also have $d_X(w',o) \le i$. Thus, $d_X(w',o)=i$. This shows $\alpha_{n-i} \subset S_i(o)$.

Next, we prove $S_i(o) \cap \lk_X(C(\alpha_{n-(i+1)})) = \alpha_{n-i}$. For this, we first prove the following claim;
\begin{align}\label{eq:directed admissible seq. is proj. 0}
    \text{for any $w \in S_i(o) \cap \lk_X(C(\alpha_{n-(i+1)})))$ with $C(\alpha_{n-i}) \subset \N_1(w)$, we have $w \in \alpha_{n-i}$.}
\end{align}
Let $w \in S_i(o) \cap \lk_X(C(\alpha_{n-(i+1)})))$ with $C(\alpha_{n-i}) \subset \N_1(w)$. Since $\{w\}\cup C(\alpha_{n-i})$ is a simplex in $S_i(o)$, there exists $x \in S_{i-1}(o) \cap \lk_X(\{w\}\cup C(\alpha_{n-i}))$. This implies $x \in S_{i-1}(o) \cap \lk_X(C(\alpha_{n-i})) = \alpha_{n-(i-1)}$ by our assumption. Note $d_X(w,x)=1$. Hence, $w \in \lk_X(C(\alpha_{n-(i+1)}))) \cap \N_1(\alpha_{n-(i-1)}) = \alpha_{n-i}$ by Definition \ref{def:Property (L)} (2). This shows the claim \eqref{eq:directed admissible seq. is proj. 0}.

Note that for any $w \in P_o(C(\alpha_{n-(i+1)}))$, we have $\alpha_{n-i} \subset \N_1(w)$ by $\alpha_{n-i} \subset S_i(o) \cap \lk_X(C(\alpha_{n-(i+1)})))$ and Lemma \ref{lem:interseciton of maximal simplices}. Hence, we have $P_o(C(\alpha_{n-(i+1)})) \subset \alpha_{n-i}$ by the claim \eqref{eq:directed admissible seq. is proj. 0}. Moreover, for any $w \in P_o(C(\alpha_{n-(i+1)}))$ and $w' \in \alpha_{n-i}$, we have $d_X(w,w') \le 1$. This implies $P_o(C(\alpha_{n-(i+1)})) \subset C(\alpha_{n-i})$ by Lemma \ref{lem:interseciton of maximal simplices}.

Suppose for contradiction that there exist $w_1 \in C(\alpha_{n-i})$ and $w_2 \in S_i(o) \cap \lk_X(C(\alpha_{n-(i+1)}))$ such that $d_X(w_1,w_2) > 1$. Fix $v' \in C(\alpha_{n-(i+1)})$ and $w_{1.5} \in P_o(C(\alpha_{n-(i+1)}))$. By applying Lemma \ref{lem:interseciton of maximal simplices} to $w_{1.5}$, we have $d_X(w_1,w_{1.5})=d_X(w_{1.5},w_2)=1$. Fix $x_1 \in S_{i-1}(o) \cap \lk_X(w_{1.5},w_2)$, which is possible by Proposition \ref{prop:Prop 4.7 GP25}.

For any $x_0 \in S_{i-1}(o) \cap \lk_X(C(\alpha_{n-i}))$, we have $x_0 \in S_{i-1}(o) \cap \lk_X(w_1,w_{1.5})$ by $P_o(C(\alpha_{n-(i+1)})) \subset C(\alpha_{n-i})$. Hence, by applying Lemma \ref{lem:regulating behavior 1} to $(v',w_1,w_{1.5},w_2,x_0,x_1)$, we have $d_X(x_0,x_1)=1$. Note $x_0 \in S_{i-1}(o) \cap \lk_X(C(\alpha_{n-i})) = \alpha_{n-(i-1)}$ by our assumption. Hence, $\{x_1\}\cup C(\alpha_{n-(i-1)})$ is a simplex in $S_{i-1}(o)$. By Proposition \ref{prop:Prop 4.7 GP25}, there exists $y \in S_{i-2}(o) \cap \lk_X(\{x_1\}\cup C(\alpha_{n-(i-1)}))$. By our assumption, we have $y \in S_{i-2}(o) \cap \lk_X(C(\alpha_{n-(i-1)})) = \alpha_{n-(i-2)}$. Note $d_X(w_2,y)\le d_X(w_2,x_1) + d_X(x_1,y) =2$. Hence, we have $w_2 \in \lk_X(C(\alpha_{n-(i+1)})) \cap \N_2(\alpha_{n-(i-2)}) = \alpha_{n-i}$, where the equality of the sets follows by Definition \ref{def:Property (L)} (3). By $w_2 \in \alpha_{n-i}$ and $w_1 \in C(\alpha_{n-i})$, we have $d_X(w_1,w_2) \le 1$, which contradicts $d_X(w_1,w_2) > 1$.

Thus, for any $w_1' \in C(\alpha_{n-i})$ and $w_2' \in S_i(o) \cap \lk_X(C(\alpha_{n-(i+1)}))$, we have $d_X(w_1',w_2') \le 1$. By this and the claim \eqref{eq:directed admissible seq. is proj. 0}, we have $S_i(o) \cap \lk_X(C(\alpha_{n-(i+1)})) \subset \alpha_{n-i}$. Since we have shown the converse inclusion already, we have $S_i(o) \cap \lk_X(C(\alpha_{n-(i+1)})) = \alpha_{n-i}$.

Thus, by arguing inductively on $i$, we have $C(\alpha_{n-i}) \subset S_i(o)$ and $\alpha_{n-(i-1)} = S_{i-1}(o) \cap \lk_X(C(\alpha_{n-i}))$ for any $i \in \{1,\cdots,n\}$. Note $\alpha_0=C(\alpha_0)$ since $\alpha_0$ is a simplex by definition. Hence, we also have $P_o^i(\alpha_0) = P_o^{i-1}(P_o(\alpha_0)) = P_o^{i-1}(C(\alpha_1))=\cdots=P_o(C(\alpha_{i-1}))=C(\alpha_i)$ for any $i \in \{1,\cdots,n\}$.
\end{proof}

\section{Fellow traveling property I: forward direction}
\label{sec:Fellow traveling property I: forward direction}

In this section, we show fellow traveling property of the nebular paths introduced in Remark \ref{rem:nebular path} that corresponds to the condition (3) of Theorem \ref{thm:Thm1.1 Swi06}. The goal of this section is prove Proposition \ref{prop:fellow travel forward} whose proof is at the end of this section.

\begin{prop}\label{prop:fellow travel forward}
    Let $X$ be a finite dimensional 7-located 5-systolic simplicial complex. Let $a,b,o \in X^{(0)}$ with $d_X(a,b)=1$. Then, for any $k \in \NNo$, we have $d_X(P_o^k(a), P_o^k(b)) \le 3$.
\end{prop}

We will prove Proposition \ref{prop:fellow travel forward} by investigating the case $d_X(a,o)=d_X(b,o)$ first. Then, we will reduce the case $d_X(a,o) \neq d_X(b,o)$ to the case $d_X(a,o)=d_X(b,o)$ by adding a new vertex to the complex $X$. See the proof at the end for details.

As discussed briefly in Section \ref{sec:Introduction}, we identify finitely many patterns of the configurations of nebulae in Definition \ref{def:pattern I} and prove that these patterns transition from one to another as we repeat projections in Proposition \ref{prop:fellow travel I}. 

In the rest of this section, let $X$ be a finite dimensional 7-located 5-systolic simplicial complex. Note that $X$ is 5-large by Lemma \ref{lem:7-loc 5-sys implies 5-large}.

\begin{defn}\label{def:pattern I}
    Let $o \in X^{(0)}$ and $n \in \NNo$ and let $\sigma,\tau$ be simplices in $X$ such that $\sigma,\tau \subset S_n(o)$. We say that the pair $(\sigma,\tau)$ is
    \begin{itemize}
        \item[-]
        \emph{type 1} if $\sigma \cup \tau$ spans a simplex in $X$,
        \item[-]
        \emph{type 2} if we have $\sigma \cap \tau \neq \emptyset$,
        \item[-]
        \emph{type 3} if there exist $v \in S_{n+1}(o)$ and $w \in S_n(o)$ such that $\{w\}\cup\sigma \cup \tau \subset \lk_X(v)$ and $\sigma\cup\tau \subset \N_1(w)$.
        \item[-]
        \emph{type 3.5} if there exists $v \in S_n(o)$ such that $\sigma\cup\tau \subset \N_1(v)$.
    \end{itemize}
    We say that the pair $(P_o(\sigma), P_o(\tau))$ is
    \begin{itemize}
        \item[-]
        \emph{type 4} if there exist $v_1 \in \sigma^{(0)}$, $v_2 \in \tau^{(0)}$, and $w \in S_{n-1}(o) \cap \lk_X(\sigma) \cap \lk_X(\tau)$ such that $d_X(v_1,v_2)=1$ and $P_o(\sigma) \cup P_o(\tau) \subset \N_1(w)$.
    \end{itemize}
\end{defn}

Note that in type 4 above, we have $P_o(\sigma) \subset \lk_X(v_1)$ and $P_o(\tau) \subset \lk_X(v_2)$.

\begin{prop}\label{prop:fellow travel I}
Let $o \in X^{(0)}$ and $n \in \NN$ and let $\sigma,\tau$ be simplices in $X$ such that $\sigma,\tau \subset S_n(o)$.
\begin{itemize}
\item[(1)]
If the pair $(\sigma,\tau)$ is type 1 and not type 2, then $(P_o(\sigma), P_o(\tau))$ is type 4.
\item[(2)]
If the pair $(\sigma,\tau)$ is type 2, then $(P_o(\sigma), P_o(\tau))$ is type 3.
\item[(3)]
If the pair $(\sigma,\tau)$ is type 3 and not type 1, then one of (3-i) or (3-ii) below holds.
\begin{itemize}
    \item[(3-i)]
    $(P_o(\sigma), P_o(\tau))$ is type 1.
    \item[(3-ii)]
    $(P_o(\sigma), P_o(\tau))$ is type 3.5 and $(P_o^2(\sigma), P_o^2(\tau))$ is type 3.
\end{itemize}
\item[(4)]
If the pair $(P_o(\sigma),P_o(\tau))$ is type 4 and not type 1 nor type 2, then one of (4-i) or (4-ii) below holds
\begin{itemize}
    \item[(4-i)]
    $(P_o^2(\sigma), P_o^2(\tau))$ is type 1, 2, or 4.
    \item[(4-ii)]
    $(P_o^2(\sigma), P_o^2(\tau))$ and $(P_o^3(\sigma), P_o^3(\tau))$ are type 3.5 and $(P_o^4(\sigma), P_o^4(\tau))$ is type 3.
\end{itemize}
\end{itemize}
\end{prop}

\begin{proof}
    This follows by Lemma \ref{lem:fellow travel I type 1}, Lemma \ref{lem:fellow travel I type 2}, Lemma \ref{lem:fellow travel I type 3}, and Lemma \ref{lem:fellow travel I type 4}.
\end{proof}

We will prove each case of Proposition \ref{prop:fellow travel I} separately below. From Lemma \ref{lem:fellow travel I type 1} up to Lemma \ref{lem:fellow travel I type 4}, let $o \in X^{(0)}$ and $n \in \NN$ and let $\sigma,\tau$ be simplices in $X$ such that $\sigma,\tau \subset S_n(o)$.

\begin{lem}\label{lem:fellow travel I type 1}
    If the pair $(\sigma,\tau)$ is type 1 and not type 2, then $(P_o(\sigma), P_o(\tau))$ is type 4.
\end{lem}

\begin{proof}
    Since $(\sigma,\tau)$ is type 1 and not type 2, there exist $v_1 \in \sigma^{(0)}$ and $v_2 \in \tau^{(0)}$ such that $d_X(v_1,v_2)=1$. Fix $w \in P_o(\sigma\cup \tau)$, which exists by Lemma \ref{lem:basics of P_o(sigma)} since $\sigma\cup \tau$ spans a simplex. By applying Lemma \ref{lem:interseciton of maximal simplices} to every 0-simplex of $P_o(\sigma)$, we have $P_o(\sigma) \subset \N_1(w)$. Similarly, by applying Lemma \ref{lem:interseciton of maximal simplices} to every 0-simplex of $P_o(\tau)$, we have $P_o(\tau) \subset \N_1(w)$. Hence, $(P_o(\sigma), P_o(\tau))$ is type 4 with $(v_1,v_2,w)$.
\end{proof}

\begin{lem}\label{lem:fellow travel I type 2}
    If the pair $(\sigma,\tau)$ is type 2, then $(P_o(\sigma), P_o(\tau))$ is type 3.
\end{lem}

\begin{proof}
    Fix 0-simplices $v \in \sigma \cap \tau$ and $w \in P_o(v)$. Such $w$ exists by Lemma \ref{lem:basics of P_o(sigma)}. Since we have $P_o(\sigma) \subset S_{n-1}(o) \cap \lk_X(v)$ by $v \in \sigma$, we have $P_o(\sigma) \subset \N_1(w)$ by applying Lemma \ref{lem:interseciton of maximal simplices} to $w$. Similarly, we have $P_o(\tau) \subset \N_1(w)$ by $P_o(\tau) \subset S_{n-1}(o) \cap \lk_X(v)$ and by applying Lemma \ref{lem:interseciton of maximal simplices} to $w$. Thus, $(P_o(\sigma), P_o(\tau))$ is type 3 with $(v,w)$.
\end{proof}

\begin{lem}\label{lem:fellow travel I type 3}
    If the pair $(\sigma,\tau)$ is type 3 and not type 1, then one of (i) or (ii) below holds.
\begin{itemize}
    \item[(i)]
    $(P_o(\sigma), P_o(\tau))$ is type 1.
    \item[(ii)]
    $(P_o(\sigma), P_o(\tau))$ is type 3.5 and $(P_o^2(\sigma), P_o^2(\tau))$ is type 3.
\end{itemize}
\end{lem}

\begin{proof}    
    Let $v \in S_{n+1}(o)$ and $w_1 \in S_n(o)$ such that $\{w_1\}\cup\sigma \cup \tau \subset \lk_X(v)$ and $\sigma \cup \tau \subset \N_1(w_1)$. Since the pair $(\sigma,\tau)$ is not type 1, there exist $w_0 \in \sigma^{(0)}$ and $w_2 \in \tau^{(0)}$ such that $d_X(w_0,w_2)>1$. Note $d_X(w_0,w_1)=d_X(w_1,w_2)=1$. By Lemma \ref{lem:regulating behavior 1}, we have
    \begin{align}\label{eq:for fellow trav prop(3) -1}
        \forall\,x_1' \in S_{n-1}(o) \cap \lk_X(\{w_1\}\cup\sigma),\,\forall\,x_2' \in S_{n-1}(o) \cap \lk_X(\{w_1\}\cup\tau),\, d_X(x_1',x_2')=1.
    \end{align}
    Hence, $P_o(\{w_1\}\cup\sigma) \cup P_o(\{w_1\}\cup\tau)$ spans a simplex. 
    
    Also, by \eqref{eq:for fellow trav prop(3) -1}, if $P_o(\sigma) \subset S_{n-1}(o) \cap \lk_X(\{w_1\}\cup\sigma)$ and $P_o(\tau) \subset S_{n-1}(o) \cap \lk_X(\{w_1\}\cup\tau)$, then the pair $(P_o(\sigma),P_o(\tau))$ is type 1.  

    In the following, we assume $P_o(\tau) \not\subset S_{n-1}(o) \cap \lk_X(\{w_1\}\cup\tau)$ without loss of generality. Hence, there exists $x_3 \in P_o(\tau)$ such that $d_X(w_1,x_3)>1$ by $P_o(\tau) \subset S_{n-1}(o) \cap \lk_X(\tau)$. 
    
    Fix $x_1 \in P_o(\{w_1\}\cup\sigma)$ and $x_2 \in P_o(\{w_1\}\cup\tau)$. As noted above, we have $d_X(x_1,x_2)=1$ by $x_1 \in S_{n-1}(o) \cap \lk_X(\{w_1\}\cup\sigma)$ and $x_2 \in S_{n-1}(o) \cap \lk_X(\{w_1\}\cup\tau)$. Also, $\min\{d_X(w_0,x_2),d_X(w_2,x_1)\} > 1$ by Lemma \ref{lem:regulating behavior 1}.
    
    We also have $d_X(x_2,x_3)=1$ by $x_2 \in S_{n-1}(o) \cap \lk_X(\tau)$ and by applying Lemma \ref{lem:interseciton of maximal simplices} to $x_3$. We have $d_X(x_1,x_3)>1$ by applying Lemma \ref{lem:4-cycle in 5 large graph} (2) to $(x_1,w_1,w_2,x_3)$. Hence, by applying Lemma \ref{lem:diverging} to $(v,w_0,w_1,w_2,x_1,x_2,x_3)$, we have
    \begin{align}\label{eq:for fellow trav prop(3) 0}
        \forall\, y_1' \in S_{n-2}(o) \cap \lk_X(x_1,x_2),\, \forall\,y_2' \in S_{n-2}(o) \cap \lk_X(x_2,x_3),\, d_X(y_1',y_2')>1.
    \end{align}
    
    Fix $y_1 \in S_{n-2}(o)\cap \lk_X(P_o(\{w_1\}\cup\sigma) \cup P_o(\{w_1\}\cup\tau))$, $y_{1.5} \in P_o(x_2)$, and $y_2 \in S_{n-2}(o)\cap \lk_X(x_2,x_3)$. (Here, recall that $P_o(\{w_1\}\cup\sigma) \cup P_o(\{w_1\}\cup\tau)$ spans a simplex by \eqref{eq:for fellow trav prop(3) -1}.) Note $y_1 \in \lk_X(x_1,x_2)$. We have $d_X(y_1,y_{1.5})=d_X(y_{1.5},y_2)=1$ and $d_X(y_1,y_2)>1$ by \eqref{eq:for fellow trav prop(3) 0} and by applying Lemma \ref{lem:interseciton of maximal simplices} to $y_{1.5} \in P_o(x_2)$. We also have $d_X(x_1,y_{1.5})>1$ and $d_X(x_3,y_{1.5})>1$ by Lemma \ref{lem:diverging}.

    Fix  $z_1 \in S_{n-3}(o)\cap \lk_X(y_1,y_{1.5})$ and $z_2 \in S_{n-3}(o)\cap \lk_X(y_{1.5},y_2)$, which is possible by Lemma \ref{lem:basics of P_o(sigma)}. By applying Lemma \ref{lem:regulating behavior 1} to $(x_2,y_1,y_{1.5},y_2,z_1,z_2)$, we have $d_X(z_1,z_2)=1$ and $(y_{1.5};x_2,y_1,z_1,z_2,y_2)$ is a 5-wheel.
    
    We show $P_o(\sigma) \subset S_{n-1}(o) \cap \lk_X(\{w_1\}\cup\sigma)$. Suppose $P_o(\sigma) \not\subset S_{n-1}(o) \cap \lk_X(\{w_1\}\cup\sigma)$ for contradiction, then by the same argument as above, there exist $x_0 \in P_o(\sigma)$, $y_0 \in S_{n-2}(o) \cap \lk_X(x_0,x_1)$, and $y_{0.5} \in P_o(x_1)$ such that $d_X(w_1,x_0)>1$, $d_X(x_0,x_1)=d_X(y_0,y_{0.5})=d_X(y_{0.5},y_1)=1$ and $\min\{d_X(x_0,x_2),d_X(y_0,y_1),d_X(y_{0.5},x_2)\}>1$. By applying Lemma \ref{lem:4-cycle in 5 large graph} (2) to $(y_{0.5},x_1,x_2,y_{1.5})$, we have $d_X(y_{0.5},y_{1.5})>1$. By applying Lemma \ref{lem:two pentagons} to $(x_1,x_2,y_0,y_{0.5},y_1,y_{1.5},y_2)$, all of $x_1,x_2,y_0,y_{0.5},y_1,y_{1.5},y_2$ have a common neighbor $y \in S_{n-2}(o)$. In particular, we have $y \in S_{n-2}(o) \cap \lk_X(x_1,x_2)$ and $d_X(y,y_2) \le 1$. This contradicts \eqref{eq:for fellow trav prop(3) 0}. 
    
    Hence, we have shown $P_o(\sigma) \subset S_{n-1}(o) \cap \lk_X(\{w_1\}\cup\sigma)$. This implies
    \begin{align*}
        P_o(\sigma) \subset P_o(\{w_1\}\cup\sigma)
    \end{align*}
    by $\lk_X(\{w_1\}\cup\sigma) \subset \lk_X(\sigma)$ and by applying Lemma \ref{lem:interseciton of maximal simplices} to every 0-simplex of $P_o(\sigma)$. In particular, we have $y_1 \in S_{n-2}(o) \cap \lk_X(P_o(\sigma))$ and we retake $x_1$ such that $x_1 \in P_o(\sigma)$.
    
    We next show $x_2 \in P_o(\tau)$. Suppose $x_2 \not\in P_o(\tau)$ for contradiction, then by Lemma \ref{lem:interseciton of maximal simplices}, there exists $x_4 \in S_{n-1}(o)\cap \lk_X(\tau)$ such that $d_X(x_2,x_4)>1$. Note $x_4 \in \lk_X(w_2)$ by $w_2 \in \tau$, and $d_X(x_3,x_4)=1$ by applying Lemma \ref{lem:interseciton of maximal simplices} to $x_3 \in P_o(\tau)$. Fix $y_3 \in S_{n-2}(o)\cap \lk_X(x_3,x_4)$, which is possible by Lemma \ref{lem:basics of P_o(sigma)}. By applying Lemma \ref{lem:basics of P_o(sigma)} to $(w_2,x_2,x_3,x_4,y_2,y_3)$, we have $d_X(y_2,y_3)=1$ and $(x_3;w_2,x_2,y_2,y_3,x_4)$ is a 5-wheel. We have $d_X(y_{1.5},y_3)>1$ by applying Lemma \ref{lem:4-cycle in 5 large graph} (2) to $(y_{1.5},x_2,x_3,y_3)$. By applying Lemma \ref{lem:regulating behavior 4} to $(x_2,x_3,y_1,y_{1.5},y_2,y_3,z_1)$, there exists $z_2' \in S_{n-3}(o) \cap \lk_X(y_{1.5},y_2,y_3)$ such that $d_X(z_1,z_2')=1$. By Lemma \ref{lem:n-gon in 3 floors}, the pair of $(x_3;y_2,y_3,x_4,w_2,x_2)$ and $(y_2;x_3,y_3,z_2',y_{1.5},x_2)$ is a $(5,5)$-dwheel. This contradicts Lemma \ref{lem:dwheel vertically short} by $w_2 \in S_n(o)$ and $z_2' \in S_{n-3}(o)$. 

    Thus, we've shown $x_2 \in P_o(\tau)$. By $x_2 \in P_o(\{w_1\}\cup\tau)$, $P_o(\sigma) \subset S_{n-1}(o) \cap \lk_X(\{w_1\}\cup\sigma)$, and \eqref{eq:for fellow trav prop(3) -1}, we also have $P_o(\sigma) \subset \N_1(x_2)$. Hence, the pair $(P_o(\sigma), P_o(\tau))$ is type 3.5 with $x_2$.
    
    We next show $P_o^2(\sigma) \subset \N_1(y_{1.5})$. Suppose for contradiction that there exists $y_0' \in P_o^2(\sigma)$ such that $d_X(y_0',y_{0.5})>1$. Note $y_0' \in S_{n-2}(o) \cap \lk_X(x_1)$ since we retook $x_1 \in P_o(\sigma)$ by $P_o(\sigma) \subset P_o(\{w_1\}\cup\sigma)$. By $y_1 \in S_{n-2}(o) \cap \lk_X(P_o(\sigma))$ and by applying Lemma \ref{lem:interseciton of maximal simplices} to $y_0'$, we have $d_X(y_0',y_1)\le 1$. Since $d_X(y_0',y_{1.5})>1$ and $d_X(y_1,y_{1.5})=1$ imply $y_0' \neq y_1$, we moreover have $d_X(y_0',y_1)=1$. We also have $d_X(y_0',x_2)>1$. Indeed, if $d_X(y_0',x_2)=1$, then we have $y_0' \in S_{n-2}(o) \cap \lk_X(x_2)$, hence $d_X(y_0',y_{1.5}) \le 1$ by applying Lemma \ref{lem:interseciton of maximal simplices} to $y_{1.5} \in P_o(x_2)$, which contradicts our assumption on $y_0'$. Recall $d_X(x_1,y_{1.5})>1$ as well. By applying Lemma \ref{lem:regulating behavior 4} to $(x_1,x_2,y_0',y_1,y_{1.5},y_2,z_2)$, all of $x_1,x_2,y_0',y_1,y_{1.5},y_2,z_2$ have a common neighbor $y' \in S_{n-2}(o)$. In particular, we have $y' \in \lk_X(x_1,x_2)$ and $d_X(y',y_2) \le 1$, which contradicts \eqref{eq:for fellow trav prop(3) 0}. Thus, we've shown $P_o^2(\sigma) \subset \N_1(y_{1.5})$. 

    We also have $P_o^2(\sigma) \subset \lk_X(x_2)$. Indeed, let $y'' \in P_o^2(\sigma)$. If $y''=y_{1.5}$, then we have $d_X(y'',x_2)=d_X(y_{1.5},x_2)=1$. If $y'' \neq y_{1.5}$, then we have $d_X(y'',y_{1.5})=1$ by $P_o^2(\sigma) \subset \N_1(y_{1.5})$. 
    Hence, we have $d_X(y'',x_2)=1$ by applying Lemma \ref{lem:4-cycle in 5 large graph} (1) to $(x_1,x_2,y_{1.5},y'')$. Thus, $P_o^2(\sigma) \subset \lk_X(x_2)$.
     
    By $x_2 \in P_o(\tau)$, we have $P_o^2(\tau) \subset S_{n-2}(o) \cap \lk_X(x_2)$. Hence, by applying Lemma \ref{lem:interseciton of maximal simplices} to $y_{1.5} \in P_o(x_2)$, we have $P_o^2(\tau) \subset \N_1(y_{1.5})$. Thus, the pair $(P_o^2(\sigma), P_o^2(\tau))$ is type 3 with $(x_2,y_{1.5})$.
\end{proof}

\begin{lem}\label{lem:fellow travel I type 4}
    If the pair $(P_o(\sigma),P_o(\tau))$ is type 4 and not type 1 nor type 2, then one of (i) or (ii) below holds
\begin{itemize}
    \item[(i)]
    $(P_o^2(\sigma), P_o^2(\tau))$ is type 1, 2, or 4.
    \item[(ii)]
    $(P_o^2(\sigma), P_o^2(\tau))$ and $(P_o^3(\sigma), P_o^3(\tau))$ are type 3.5 and $(P_o^4(\sigma), P_o^4(\tau))$ is type 3.
\end{itemize}
\end{lem}

\begin{proof}
    Let $v_1 \in \sigma^{(0)}$, $v_2 \in \tau^{(0)}$, and $w_1 \in S_{n-1}(o) \cap \lk_X(\sigma) \cap \lk_X(\tau)$ satisfy $d_X(v_1,v_2)=1$ and $P_o(\sigma) \cup P_o(\tau) \subset \N_1(w_1)$. Note $w_1 \in \lk_X(v_1,v_2)$ by $v_1 \in \sigma$ and $v_2 \in \tau$.

    Since $(P_o(\sigma), P_o(\tau))$ is not type 1 nor type 2, we have $P_o(\sigma) \cap P_o(\tau) = \emptyset$ and there exist $w_0 \in P_o(\sigma)$ and $w_2 \in P_o(\tau)$ such that $d_X(w_0,w_2) > 1$. By applying Lemma \ref{lem:interseciton of maximal simplices} to $w_0$ and $w_2$, we have $d_X(w_0,w_1)=d_X(w_1,w_2)=1$.

    (I) When $w_1 \in P_o(\sigma)$. We have $w_1 \notin P_o(\tau)$ by $P_o(\sigma) \cap P_o(\tau) = \emptyset$. Hence, by $w_1 \in S_{n-1}(o) \cap \lk_X(\tau)$ and Lemma \ref{lem:interseciton of maximal simplices}, there exists $w_3 \in S_{n-1}(o) \cap \lk_X(\tau)$ such that $d_X(w_1,w_3)>1$. We have $w_3 \in \lk_X(v_2)$ by $v_2 \in \tau$ and $d_X(w_2,w_3) = 1$ by applying Lemma \ref{lem:interseciton of maximal simplices} to $w_2$. (Here, we also used $w_2 \neq w_3$ by $d_X(w_1,w_2)=1$ and $d_X(w_1,w_3)>1$.)
    
    Fix $x_1 \in S_{n-2}(o) \cap \lk_X(w_2,w_3)$. By applying Lemma \ref{lem:regulating behavior 4} to $(v_1,v_2,w_0,w_1,w_2,w_3,x_1)$, there exists $x_0 \in S_{n-2}(o) \cap \lk_X(w_0,w_1,w_2)$ such that $d_X(x_0,x_1)=1$. 
    
    Define $W_0$ by
    \begin{align}\label{eq:type 4 A}
        W_0=\{w_0' \in P_o(\sigma) \mid d_X(w_0',w_2) > 1\}.
    \end{align}
    
    For any $w_0' \in W_0$, we can argue in the same way as $w_0$ and get $x_{w_0'} \in S_{n-2}(o) \cap \lk_X(w_0',w_1,w_2)$ such that $d_X(x_{w_0'},x_1)=1$. By Lemma \ref{lem:regulating behavior 1}, we have $d_X(w_1,x_1)>1$. Hence, for any $w_0',w_0'' \in W_0$, we have $d_X(x_{w_0'}, x_{w_0''}) \le 1$ by applying Lemma \ref{lem:4-cycle in 5 large graph} (1) to $(w_1,x_{w_0'},x_1,x_{w_0''})$. Hence, by applying Lemma \ref{lem:find a common neighbor} to $W_0$, there exist $x_0' \in S_{n-2}(o) \cap \lk_X(W_0) \cap \lk_X(w_1,w_2)$ such that $d_X(x_0',x_1)=1$. 
    
    For any $w \in P_o(\sigma) \setminus W_0$, we have $d_X(w,w_2) = 1$ by $P_o(\sigma) \cap P_o(\tau) = \emptyset$. By $\{w_0,w\} \subset P_o(\sigma)$, we also have $d_X(w,w_0)=1$. (Here, we also used $w\neq w_0$ by $d_X(w,w_2)=1$ and $d_X(w_0,w_2)>1$.) Hence, by applying Lemma \ref{lem:4-cycle in 5 large graph} (1) to $(w_0,w,w_2,x_0')$, we have $d_X(w,x_0') = 1$. Thus, $x_0' \in \lk_X(P_o(\sigma))$.
    
    Define $W_2$ by
    \begin{align}\label{eq:type 4 B}
        W_2=\{w_2' \in P_o(\tau) \mid d_X(w_0,w_2') > 1\}.
    \end{align}
    
    For any $w_2' \in W_2$, we can argue in the same way as $w_2$ and get $x_{w_2'} \in S_{n-2}(o) \cap \lk_X(P_o(\sigma)) \cap \lk_X(w_1,w_2)$ such that $d_X(x_{w_2'},x_1)=1$. By $d_X(w_1,x_1)>1$, for any $w_2',w_2'' \in W_2$, we have $d_X(x_{w_2'}, x_{w_2''}) \le 1$ by applying Lemma \ref{lem:4-cycle in 5 large graph} (1) to $(w_1,x_{w_2'},x_1,x_{w_2''})$. Hence, by applying Lemma \ref{lem:find a common neighbor} to $W_2$, there exist $x_0'' \in S_{n-2}(o) \cap \lk_X(P_o(\sigma)) \cap \lk_X(W_2)$ such that $d_X(x_0'',x_1)=1$. 

    For any $w' \in P_o(\tau) \setminus W_2$, we have $d_X(w',w_0) = 1$ by $P_o(\sigma) \cap P_o(\tau) = \emptyset$. By $\{w',w_2\} \subset P_o(\tau)$, we also have $d_X(w',w_2)=1$. Hence, by applying Lemma \ref{lem:4-cycle in 5 large graph} (1) to $(w_0,w',w_2,x_0'')$, we have $d_X(w',x_0'') = 1$. Thus, $x_0'' \in S_{n-2}(o) \cap \lk_X(P_o(\sigma)) \cap \lk_X(P_o(\tau))$.

    We have $P_o^2(\sigma) \cup P_o^2(\tau) \subset \N_1(x_0'')$ by applying Lemma \ref{lem:interseciton of maximal simplices} to every 0-simplex of $P_o^2(\sigma)$ and $P_o^2(\tau)$. Note $w_1 \in P_o(\sigma)$ and $w_2 \in P_o(\tau)$. Hence, $(P_o^2(\sigma), P_o^2(\tau))$ is type 4 with $(w_1,w_2,x_0'')$.

    (II) When $w_1 \in P_o(\tau)$, we can show that $(P_o^2(\sigma), P_o^2(\tau))$ is type 4 in the same way as case (I).

    (III) When $w_1 \notin P_o(\sigma) \cup P_o(\tau)$. By $w_1 \in S_{n-1}(o) \cap \lk_X(\sigma) \cap \lk_X(\tau)$ and Lemma \ref{lem:interseciton of maximal simplices}, there exist $w_{-1} \in S_{n-1}(o) \cap \lk_X(\sigma)$ and $w_3 \in S_{n-1}(o) \cap \lk_X(\tau)$ such that $d_X(w_1,w_{-1})>1$ and $d_X(w_1,w_3)>1$. We have $w_{-1} \in \lk_X(v_1)$ by $v_1 \in \sigma$ and $w_3 \in \lk_X(v_2)$ by $v_2 \in \tau$. We also have $d_X(w_{-1},w_0)=1$ and $d_X(w_2,w_3) = 1$ by applying Lemma \ref{lem:interseciton of maximal simplices} to $w_0$ and $w_2$ respectively.

    Fix $x_2 \in S_{n-2}(o) \cap \lk_X(w_2,w_3)$. By applying Lemma \ref{lem:two pentagons} to $(v_1,v_2,w_{-1},w_0,w_1,w_2,w_3)$, there exists $x_1 \in S_{n-2}(o) \cap \lk_X(w_0,w_1,w_2)$ such that $d_X(x_1,x_2)=1$. For any $w_0' \in W_0$, we can argue in the same way as $w_0$ and get $x_{w_0'} \in S_{n-2}(o) \cap \lk_X(w_0',w_1,w_2)$ such that $d_X(x_{w_0'},x_2)=1$. For any $w_0',w_0'' \in W_0$, we have $d_X(x_{w_0'}, x_{w_0''}) \le 1$ by $d_X(w_1,x_2)>1$ and by applying Lemma \ref{lem:4-cycle in 5 large graph} (1) to $(w_1,x_{w_0'},x_2,x_{w_0''})$. Hence, by applying Lemma \ref{lem:find a common neighbor} to $W_0$, there exists $x_1' \in S_{n-2}(o) \cap \lk_X(W_0) \cap \lk_X(w_1,w_2)$ such that $d_X(x_1',x_2)=1$. For any $w \in P_o(\sigma) \setminus W_0$, by $d_X(w_0,w)=d_X(w,w_2) = 1$ and by applying Lemma \ref{lem:4-cycle in 5 large graph} (1) to $(w_0,w,w_2,x_1')$, we have $d_X(w,x_1') = 1$. Thus, $x_1' \in \lk_X(P_o(\sigma))$. 
    
    For any $w_2' \in W_2$, we can argue in the same way as $w_2$ and get $x_{w_2'} \in S_{n-2}(o) \cap \lk_X(P_o(\sigma)) \cap \lk_X(w_1,w_2')$ such that $d_X(x_{w_2'},x_2)=1$. For any $w_2',w_2'' \in W_2$, we have $d_X(x_{w_2'}, x_{w_2''}) \le 1$ by $d_X(w_1,x_2)>1$ and by applying Lemma \ref{lem:4-cycle in 5 large graph} (1) to $(w_1,x_{w_2'},x_2,x_{w_2''})$. Hence, by applying Lemma \ref{lem:find a common neighbor} to $W_2$, there exist $x_1'' \in S_{n-2}(o) \cap \lk_X(P_o(\sigma)) \cap \lk_X(W_2) \cap \lk_X(w_1)$ such that $d_X(x_1'',x_2)=1$. For any $w' \in P_o(\tau) \setminus W_2$, by $d_X(w_0,w') =d_X(w',w_2)= 1$ and by applying Lemma \ref{lem:4-cycle in 5 large graph} (1) to $(w_0,w',w_2,x_1'')$, we have $d_X(w',x_1'') = 1$. Thus, $x_1'' \in S_{n-2}(o) \cap \lk_X(P_o(\sigma)) \cap \lk_X(P_o(\tau)) \cap \lk_X(w_1)$.

    We have $P_o^2(\sigma) \cup P_o^2(\tau) \subset \N_1(x_1'')$ by applying Lemma \ref{lem:interseciton of maximal simplices} to every 0-simplex of $P_o^2(\sigma)$ and $P_o^2(\tau)$. Hence, the pair $(P_o^2(\sigma),P_o^2(\tau))$ is type 3.5 with $x_1''$.

    In the following, we assume that the pair $(P_o^2(\sigma),P_o^2(\tau))$ is not type 1 or 2. Hence, we have $P_o^2(\sigma)\cap P_o^2(\tau)=\emptyset$ and there exist $x_0 \in P_o^2(\sigma)$ and $x_2' \in P_o^2(\tau)$ such that $d_X(x_0,x_2')>1$. By applying Lemma \ref{lem:interseciton of maximal simplices} to $x_0$ and $x_2'$, we have $d_X(x_0,x_1'')=d_X(x_1'',x_2)=1$.

    We claim $x_1'' \in P_o^2(\sigma) \cup P_o^2(\tau)$. Suppose $x_1'' \notin P_o^2(\sigma) \cup P_o^2(\tau)$ for contradiction. By $x_1'' \in S_{n-2}(o) \cap \lk_X(P_o(\sigma)) \cap \lk_X(P_o(\tau))$ and Lemma \ref{lem:interseciton of maximal simplices}, there exist $x_{-1} \in S_{n-2}(o) \cap \lk_X(P_o(\sigma))$ and $x_3 \in S_{n-2}(o) \cap \lk_X(P_o(\tau))$ such that $d_X(x_{-1},x_1'')>1$ and $d_X(x_1'',x_3)>1$. By applying Lemma \ref{lem:interseciton of maximal simplices} to $x_0$ and $x_2'$, we have $d_X(x_{-1},x_0)=d_X(x_2',x_3)=1$. This contradicts Lemma \ref{lem:3 pentagons on two floors} applied to $(v_1,v_2,w_0,w_1,w_2,x_{-1},x_0,x_1'',x_2',x_3)$. Thus, the claim follows.

    We assume $x_1'' \in P_o^2(\sigma)$ without loss of generality. By $P_o^2(\sigma)\cap P_o^2(\tau)=\emptyset$, we have $x_1'' \notin P_o^2(\tau)$. Hence, as above, there exists $x_3' \in S_{n-2}(o) \cap \lk_X(P_o(\tau))$ such that $d_X(x_1'',x_3')>1$ and $d_X(x_2',x_3')=1$.

    By $x_1'',x_3' \in S_{n-2}(o) \cap \lk_X(P_o(\tau))$ and Lemma \ref{lem:interseciton of maximal simplices}, $\{x_1''\}\cup P_o^2(\tau)$ and $\{x_3'\}\cup P_o^2(\tau)$ respectively span a simplex. 
    
    Fix $y_1 \in S_{n-3}(o) \cap \lk_X(\{x_1''\}\cup P_o^2(\tau))$ and $y_2 \in S_{n-3}(o) \cap \lk_X(\{x_3'\}\cup P_o^2(\tau))$, which is possible by Proposition \ref{prop:Prop 4.7 GP25}. Note $y_1 \in \lk_X(x_1'',x_2')$ and $y_2 \in \lk_X(x_2',x_3')$ by $x_2' \in P_o^2(\tau)$. By applying Lemma \ref{lem:regulating behavior 1} to $(w_2,x_1'',x_2',x_3',y_1,y_2)$, we have $d_X(y_1,y_2)=1$ and $(x_2';w_2,x_1'',y_1,y_2,x_3')$ is a 5-wheel.

    By applying Lemma \ref{lem:interseciton of maximal simplices} to every 0-simplex of $P_o^3(\tau)$, we have $P_o^3(\tau)\subset \N_1(y_1)\cap \N_1(y_2)$. Also, for any $y \in P_o^3(\sigma)$, we have $y \in S_{n-3}(o) \cap \lk_X(x_1'')$ by $x_1'' \in P_o^2(\sigma)$. By applying Lemma \ref{lem:regulating behavior 5} to $(w_2,x_1'',x_2',x_3',y,y_1,y_2)$, we have $d_X(y,y_1) \le 1$. Hence, $P_o^3(\sigma) \subset \N_1(y_1)$ holds. Thus, the pair $(P_o^3(\sigma),P_o^3(\tau))$ is type 3.5 with $y_1$.

    Fix $y_0 \in P_o^3(\sigma)$. Note $y_0 \in S_{n-3}(o) \cap \lk_X(x_0,x_1'')$ by $x_0,x_1'' \in P_o^2(\sigma)$. Also, $y_0 \neq y_2$ by $d_X(y_0,x_1'')=1$ and $d_X(y_2,x_1'')>1$. 
    
    We will show $d_X(y_0,y_2)>1$. Suppose $d_X(y_0,y_2)=1$ for contradiction, then we have $d_X(y_0,x_2')=1$ by applying Lemma \ref{lem:4-cycle in 5 large graph} (1) to $(x_1'',x_2',y_2,y_0)$. Hence, $y_0 \in \lk_X(x_0,x_1'',x_2')$. This implies $d_X(w_0,x_2')>1$ and $d_X(w_2,x_0)>1$ by applying Lemma \ref{lem:4-cycle in 5 large graph} (2) to $(w_0,x_0,y_0,x_2')$ and $(w_2,x_2',y_0,x_0)$ respectively. Also, either $d_X(w_1,x_0)>1$ or $d_X(w_1,x_2')>1$ holds. Indeed, if $d_X(w_1,x_0)=d_X(w_1,x_2')=1$, then it contradicts Lemma \ref{lem:regulating behavior 3} applied to $(w_1,w_2,x_0,x_1'',x_2',x_3')$.

    Assume $d_X(w_1,x_0)>1$. If $d_X(w_1,x_2')>1$, then the pair of $(w_1;w_2,v_2,v_1,w_0,x_1'')$ and $(x_1'';w_2,x_2',y_0,x_0,w_0,w_1)$ is a planar $(5,6)$-dwheel, and if $d_X(w_1,x_2')=1$, then the pair of $(w_1;w_2,v_2,v_1,w_0,x_1'')$ and $(x_1'';x_2',y_0,x_0,w_0,w_1)$ is a $(5,5)$-dwheel. In either case, this contradicts Lemma \ref{lem:dwheel vertically short} by $v_1 \in S_n(o)$ and $y_0 \in S_{n-3}(o)$. 
    
    Thus, we have shown $d_X(y_0,y_2)>1$. By $d_X(y_1,y_2)=1$ and $d_X(y_0,y_2)>1$, we have $y_0 \neq y_1$, hence $d_X(y_0,y_1)=1$. (Recall $y_0 \in P_o^3(\sigma) \subset \N_1(y_1)$.)

    Fix $z_1 \in S_{n-4}(o) \cap \lk_X(\{y_1\}\cup P_o^3(\sigma))$ and $z_2 \in S_{n-4}(o) \cap \lk_X(\{y_1,y_2\}\cup P_o^3(\tau))$, which is possible by $P_o^3(\sigma) \subset \N_1(y_1)$, $P_o^3(\tau)\subset \N_1(y_1)\cap \N_1(y_2)$, and Proposition \ref{prop:Prop 4.7 GP25}. Note $z_1 \in \lk_X(y_0,y_1)$ and $z_2 \in \lk_X(y_1,y_2)$. By applying Lemma \ref{lem:diverging} to $(w_2,x_1'',x_2',x_3',y_0,y_1,y_2,z_1,z_2)$, we have $d_X(z_1,z_2)>1$. 

    Fix $z_{1.5} \in P_o(y_1)$. By applying Lemma \ref{lem:interseciton of maximal simplices} to $z_{1.5}$, we have $d_X(z_1,z_{1.5})=d_X(z_{1.5},z_2)=1$. (Here, we also used $d_X(z_1,z_2)>1$.) By Lemma \ref{lem:diverging}, we have $d_X(y_0,z_{1.5})>1$ and $d_X(y_2,z_{1.5})>1$.

    We will show $P_o^4(\sigma) \subset \N_1(z_{1.5})$. Suppose $P_o^4(\sigma) \not\subset \N_1(z_{1.5})$ for contradiction, then there exists $z_0 \in P_o^4(\sigma)$ such that $d_X(z_0,z_{1.5})>1$. Note $z_0 \neq z_1$ by $d_X(z_0,z_{1.5})>1$ and $d_X(z_1,z_{1.5})=1$. By applying Lemma \ref{lem:interseciton of maximal simplices} to $z_0$, we have $d_X(z_0,z_1)\le1$, hence $d_X(z_0,z_1)=1$. By applying Lemma \ref{lem:regulating behavior 4} to $(y_0,y_1,z_0,z_1,z_{1.5},z_2)$, all of $y_0,y_1,z_0,z_1,z_{1.5},z_2$ have a common neighbor $z \in S_{n-4}(o)$. In particular, we have $z \in S_{n-4}(o) \cap \lk_X(y_0,y_1)$ and $d_X(z,z_2) \le 1$. This contradicts Lemma \ref{lem:diverging} applied to $(w_2,x_1'',x_2',x_3',y_0,y_1,y_2,z,z_2)$. Thus, we have shown $P_o^4(\sigma) \subset \N_1(z_{1.5})$.

    For any $z_0' \in P_o^4(\sigma)$ with $z_0' \neq z_{1.5}$, we have $d_X(z_0',z_{1.5})=1$. By applying Lemma \ref{lem:4-cycle in 5 large graph} (1) to $(y_0,y_1,z_{1.5},z_0')$, we have $d_X(z_0',y_1)=1$. Hence, we have $P_o^4(\sigma) \subset \lk_X(y_1)$.

    Next, we will show $y_1 \in P_o^3(\tau)$. Suppose $y_1 \notin P_o^3(\tau)$ for contradiction, then there exists $y_3 \in S_{n-3}(o) \cap \lk_X(P_o^2(\tau))$ such that $d_X(y_1,y_3)>1$.
    
    Fix $y_2' \in P_o^3(\tau)$. By applying Lemma \ref{lem:interseciton of maximal simplices} to $y_2'$, we have $d_X(y_1,y_2')=d_X(y_2',y_3)=1$. Note $y_1,y_2',y_3 \in \lk_X(x_2')$ by $x_2' \in P_o^2(\tau)$. Also, $z_2 \in \lk_X(y_1,y_2')$ by $y_2' \in P_o^3(\tau)$. By applying Lemma \ref{lem:regulating behavior 5} to $(x_2',y_1,y_2',y_3,z_1,z_2)$, we have $d_X(z_1, z_2) \le 1$. This contradicts $d_X(z_1, z_2) > 1$. Thus, we have shown $y_1 \in P_o^3(\tau)$.

    By $y_1 \in P_o^3(\tau)$, we have $P_o^4(\tau) \subset \lk_X(y_1)$. Hence, by applying Lemma \ref{lem:interseciton of maximal simplices} to $z_{1.5}$, we have $P_o^4(\tau) \subset \N_1(z_{1.5})$.

    Thus, the pair $(P_o^4(\sigma), P_o^4(\tau))$ is type 3 with $(y_1,z_{1.5})$.
\end{proof}

\begin{proof}[\textbf{Proof of Proposition \ref{prop:fellow travel forward}}]
    When $d_X(a,o)=d_X(b,o)$, the statement follows by Proposition \ref{prop:fellow travel I}. When $d_X(a,o) \neq d_X(b,o)$, we may assume $d_X(a,o)=n$ and $d_X(b,o)=n-1$, where $n \in \NN$, without loss of generality by $d_X(a,b)=1$. Define a simplicial complex $\widetilde{X}$ by adding a new vertex $c'$ to $X$ satisfying $\lk_X(c')=\{a,b\}$ and by taking the flag completion. The complex $\widetilde{X}$ is finite dimensional and 7-located 5-systolic by Corollary \ref{cor:equiv condition of 7-loc 5-sys}. We have $d_{\widetilde{X}}(c',o)=d_{\widetilde{X}}(a,o)=n$. We also have $S_{n-1}(o) \cap \lk_{\widetilde{X}}(c') = \{b\}$. Hence, $P
    _o^{k+1}(c') = P_{o}^k(b)$ for any $k \in \NNo$. Thus, the statement follows by applying Proposition \ref{prop:fellow travel I} to $a$ and $c'$.
\end{proof}

\section{Fellow traveling property II: backward direction}
\label{sec:Fellow traveling property II: backward direction}

In this section, we show fellow traveling property of the nebular paths introduced in Remark \ref{rem:nebular path} that corresponds to the condition (2) of Theorem \ref{thm:Thm1.1 Swi06}. The goal of this section is prove Proposition \ref{prop:fellow travel backward} whose proof is at the end of this section.

\begin{prop}\label{prop:fellow travel backward}
    Let $X$ be a finite dimensional 7-located 5-systolic simplicial complex. Let $c,p,q \in X^{(0)}$ with $d_X(p,q)=1$. Then, for any $k \in \NNo$, we have $d_X(P_p^k(c), P_q^k(c)) \le 10$.
\end{prop}

We will prove Proposition \ref{prop:fellow travel backward} by investigating the case $d_X(c,p)=d_X(c,q)$ first. Then, we will reduce the case $d_X(c,p) \neq d_X(c,q)$ to the case $d_X(c,p)=d_X(c,q)$ by adding a new vertex to the complex $X$. See the proof at the end for details.

As discussed briefly in Section \ref{sec:Introduction}, we will identify finitely many patterns of the configurations of nebulae in Definition \ref{def:pattern II} and prove that these patterns transition from one to another as we repeat projections in Proposition \ref{prop:fellow travel II}. Before this, we will prove auxiliary results on the coloring of vertices (see Section \ref{sec:Geometry of 7-located 5-systolic simplicial complexes with coloring}) from Lemma \ref{lem:adding o} to Corollary \ref{cor:P_p^k(c) subset S_n-k+1(o)}, which will be used throughout the proof of Proposition \ref{prop:fellow travel II}.

In the rest of this section except the proof of Proposition \ref{prop:fellow travel backward} at the end, let $X$ be a finite dimensional 7-located 5-systolic simplicial complex and let $n \in \NNo$ and $c,p,q \in X^{(0)}$ satisfy $d_X(p,q)=1$ and $c \in S_n(p) \cap S_n(q)$. We also assume that there exists $o \in X^{(0)}$ such that $o \neq c$ and $\lk_X(o) = \{p,q\}$, which is possible by Remark \ref{rem:add o} below. Note that $X$ is 5-large by Lemma \ref{lem:7-loc 5-sys implies 5-large}. 

\begin{rem}\label{rem:add o}
We may assume that there exists $o \in X^{(0)}$ such that $o \neq c$ and $\lk_X(o) = \{p,q\}$. Indeed, if such $o$ does not exist in $X$, then define a simplicial complex $\widetilde{X}$ by adding to $X$ a new 0-simplex $o$ that is connected to $p$ and $q$ by a 1-simplex (i.e. $\widetilde{X}^{(0)} = X^{(0)} \sqcup \{o\}$ and $\widetilde{X}^{(1)} = X^{(1)} \sqcup \{(o,p),(o,q)\}$), and take its flag completion. We can see that $\widetilde{X}$ is a finite dimensional 7-located 5-systolic simplicial complex and that the inclusion map $X \inj \widetilde{X}$ is isometric. The link of $o$ in $\widetilde{X}$ is $\{p,q\}$ by the construction of $\widetilde{X}$. Also, given $n \in \NN$ and a simplex $\sigma \subset X$ with $\forall\,x \in \sigma^{(0)},\, d_X(x,p)=n$, define $P_p(\sigma)$ and $\widetilde{P}_p(\sigma)$ as in Definition \ref{def:P_o(sigma)} for $X$ and $\widetilde{X}$ respectively, then we have $P_p(\sigma)=\widetilde{P}_p(\sigma)$. The same holds for $q$. Thus, we can discuss in $\widetilde{X}$ instead of $X$.   
\end{rem}

\begin{lem}\label{lem:adding o}
    For any $k \in \NN$, the following holds.
    \begin{itemize}
    \item[(1)]
    $A_k(o;p) \subset B_k(o;q)$ and $A_k(o;q) \subset B_k(o;p)$.
    \item[(2)]
    For any $k \ge 4$ and $v \in S_k(o)$, either $A_{k-1}(o;p) \cap \lk_X(v) = \emptyset$ or $A_{k-1}(o;q) \cap \lk_X(v) = \emptyset$ holds.
    \end{itemize}
\end{lem}

\begin{proof}
    (1) This follow since every path in $X$ from a 0-simplex in $X$ to $o$ passes through either $p$ or $q$ by $\lk_X(o)=\{p,q\}$.

    (2) Suppose for contradiction that there exist $w_1 \in A_{k-1}(o;p) \cap \lk_X(v)$ and $w_2 \in A_{k-1}(o;q) \cap \lk_X(v)$. By Lemma \ref{lem:adding o} (1), we have $w_1 \in B_{k-1}(o;q)$, hence $w_1 \neq w_2$. By applying Proposition \ref{prop:Prop 3.2 GP25} to $(v,w_1,w_2)$, we have $d_X(w_1,w_2) \le 2$.

    When $d_X(w_1,w_2) = 1$, there exists $x \in S_{k-2}(o) \cap \lk_X(w_1,w_2)$ by Proposition \ref{prop:Prop 4.7 GP25}. By applying Lemma \ref{lem:basics of A_op B_op 1} to $w_1$ and $w_2$, we have $x \in A_{k-2}(o;p) \cap A_{k-2}(o;q)$. This implies $x \in B_{k-2}(o;q) \cap A_{k-2}(o;q)$ by Lemma \ref{lem:adding o} (1). By $k-2 \ge 1$, this contradicts $B_{k-2}(o;q) \cap A_{k-2}(o;q) = \emptyset$.

    When $d_X(w_1,w_2) = 2$, there exists $w_{1.5} \in S_{k-1}(o) \cap \lk_X(v)$ with $d_X(w_1,w_{1.5})=d_X(w_{1.5},w_2)=1$ by Proposition \ref{prop:Prop 3.2 GP25}. By Proposition \ref{prop:Prop 4.7 GP25} and Lemma \ref{lem:regulating behavior 1}, there exist $x_1 \in S_{k-2}(o) \cap \lk_X(w_1,w_{1.5})$ and $x_2 \in S_{k-2}(o) \cap \lk_X(w_{1.5},w_2)$ such that $d_X(x_1,x_2)=1$. By applying Lemma \ref{lem:basics of A_op B_op 1} to $w_1$ and $w_2$, we have $x_1 \in A_{k-2}(o;p)$ and $x_2 \in A_{k-2}(o;q)$. By Proposition \ref{prop:Prop 4.7 GP25}, there exists $y \in S_{k-3}(o) \cap \lk_X(x_1,x_2)$. By applying Lemma \ref{lem:basics of A_op B_op 1} to $x_1$ and $x_2$, we have $y \in A_{k-3}(o;p) \cap A_{k-3}(o;q) \subset B_{k-3}(o;q) \cap A_{k-3}(o;q)$ as above. By $k-3 \ge 1$, this contradicts $B_{k-3}(o;q) \cap A_{k-3}(o;q) = \emptyset$.
\end{proof}

\begin{rem}
    Lemma \ref{lem:adding o} (2) is false when $k=2$ and $k=3$.
\end{rem}

\begin{lem}\label{lem:P_p^k(c) subset S_n-k+1(o)}
    For any $j \in \{p,q\}$, $k \in \NNo$ with $k \le n-1$, and $v \in P_j^k(c)$, we have
    $$S_{n-k-1}(j) \cap \lk_X(v) = B_{n-k}(o;j) \cap \lk_X(v).$$
\end{lem}

\begin{proof}
    We'll show only the case $j=p$ by induction on $k$, because the same argument holds for $j=q$. When $k=0$, we have $P_p^0(c)=c$, hence $v=c$. By $d_X(c,p)=d_X(c,q)=n$ and $\lk_X(o)=\{p,q\}$, we have $d_X(c,o)=n+1$, hence $c \in B_{n+1}(o,p)$. By Lemma \ref{lem:basics of A_op B_op 5}, this implies $P_p(c) \subset S_{n-1}(p) \cap \lk_X(c) = B_n(o;p) \cap \lk_X(c)$.

    Next, assume $P_p^{k+1}(c) \subset S_{n-k-1}(p) \cap \lk_X(v) = B_{n-k}(o;p) \cap \lk_X(v)$ holds for $k \in \NNo$ and any $v \in P_p^{k}(c)$. Let $w \in P_p^{k+1}(c)$. By $w \in P_p^{k+1}(c) \subset B_{n-k}(o;p)$ and Lemma \ref{lem:basics of A_op B_op 5}, we have $P_p^{k+2}(c) \subset S_{n-k-2}(p) \cap \lk_X(w) = B_{n-k-1}(o;p) \cap \lk_X(w)$. Thus, the claim follows.
\end{proof}

\begin{rem}\label{rem:P_p^k(c) subset S_n-k+1(o)}
    Note $P^k_p(c) \cup P^k_q(c) \subset S_{n-k+1}(o)$ for any $k \in \NNo$ with $k \le n$ by Lemma \ref{lem:P_p^k(c) subset S_n-k+1(o)}.
\end{rem}

\begin{cor}\label{cor:P_p^k(c) subset S_n-k+1(o)}
    For any $j \in \{p,q\}$ and $k \in \NNo$ with $k \le n-1$, we have 
    $$S_{n-k-1}(j) \cap \lk_X(P^k_j(c)) = B_{n-k}(o;j) \cap \lk_X(P^k_j(c)).$$
\end{cor}

\begin{proof}
    We'll show only the case $j=p$. For any $v \in P_p^k(c)$, we have 
    $$S_{n-k-1}(p) \cap \lk_X(P^k_p(c)) \subset S_{n-k-1}(p) \cap \lk_X(v) = B_{n-k}(o;j) \cap \lk_X(v)$$
    by Lemma \ref{lem:P_p^k(c) subset S_n-k+1(o)}, hence $S_{n-k-1}(p) \cap \lk_X(P^k_p(c)) \subset B_{n-k}(o;p) \cap \lk_X(P^k_p(c))$. The converse inclusion is trivial.
\end{proof}

Now, we identify finitely many patterns of the configurations of nebulae and prove that these patterns transition from one to another.

\begin{defn}\label{def:pattern II}
    For $k \in \NNo$, we say that the pair $(P^k_p(c), P^k_q(c))$ is
    \begin{itemize}
        \item[-]
        \emph{type 1} if $P^k_p(c) = P^k_q(c)$.
        \item[-]
        \emph{type 2} if there exists $v \in A_{n-k+1}(o;p) \cup A_{n-k+1}(o;q)$ such that $\{v\} \cup P^k_p(c) \cup P^k_q(c)$ span a simplex.
        \item[-] 
        \emph{type 3} if there exist $v_1,v_2 \in S_{n-k+2}(o)$ with $d_X(v_1,v_2)=1$ and $w \in \big( A_{n-k+1}(o;p) \cup A_{n-k+1}(o;q) \big) \cap \lk_X(v_1,v_2)$ such that $P^k_p(c) \subset \N_1(w) \cap \lk_X(v_1)$ and $P^k_q(c) \subset \N_1(w) \cap \lk_X(v_2)$.
        \item[-]
        \emph{type $4_p$} if there exist $v_1 \in S_{n-k+2}(o)$ and $v_2 \in P^{k-1}_q(c)$ with $d_X(v_1,v_2)=1$, $w_1 \in A_{n-k+1}(o;q) \cap \lk_X(v_1) \cap \lk_X(P^{k-1}_q(c))$, and $w_2 \in P^k_q(c)$ such that $P^k_p(c) \subset \N_1(w_1) \cap \lk_X(v_1)$ and $d_X(w_1, w_2)>1$.
        \item[-]
        \emph{type $4_q$} if there exist $v_1 \in S_{n-k+2}(o)$ and $v_2 \in P^{k-1}_p(c)$ with $d_X(v_1,v_2)=1$, $w_1 \in A_{n-k+1}(o;p) \cap \lk_X(v_1) \cap \lk_X(P^{k-1}_p(c))$, and $w_2 \in P^k_p(c)$ such that $P^k_q(c) \subset \N_1(w_1) \cap \lk_X(v_1)$ and $d_X(w_1, w_2)>1$.
        \item[-]
        \emph{type 5} if there exist $v,v' \in S_{n-k+1}(o)$ with $d_X(v,v') \le 1$ such that $P^k_p(c) \subset \N_1(v)$ and $P^k_q(c) \subset \N_1(v')$.
    \end{itemize}
\end{defn}


\begin{prop}\label{prop:fellow travel II}
For any $k \in \NNo$ with $k \le  n-4$, the following holds.
\begin{itemize}
\item[(1)]
If the pair $(P^k_p(c), P^k_q(c))$ is type 1, then one of (1-i) or (1-ii) holds.
\begin{itemize}
    \item[(1-i)]
    $(P^{k+1}_p(c), P^{k+1}_q(c))$ is type 1 or 2.
    \item[(1-ii)]
    $(P^{k+1}_p(c), P^{k+1}_q(c))$ is type 5 and $(P^{k+2}_p(c), P^{k+2}_q(c))$ is type 2.
\end{itemize}
\item[(2)]
If the pair $(P^k_p(c), P^k_q(c))$ is type 2 and not type 1, then $(P^{k+1}_p(c), P^{k+1}_q(c))$ is type 3, $4_p$, or $4_q$.
\item[(3)]
If the pair $(P^k_p(c), P^k_q(c))$ is type 3 and not type 2, then
\begin{itemize}
    \item[(3-i)]
    $(P^{k+1}_p(c), P^{k+1}_q(c))$ is type 2.
    \item[(3-ii)] 
    $(P^{k+1}_p(c), P^{k+1}_q(c))$ is type 5 and $(P^{k+2}_p(c), P^{k+2}_q(c))$ is type 2, 3, $4_p$, or $4_q$.
\end{itemize}
\item[(4)]
If the pair $(P^k_p(c), P^k_q(c))$ is type $4_p$ or $4_q$, then $(P^{k+1}_p(c), P^{k+1}_q(c))$ is type 2 or 3.
\end{itemize}
\end{prop}

\begin{proof}
    This follows by Lemma \ref{lem:fellow travel II type 1}, Lemma \ref{lem:fellow travel II type 2}, Lemma \ref{lem:fellow travel II type 3}, and Lemma \ref{lem:fellow travel II type 4}.
\end{proof}

We will prove each case of Proposition \ref{prop:fellow travel II} separately below. From Lemma \ref{lem:fellow travel II type 1} up to Lemma \ref{lem:fellow travel II type 4}, let $k \in \NNo$ with $k \le  n-4$.

\begin{lem}\label{lem:fellow travel II type 1}
    If the pair $(P^k_p(c), P^k_q(c))$ is type 1, then one of (i) or (ii) holds.
\begin{itemize}
    \item[(i)]
    $(P^{k+1}_p(c), P^{k+1}_q(c))$ is type 1 or 2.
    \item[(ii)]
    $(P^{k+1}_p(c), P^{k+1}_q(c))$ is type 5 and $(P^{k+2}_p(c), P^{k+2}_q(c))$ is type 2.
\end{itemize}
\end{lem}

\begin{proof}
Fix $v \in P^k_p(c)\,(=P^k_q(c))$. Note $v \in S_{n-k+1}(o)$ by Remark \ref{rem:P_p^k(c) subset S_n-k+1(o)}. By $n-k \ge 3$ and by applying Lemma \ref{lem:adding o} (2) to $v$, either $A_{n-k}(o;p) \cap \lk_X(P^k_p(c)) = \emptyset$ or $A_{n-k}(o;q) \cap \lk_X(P^k_q(c)) = \emptyset$ holds.

Assume $A_{n-k}(o;p) \cap \lk_X(P^k_p(c)) = \emptyset$ without loss of generality, then by $P^k_p(c)=P^k_q(c)$ and Corollary \ref{cor:P_p^k(c) subset S_n-k+1(o)}, we have 
\begin{align}\label{eq:fellow travel II (1) 1}
   \begin{array}{rcl}
   S_{n-k-1}(q) \cap \lk_X(P^k_q(c)) 
   &=& B_{n-k}(o;q) \cap \lk_X(P^k_q(c)) \\
   &\subset& S_{n-k}(o) \cap \lk_X(P^k_q(c)) \\
   &=&  \big(A_{n-k}(o;p) \cup B_{n-k}(o;p) \big) \cap \lk_X(P^k_p(c))\\
   &=& B_{n-k}(o;p) \cap \lk_X(P^k_p(c)) = S_{n-k-1}(p) \cap \lk_X(P^k_p(c)). 
   \end{array}
\end{align}
By \eqref{eq:fellow travel II (1) 1} and by applying Lemma \ref{lem:interseciton of maximal simplices} to every 0-simplex in $P_p^{k+1}(c)$, the following holds:
\begin{align}\label{eq:fellow travel II (1) 2}
    \text{For any $w_1' \in P_p^{k+1}(c)$ and $w_2' \in S_{n-k-1}(q) \cap \lk_X(P^k_q(c))$, we have $d_X(w_1',w_2') \le 1$.}
\end{align}
If there exists $w \in A_{n-k}(o;q) \cap P_p^{k+1}(c)$, then $(P^{k+1}_p(c), P^{k+1}_q(c))$ is type 2 with $w$ by \eqref{eq:fellow travel II (1) 2}.

In the following, assume $A_{n-k}(o;q) \cap P_p^{k+1}(c) = \emptyset$. This implies 
\begin{align*}
P_p^{k+1}(c) \subset B_{n-k}(o;q) \cap \lk_X(P^k_q(c)) = S_{n-k-1}(q) \cap \lk_X(P^k_q(c))    
\end{align*}
by $P^k_p(c)=P^k_q(c)$ and Corollary \ref{cor:P_p^k(c) subset S_n-k+1(o)}. Hence, we have $P_p^{k+1}(c) \subset P_q^{k+1}(c)$ by \eqref{eq:fellow travel II (1) 2} and Lemma \ref{lem:interseciton of maximal simplices}.

If for any $w_1' \in S_{n-k-1}(p) \cap \lk_X(P^k_p(c))$ and $w_2' \in P_q^{k+1}(c)$, we have $d_X(w_1',w_2') \le 1$, then we have $P_q^{k+1}(c) \subset P_p^{k+1}(c)$ by \eqref{eq:fellow travel II (1) 1} and Lemma \ref{lem:interseciton of maximal simplices}, hence $P_q^{k+1}(c) = P_p^{k+1}(c)$. Thus, $(P_q^{k+1}(c), P_p^{k+1}(c))$ is type 1.

In the following, assume that there exist $w_1 \in S_{n-k-1}(p) \cap \lk_X(P^k_p(c))$ and $w_2 \in P_q^{k+1}(c)$ such that $d_X(w_1,w_2)>1$. By $d_X(w_1,w_2)>1$, we have $w_1 \in A_{n-k}(o,q)$. Indeed, if $w_1 \notin A_{n-k}(o,q)$, then we have $w_1 \in B_{n-k}(o,q) \cap \lk_X(P^k_q(c)) = S_{n-k-1}(q) \cap \lk_X(P^k_q(c))$ by $P_q^k(c) = P_p^k(c)$ and Corollary \ref{cor:P_p^k(c) subset S_n-k+1(o)}, hence $d_X(w_1,w_2) \le 1$ by applying Lemma \ref{lem:interseciton of maximal simplices} to $w_2$, which contradicts $d_X(w_1,w_2) > 1$.

Fix $w_{1.5} \in P^{k+1}_p(c)$. By applying Lemma \ref{lem:interseciton of maximal simplices} to $w_{1.5}$, we have $d_X(w_1,w_{1.5}) \le 1$. We also have $d_X(w_{1.5},w_2) \le 1$ by $P_p^{k+1}(c) \subset P_q^{k+1}(c)$. Hence, $d_X(w_1,w_{1.5}) = d_X(w_{1.5},w_2) = 1$ by $d_X(w_1,w_2)>1$.

Fix $x_1 \in S_{n-k-1}(o) \cap \lk_X(\{w_1\}\cup P_p^{k+1}(c))$, which is possible since $\{w_1\}\cup P_p^{k+1}(c)$ spans a simplex by Lemma \ref{lem:interseciton of maximal simplices}. By applying Lemma \ref{lem:basics of A_op B_op 1} to $w_1$, we have $x_1 \in A_{n-k-1}(o,q)$. This implies $x_1 \in B_{n-k-1}(o,p)$ by Lemma \ref{lem:adding o} (1).

Given $x_2 \in P_q^{k+2}(c)$, we have $x_2 \in B_{n-k-1}(o,q) \cap \lk_X(w_{1.5},w_2)$ by $P_p^{k+1}(c) \subset P_q^{k+1}(c)$. By applying Lemma \ref{lem:regulating behavior 1} to $(v,w_1,w_{1.5},w_2,x_1,x_2)$, we have $d_X(x_1,x_2) = 1$ (note $x_1 \in A_{n-k-1}(o,q) \cap \lk_X(w_1,w_{1.5})$). 

Given $x_0 \in P_p^{k+2}(c)$, we have $d_X(x_0,x_1) \le 1$ by $x_1 \in B_{n-k-1}(o,p) \cap \lk_X(P_p^{k+1}(c))$ and by applying Lemma \ref{lem:interseciton of maximal simplices} to $x_0$. Hence, by applying Lemma \ref{lem:basics of A_op B_op 4} to $(w_{1.5},x_0,x_1,x_2)$, we also have $d_X(x_0,x_2) \le 1$.

Since $x_0$ and $x_2$ are arbitrary, $\{x_1\} \cup P_p^{k+2}(c) \cup P_q^{k+2}(c)$ spans a simplex. Hence, $(P_p^{k+2}(c),P_q^{k+2}(c))$ is type 2 with $x_1$. Note that $(P^{k+1}_p(c), P^{k+1}_q(c))$ is type 5 by $P_p^{k+1}(c) \subset P_q^{k+1}(c)$.
\end{proof}

\begin{lem}\label{lem:fellow travel II type 2}
    If the pair $(P^k_p(c), P^k_q(c))$ is type 2 and not type 1, then $(P^{k+1}_p(c), P^{k+1}_q(c))$ is type 3, $4_p$, or $4_q$.
\end{lem}

\begin{proof}
Assume $v \in A_{n-k+1}(o;q)$ without loss of generality. Fix $v_1 \in P^k_p(c)$ and $v_2 \in P^k_q(c)$ with $d_X(v_1,v_2)=1$, which is possible since $(P_p^k(c),P_q^k(c))$ is not type 1. Note $P^{k+1}_p(c) \subset \lk_X(v_1)$ and $P^{k+1}_q(c) \subset \lk_X(v_2)$.

Fix $w_1 \in S_{n-k}(o) \cap \lk_X(\{v\} \cup P^k_p(c) \cup P^k_q(c))$, which is possible by Proposition \ref{prop:Prop 4.7 GP25}. By applying Lemma \ref{lem:basics of A_op B_op 1} to $v$, we have $w_1 \in A_{n-k}(o;q)$. Hence, by Lemma \ref{lem:adding o} (1), we have $w_1 \in B_{n-k}(o;p) \cap \lk_X(P^k_p(c))$. Hence, by applying Lemma \ref{lem:interseciton of maximal simplices} to every 0-simplex of $P^{k+1}_p(c)$, we have $P^{k+1}_p(c) \subset \N_1(w_1)$.

If we have $P^{k+1}_q(c) \subset \N_1(w_1)$, then $(P^{k+1}_p(c),P^{k+1}_q(c))$ is type 3 with $(v_1,v_2,w_1)$. If there exists $w_2 \in P^{k+1}_q(c)$ with $d_X(w_1,w_2)>1$, then $(P^{k+1}_p(c),P^{k+1}_q(c))$ is type $4_p$ with $(v_1,v_2,w_1,w_2)$.
\end{proof}

\begin{lem}\label{lem:fellow travel II type 3}
    If the pair $(P^k_p(c), P^k_q(c))$ is type 3 and not type 2, then
\begin{itemize}
    \item[(i)]
    $(P^{k+1}_p(c), P^{k+1}_q(c))$ is type 2.
    \item[(ii)] 
    $(P^{k+1}_p(c), P^{k+1}_q(c))$ is type 5 and $(P^{k+2}_p(c), P^{k+2}_q(c))$ is type 2, 3, $4_p$, or $4_q$.
\end{itemize}
\end{lem}

\begin{proof}
Assume $w \in A_{n-k+1}(o;q)$ without loss of generality. Since $(P^k_p(c),P^k_q(c))$ is not type 2, there exists $w_1 \in P^k_p(c)$ and $w_2 \in P^k_q(c)$ such that $d_X(w_1,w_2)>1$. Note $w_1 \in S_{n-k+1}(o) \cap \lk_X(v_1)$, $w_2 \in B_{n-k+1}(o;q) \cap \lk_X(v_2)$, and $d_X(w_1,w)=d_X(w,w_2)=1$.

Fix $x_1 \in S_{n-k}(o) \cap \lk_X(\{w\}\cup P^k_p(c))$. Note $x_1 \in S_{n-k}(o) \cap \lk_X(w_1,w)$. By applying Lemma \ref{lem:basics of A_op B_op 6} to $(v_1,v_2,w_1,w,w_2,x_1)$, we have $d_X(x_1,w_2)=1$. Similarly, for any $w_2' \in P^k_q(c)$ with $d_X(w_1,w_2')>1$, we have $d_X(x_1,w_2')=1$ by applying Lemma \ref{lem:basics of A_op B_op 6} to $(v_1,v_2,w_1,w,w_2',x_1)$. For any $w' \in P^k_q(c)$ with $d_X(w_1,w')\le 1$, we have $d_X(w_1,w')=d_X(w',w_2)=1$, hence $d_X(x_1,w')=1$ by applying Lemma \ref{lem:4-cycle in 5 large graph} (1) to $(w_1,w',w_2,x_1)$. Thus, we have 
\begin{align*}
x_1 \in S_{n-k}(o) \cap \lk_X(w) \cap \lk_X(P^k_p(c)) \cap \lk_X(P^k_q(c)).    
\end{align*}
By applying Lemma \ref{lem:basics of A_op B_op 1} to $w$, we have $x_1 \in A_{n-k}(o;q)$. This implies $x_1 \in B_{n-k}(o;p)$ by Lemma \ref{lem:adding o} (1). Hence, we have $P^{k+1}_p(c) \subset \N_1(x_1)$ by applying Lemma \ref{lem:interseciton of maximal simplices} to every 0-simplex of $P^{k+1}_p(c)$.

We claim that there exists $x_2 \in P^{k+1}_q(c)$ such that $d_X(x_1,x_2)=1$. Indeed, fix $x_2' \in P^{k+1}_q(c)$. Note $x_1 \neq x_2'$ by $x_1 \in A_{n-k}(o;q)$ and $x_2' \in B_{n-k}(o;q)$. If $d_X(x_1,x_2') \le 1$, then we have $d_X(x_1,x_2')=1$ by $x_1 \neq x_2'$, hence we can set $x_2=x_2'$. If $d_X(x_1,x_2') > 1$, then take $x_{1.5}' \in P_o(P^k_q(c))$ and we have $d_X(x_1,x_{1.5}')=d_X(x_{1.5}',x_2')=1$ by $x_1,x_2' \in S_{n-k}(o) \cap \lk_X(P^k_q(c))$ and by applying Lemma \ref{lem:interseciton of maximal simplices} to $x_{1.5}'$. Note $\{x_1,x_{1.5}',x_2'\} \subset \lk_X(w_2)$. By $d_X(x_1,x_2')>1$ and by applying Lemma \ref{lem:basics of A_op B_op 4} to $(w_2,x_1,x_{1.5}',x_2')$, we have $x_{1.5}' \notin A_{n-k}(o;q)$, hence, $x_{1.5}' \in B_{n-k}(o;q)$. If there exists $x_3' \in S_{n-k-1}(q) \cap \lk_X(P^k_q(c))$ such that $d_X(x_{1.5}',x_3')>1$ (note $S_{n-k-1}(q) \cap \lk_X(P^k_q(c))=B_{n-k}(o;q) \cap \lk_X(P^k_q(c))$ by Corollary \ref{cor:P_p^k(c) subset S_n-k+1(o)}), then we have $d_X(x_2',x_3') = 1$ by applying Lemma \ref{lem:interseciton of maximal simplices} to $x_2'$, which contradicts Lemma \ref{lem:regulating behavior 2} applied to $(w_2,x_1,x_{1.5}',x_2',x_3')$. Hence, for any $x_3' \in S_{n-k-1}(q) \cap \lk_X(P^k_q(c))$, we have $d_X(x_{1.5}',x_3') \le 1$. This implies $x_{1.5}' \in P^{k+1}_q(c)$ by Lemma \ref{lem:interseciton of maximal simplices}. Thus, we can set $x_2=x_{1.5}'$.

(I) When $x_1 \notin P^{k+1}_p(c)$, there exists $x_0 \in B_{n-k}(o;p) \cap \lk_X(P^k_p(c))$ such that $d_X(x_0,x_1) > 1$ by Lemma \ref{lem:interseciton of maximal simplices} and Corollary \ref{cor:P_p^k(c) subset S_n-k+1(o)}.

(I-i) When there exists $x_3 \in P^{k+1}_q(c)$ such that $d_X(x_1,x_3)>1$. For any $x' \in P^{k+1}_p(c)$, we have $d_X(x',x_2) \le 1$ by applying Lemma \ref{lem:3 pentagons on two floors} to $(v_1,v_2,w_1,w,w_2,x_0,x',x_1,x_2,x_3)$ (note $d_X(x_0,x')=d_X(x',x_1)=d_X(x_2,x_3)=1$). This implies $P^{k+1}_p(c) \subset \N_1(x_2)$. In particular, $(P^{k+1}_p(c),P^{k+1}_q(c))$ is type 5. (Note $P^{k+1}_q(c) \subset \N_1(x_2)$ by $x_2 \in P^{k+1}_q(c)$.)

Fix $y_1 \in S_{n-k-1}(o) \cap \lk_X(\{x_1,x_2\}\cup P^{k+1}_p(c))$, which is possible by $P^{k+1}_p(c) \subset \N_1(x_1)\cap \N_1(x_2)$ and Proposition \ref{prop:Prop 4.7 GP25}. By applying Lemma \ref{lem:basics of A_op B_op 1} to $x_1$, we have $y_1 \in A_{n-k-1}(o;q)$. This implies $y_1 \in B_{n-k-1}(o;p)$ by Lemma \ref{lem:adding o} (1). Hence, we have $P^{k+2}_p(c) \subset \N_1(y_1)$ by applying Lemma \ref{lem:interseciton of maximal simplices} to every 0-simplex of $P^{k+2}_p(c)$.

For any $y_2 \in P^{k+2}_q(c)$, we have $y_2 \in S_{n-k-1}(o) \cap \lk_X(x_2,x_3)$. Hence, we have $d_X(y_1,y_2)=1$ by applying Lemma \ref{lem:regulating behavior 1} to $(w_2,x_1,x_2,x_3,y_1,y_2)$. This implies $P^{k+2}_q(c) \subset \N_1(y_1)$.

If there exists $x'' \in P^{k+1}_p(c) \setminus \{x_2\}$, then by $d_X(x'',x_2)=1$, the pair $(P^{k+2}_p(c), P^{k+2}_q(c))$ is type 3 with $(x'',x_2,y_1)$.

If $P^{k+1}_p(c) =\{x_2\}$, then for any $y_0' \in P^{k+2}_p(c)$ and $y_2' \in P^{k+2}_q(c)$, we have $d_X(y_0',y_2') \le 1$ by applying Lemma \ref{lem:basics of A_op B_op 4} to $(x_2,y_0',y_1,y_2')$. Hence, $(P^{k+2}_p(c), P^{k+2}_q(c))$ is type 2 with $y_1$.

(I-ii) When $P^{k+1}_q(c) \subset \N_1(x_1)$. If there exist $x_{0.5}'' \in P^{k+1}_p(c)$ and $x_2'' \in P^{k+1}_q(c)$ such that $d_X(x_{0.5}'',x_2'')>1$, then by $d_X(x_0,x_{0.5}'')=_X(x_{0.5}'',x_1)=d_X(x_1,x_2'')=1$ and $x_2'' \in B_{n-k}(o;q)$, it contradicts Lemma \ref{lem:basics of A_op B_op 8} applied to $(v_1,v_2,w_1,w,w_2,x_0,x_{0.5}'',x_1,x_2'')$. Thus, for any $x_{0.5}'' \in P^{k+1}_p(c)$ and $x_2'' \in P^{k+1}_q(c)$, we have $d_X(x_{0.5}'',x_2'') \le 1$. Hence, $(P^{k+1}_p(c), P^{k+1}_q(c))$ is type 2 with $x_1$.

(II) When $x_1 \in P^{k+1}_p(c)$. The pair $(P^{k+1}_p(c),P^{k+1}_q(c))$ is type 5 with $(x_1,x_2)$.

Fix $y_1 \in S_{n-k-1}(o) \cap \lk_X(x_1,x_2)$. By applying Lemma \ref{lem:basics of A_op B_op 1} to $x_1$, we have $y_1 \in A_{n-k-1}(o;q)$. This implies $y_1 \in B_{n-k-1}(o;p)$ by Lemma \ref{lem:adding o} (1).

(II-i) When there exists $x_3 \in P^{k+1}_q(c)$ such that $d_X(x_1,x_3)>1$. Note $d_X(x_2,x_3)=1$. For any $y_2' \in P_q^{k+2}(c)$, we have $y_2' \in S_{n-k-1}(o) \cap \lk_X(x_2,x_3)$. Hence, by applying Lemma \ref{lem:regulating behavior 1} to $(w_2,x_1,x_2,x_3,y_1,y_2')$, we have $d_X(y_1,y_2')=1$ and $(x_2;w_2,x_1,y_1,y_2',x_3)$ is a 5-wheel.

Fix $y_2 \in P_q^{k+2}(c)$. For any $y_0' \in P_p^{k+2}(c)$, we have $y_0' \in S_{n-k-1}(o) \cap \lk_X(x_1)$ by $x_1 \in P_p^{k+1}(c)$. Hence, by applying Lemma \ref{lem:regulating behavior 5} to the 5-wheel $(x_2;w_2,x_1,y_1,y_2,x_3)$ and $y_0'$, we have $d_X(y_0',y_1) \le 1$. Thus, $(P_p^{k+2}(c),P_q^{k+2}(c))$ is type 3 with $(x_1,x_2,y_1)$.

(II-ii) When $P^{k+1}_q(c) \subset \N_1(x_1)$. If for any $x_0'' \in P^{k+1}_p(c)$ and $x_2'' \in P^{k+1}_q(c)$, we have $d_X(x_0'',x_2'') \le 1$, then $(P^{k+1}_p(c), P^{k+1}_q(c))$ is type 2 with $x_1$.

In the following, assume that there exists $x_0' \in P^{k+1}_p(c)$ and $x_2' \in P^{k+1}_q(c)$ such that $d_X(x_0',x_2') > 1$. Note $d_X(x_0',x_1)=d_X(x_1,x_2')=1$. Also, $x_2' \in B_{n-k}(o;q)$ by Corollary \ref{cor:P_p^k(c) subset S_n-k+1(o)}. By $w \in A_{n-k+1}(o;q)$ and Lemma \ref{lem:basics of A_op B_op 1}, we have $d_X(w,x_2')>1$. This implies $d_X(w_1,x_2')>1$ by applying Lemma \ref{lem:4-cycle in 5 large graph} (2) to $(w_1,w,w_2,x_2')$. We also have $d_X(w,x_0')>1$. Indeed, if $d_X(w,x_0')=1$, then by applying Lemma \ref{lem:basics of A_op B_op 6} to $(v_1,v_2,w_1,w,w_2,x_0')$, we have $d_X(x_0',w_2)=1$, which contradicts Lemma \ref{lem:basics of A_op B_op 4} applied to $(w_2,x_0',x_1,x_2')$ by $d_X(x_0',x_2')>1$. Hence, we also have $d_X(w_2,x_0')>1$ by applying Lemma \ref{lem:4-cycle in 5 large graph} (2) to $(x_0',w_1,w,w_2)$.

We have
\begin{align}\label{eq:S_{n-k-1}(o) cap lk(x_0',x_1,x_2') = emptyset}
    S_{n-k-1}(o) \cap \lk_X(x_0',x_1,x_2') = \emptyset.
\end{align}
Indeed, if there exists $y' \in S_{n-k-1}(o) \cap \lk_X(x_0',x_1,x_2')$, then the pair $(w;w_1,v_1,v_2,w_2,x_1)$ and $(x_1;w_1,x_0',y',x_2',w_2,w)$ is a planar $(5,6)$-dwheel, which contradicts Lemma \ref{lem:dwheel vertically short}. 

Define $\mathcal{A}$ by
\begin{align*}
    \mathcal{A}=\{x' \in P^{k+1}_q(c) \mid d_X(x_0',x') \le 1\}.
\end{align*}

We will show $\mathcal{A}=\emptyset$. Suppose for contradiction that there exists $x' \in \mathcal{A}$. Note $d_X(x_0',x')=d_X(x',x_2')=1$ and $x' \in B_{n-k}(o;q) \cap \lk_X(w_2)$. By applying Lemma \ref{lem:4-cycle in 5 large graph} (1) to $(x_0',x_1,x_2',x')$, we have $d_X(x_1,x') \le 1$. By $x_1 \in A_{n-k}(o;q)$ and $x' \in B_{n-k}(o;q)$, we have $x_1 \neq x'$, hence $d_X(x_1,x') = 1$. By $w \in A_{n-k+1}(o;q)$ and Lemma \ref{lem:basics of A_op B_op 1}, we have $d_X(w,x')>1$. This also implies $d_X(w_1,x')>1$ by applying Lemma \ref{lem:4-cycle in 5 large graph} (2) to $(w_1,w,w_2,x')$. Hence, the pair $(w;w_1,v_1,v_2,w_2,x_1)$ and $(x_1;w_1,x_0',x',w_2,w)$ is a $(5,5)$-dwheel. By 7-location of $X$, all of $v_1,v_2,w_1,w,w_2,x_0',x_1,x'$ have a common neighbor $\widetilde{w} \in X^{(0)}$. By $v_1 \in S_{n-k+2}(o)$ and $x_0' \in S_{n-k}(o)$, we have $\widetilde{w} \in S_{n-k+1}(o)$. By $d_X(w_1,\widetilde{w})\le 1$ and $d_X(w_1,w_2)>1$, we have $\widetilde{w} \neq w_2$, hence $d_X(\widetilde{w},w_2)=1$. Note $x_0',x_1 \in S_{n-k}(o)\cap \lk_X(\widetilde{w})$. By applying Lemma \ref{lem:basics of A_op B_op 6} to $(\widetilde{w},w_2,x_0',x_1,x_2')$, there exists $y' \in S_{n-k-1}(o) \cap \lk_X(x_0',x_1,x_2')$, which contradicts $S_{n-k-1}(o) \cap \lk_X(x_0',x_1,x_2') = \emptyset$. Thus, we have $\mathcal{A}=\emptyset$.

Next, we will show the following claim;
\begin{align}\label{eq:fellow travel II (3) 1}
    \text{for any $y_1 \in P^{k+2}_p(c)$, there exists $y_2 \in P_o(\{x_1\}\cup P^{k+1}_q(c))$ such that $d_X(y_1,y_2)=1$.}
\end{align}

Let $y_1 \in P^{k+2}_p(c)$ and fix $y_2' \in P_o(\{x_1\}\cup P^{k+1}_q(c))$. Note $y_1 \in S_{n-k-1}(o) \cap \lk_X(x_0',x_1)$ and $y_2' \in S_{n-k-1}(o) \cap \lk_X(x_1,x_2')$ by the assumption $x_1 \in P^{k+1}_p(c)$ of case (II). Also, $y_1 \neq y_2'$ by \eqref{eq:S_{n-k-1}(o) cap lk(x_0',x_1,x_2') = emptyset}.

If $d_X(y_1,y_2') \le 1$, then we have $d_X(y_1,y_2')=1$ by $y_1 \neq y_2'$, hence we can set $y_2=y_2'$.

Assume $d_X(y_1,y_2') > 1$ in the following. Fix $y_{1.5} \in P_o(x_1)$. By applying Lemma \ref{lem:interseciton of maximal simplices} to $y_{1.5}$, we have $d_X(y_1,y_{1.5})=d_X(y_{1.5},y_2')=1$. By applying Lemma \ref{lem:basics of A_op B_op 1} to $x_1$, we have $\{y_1,y_{1.5},y_2'\} \subset A_{n-k-1}(o;q)$. By $y_2' \in A_{n-k-1}(o;q) \cap \lk_X(P^{k+1}_q(c))$ and by the same argument as showing the existence of $x_2$, we can see that there exists $y_3 \in P^{k+2}_q(c)$ such that $d_X(y_2',y_3)=1$. Note $y_3 \in B_{n-k-1}(o;q)$. Hence, by $x_1 \in A_{n-k}(o;q)$ and Lemma \ref{lem:basics of A_op B_op 1}, we have $d_X(x_1,y_3)>1$. Also, $y_{1.5} \neq y_3$ by $y_{1.5} \in A_{n-k-1}(o;q)$ and $y_3 \in B_{n-k-1}(o;q)$. By applying Lemma \ref{lem:basics of A_op B_op 9} to $(x_1,x_2',y_1,y_{1.5},y_2',y_3)$, we have $d_X(y_{1.5},y_3) \le 1$, hence $d_X(y_{1.5},y_3) = 1$ by $y_{1.5} \neq y_3$. By applying Lemma \ref{lem:4-cycle in 5 large graph} (1) to $(x_1,x_2',y_3,y_{1.5})$, we have $d_X(x_2',y_{1.5})=1$.

Note that $y_{1.5}$ was taken independently of $x_2'$. Hence, for any $\widetilde{x}_2 \in P^{k+1}_q(c)$ with $d_X(x_0',\widetilde{x}_2)>1$, we can argue in the same way as above and show $d_X(\widetilde{x}_2,y_{1.5})=1$. By this and $\mathcal{A}=\emptyset$, we have $y_{1.5} \in S_{n-k-1}(o) \cap \lk_X(\{x_1\} \cup P^{k+1}_q(c))$. 

For any $y'' \in S_{n-k-1}(o) \cap \lk_X(\{x_1\} \cup P^{k+1}_q(c))$, we have $d_X(y_{1.5},y'') \le 1$. Indeed, if there exists $y'' \in S_{n-k-1}(o) \cap \lk_X(\{x_1\} \cup P^{k+1}_q(c))$ such that $d_X(y_{1.5},y'') > 1$, then we have $d_X(y_2',y'')=1$ by applying Lemma \ref{lem:interseciton of maximal simplices} to $y_2'$, which contradicts Lemma \ref{lem:regulating behavior 2} applied to $(x_1,y_1,y_{1.5},y_2',y'')$. Hence, we have $y_{1.5} \in P_o(\{x_1\} \cup P^{k+1}_q(c))$ by Lemma \ref{lem:regulating behavior 2}. Thus, we can set $y_2=y_{1.5}$. This finishes the proof of claim \eqref{eq:fellow travel II (3) 1}.

Note that $P_o(\{x_1\} \cup P^{k+1}_q(c))$ is a simplex. By claim \eqref{eq:fellow travel II (3) 1} and Lemma \ref{lem:find a common neighbor}, there exists $y \in P_o(\{x_1\} \cup P^{k+1}_q(c))$ such that $P^{k+2}_p(c) \subset \N_1(y)$. By applying Lemma \ref{lem:basics of A_op B_op 1} to $x_1$, we have $y \in A_{n-k-1}(o;q)$.

If $P^{k+2}_q(c) \subset \N_1(y)$, then $(P^{k+2}_p(c), P^{k+2}_q(c))$ is type 3 with $(x_1,x_2',y)$.

If there exists $\widetilde{y} \in P^{k+2}_q(c)$ such that $d_X(y,\widetilde{y})>1$, then $(P^{k+2}_p(c), P^{k+2}_q(c))$ is type $4_p$ with $(x_1,x_2',y,\widetilde{y})$.
\end{proof}

\begin{lem}\label{lem:fellow travel II type 4}
    If the pair $(P^k_p(c), P^k_q(c))$ is type $4_p$ or $4_q$, then $(P^{k+1}_p(c), P^{k+1}_q(c))$ is type 2 or 3.
\end{lem}

\begin{proof}
We'll only show the case of type $4_p$. Note $w_1,w_2 \in S_{n-k+1}(o) \cap \lk_X(P^{k-1}_q(c))$. Take $w_{1.5} \in P_o(P^{k-1}_q(c))$, then we have $d_X(w_1,w_{1.5})=d_X(w_{1.5},w_2)=1$ by applying Lemma \ref{lem:interseciton of maximal simplices} to $w_{1.5}$. Note $w_{1.5} \in S_{n-k+1}(o) \cap \lk_X(P^{k-1}_q(c))$.

We show $w_{1.5} \in P^k_q(c)$. Note $w_2 \in B_{n-k+1}(o;q)$ by Corollary \ref{cor:P_p^k(c) subset S_n-k+1(o)}. This implies $w_{1.5} \in B_{n-k+1}(o;q)$. Indeed, if $w_{1.5} \notin B_{n-k+1}(o;q)$, then we have $w_{1.5} \in A_{n-k+1}(o;q)$, which contradicts $d_X(w_1,w_2)>1$ by applying Lemma \ref{lem:basics of A_op B_op 4} to $(v_2,w_1,w_{1.5},w_2)$. For any $w' \in S_{n-k+1}(o) \cap \lk_X(P^{k-1}_q(c))$, we have $\{w_1,w_{1.5},w_2,w'\} \subset S_{n-k+1}(o) \cap \lk_X(v_2)$ by $v_2 \in P^{k-1}_q(c)$. Hence, by $d_X(w_1,w_2)>1$ and by applying Lemma \ref{lem:regulating behavior 2} to $(v_2,w_1,w_{1.5},w_2,w')$, we have $d_X(w_{1.5},w') \le 1$. Since we have $S_{n-k}(q) \cap \lk_X(P^{k-1}_q(c)) \subset S_{n-k+1}(o) \cap \lk_X(P^{k-1}_q(c))$ by Corollary \ref{cor:P_p^k(c) subset S_n-k+1(o)}, this implies $w_{1.5} \in P^k_q(c)$ by Lemma \ref{lem:interseciton of maximal simplices}. 

(I) When $P^k_p(c) \subset \N_1(w_{1.5})$. Fix $x_1 \in S_{n-k}(o) \cap\lk_X(\{w_1,w_{1.5}\}\cup P^k_p(c))$, which is possible by $P^k_p(c) \subset \N_1(w_1) \cap \N_1(w_{1.5})$ and Proposition \ref{prop:Prop 4.7 GP25}. By applying Lemma \ref{lem:basics of A_op B_op 1} to $w_1$, we have $x_1 \in A_{n-k}(o;q)$. This implies $x_1 \in B_{n-k}(o;p) \cap  \lk_X(P^k_p(c))$ by Lemma \ref{lem:adding o} (1). Hence, we have $P_p^{k+1}(c) \subset \N_1(x_1)$ by applying Lemma \ref{lem:interseciton of maximal simplices} to every 0-simplex of $P_p^{k+1}(c)$.

Given $x_2' \in P_q^{k+1}(c)$, we have $x_2' \in S_{n-k}(o) \cap \lk_X(w_{1.5},w_2)$. Hence, by applying Lemma \ref{lem:regulating behavior 1} to $(v_2,w_1,w_{1.5},w_2,x_1,x_2')$, we have $d_X(x_1,x_2') = 1$. This implies $P_q^{k+1}(c) \subset \N_1(x_1)$.

If $P_p^k(c)=\{w_{1.5}\}$, then for any $x' \in P_p^{k+1}(c)$, we have $d_X(x',x_2') \le 1$ by applying Lemma \ref{lem:basics of A_op B_op 4} to and $(w_{1.5},x',x_1,x_2')$. Hence, $(P_p^{k+1}(c),P_q^{k+1}(c))$ is type 2 with $x_1$, since $x'$ and $x_2'$ are arbitrary.

If there exists $w \in P_p^k(c)\setminus\{w_{1.5}\}$, then by $d_X(w,w_{1.5})=1$, $(P_p^{k+1}(c),P_q^{k+1}(c))$ is type 3 with $(w,w_{1.5},x_1)$.

(II) When $P^k_p(c) \setminus \N_1(w_{1.5}) \neq \emptyset$. Fix $x_1 \in P^{k+1}_q(c)$. Note $x_1 \in B_{n-k}(o;q) \cap \lk_X(w_{1.5},w_2)$ by Corollary \ref{cor:P_p^k(c) subset S_n-k+1(o)}.

For each $w_0' \in P^k_p(c) \setminus \N_1(w_{1.5})$, there exists $x_{w_0'} \in S_{n-k}(o) \cap \lk_X(w_0',w_1,w_{1.5})$ such that $d_X(x_{w_0'},x_1)=1$ by applying Lemma \ref{lem:regulating behavior 4} to $(v_1,v_2,w_0',w_1,w_{1.5},w_2,x_1)$. Note $d_X(w_1,x_1) > 1$ by applying Lemma \ref{lem:regulating behavior 1} to $(v_2,w_1,w_{1.5},w_2,x_{w_0'},x_1)$. For any $w_0',w_0''\in P^k_p(c) \setminus \N_1(w_{1.5})$, we have $d_X(x_{w_0'}, x_{w_0''}) \le 1$ by $d_X(w_1,x_1) > 1$ and by applying Lemma \ref{lem:4-cycle in 5 large graph} (1) to $(w_1,x_{w_0'}, x_1, x_{w_0''})$. Hence, by Lemma \ref{lem:find a common neighbor}, there exists $x_0 \in S_{n-k}(o) \cap \lk_X(P^k_p(c) \setminus \N_1(w_{1.5})) \cap \lk_X(w_1,w_{1.5})$ such that $d_X(x_0,x_1)=1$. 

Fix $w_0 \in P^k_p(c) \setminus \N_1(w_{1.5})$. For any $w'' \in P^k_p(c) \cap \N_1(w_{1.5})$, we have $d_X(w_0,w'')=d_X(w'',w_{1.5})=1$. Hence, we have $d_X(w'',x_0) = 1$ by $d_X(w_0,w_{1.5})>1$ and by applying Lemma \ref{lem:4-cycle in 5 large graph} (1) to $(w_0,w'',w_{1.5},x_0)$. This implies $x_0 \in \lk_X(P^k_p(c))$. By applying Lemma \ref{lem:basics of A_op B_op 1} to $w_1$, we also have $x_0 \in A_{n-k}(o;q)$. This implies $x_0 \in B_{n-k}(o;p)$ by Lemma \ref{lem:adding o} (1). Hence, we have $P^{k+1}_p(c) \subset \N_1(x_0)$ by applying Lemma \ref{lem:interseciton of maximal simplices} to every 0-simplex of $P^k_p(c)$.

For any $x'' \in  P^{k+1}_q(c)$, we have $x'' \in S_{n-k}(o) \cap \lk_X(w_{1.5},w_2)$. Note $x_0 \in S_{n-k}(o) \cap \lk_X(w_1,w_{1.5})$. Hence, we have $d_X(x_0,x'')=1$ by applying Lemma \ref{lem:regulating behavior 1} to $(v_2,w_1,w_{1.5},w_2,x_0,x'')$. This implies $P^{k+1}_q(c) \subset \N_1(x_0)$.

Suppose for contradiction that there exist $x_{-1} \in P^{k+1}_p(c)$ and $x_1' \in P^{k+1}_q(c)$ such that $d_X(x_{-1},x_1')>1$. Since the pair $(w_1;v_2,v_1,w_0,x_0,w_{1.5})$ and $(w_{1.5};v_2,w_2,x_1',x_0,w_1)$ is a $(5,5)$-dwheel by Lemma \ref{lem:n-gon in 3 floors}, all of $v_1,v_2,w_0,w_1,w_{1.5},w_2,x_0,x_1'$ have a common neighbor $\widetilde{w} \in X^{(0)}$. We have $\widetilde{w} \in S_{n-k+1}(o)$ by $v_1 \in S_{n-k+2}(o)$ and $x_0 \in S_{n-k}(o)$. Also, by $d_X(\widetilde{w},w_{1.5}) \le 1$ and $d_X(w_0,w_{1.5})>1$, we have $w_0 \neq \widetilde{w}$, hence $d_X(w_0,\widetilde{w}) = 1$. By applying Lemma \ref{lem:basics of A_op B_op 6} to $(w_0,\widetilde{w},x_{-1},x_0,x_1')$, there exists $y \in S_{n-k-1}(o) \cap \lk_X(x_{-1},x_0,x_1')$.

If $d_X(x_{-1},w_1)=1$, then the pair $(w_{1.5};w_1,v_2,w_2,x_1',x_0)$ and $(x_0;w_1,x_{-1},y,x_1',w_{1.5})$ is a $(5,5)$-dwheel by Lemma \ref{lem:n-gon in 3 floors}, which contradicts Lemma \ref{lem:dwheel vertically short}.

If $d_X(x_{-1},w_1)>1$, then we also have $d_X(x_{-1},w_{1.5})>1$ by applying Lemma \ref{lem:4-cycle in 5 large graph} (2) to $(x_{-1},w_0,w_1,w_{1.5})$. Note $d_X(w_0,x_1')>1$ by applying Lemma \ref{lem:4-cycle in 5 large graph} (2) to $(w_0,w_1,w_{1.5},x_1')$. Hence, the pair $(w_{1.5};w_1,v_2,w_2,x_1',x_0)$ and $(x_0;w_1,w_0,x_{-1},y,x_1',w_{1.5})$ is a planar $(5,6)$-dwheel, which contradicts Lemma \ref{lem:dwheel vertically short}.

Thus, $\{x_0\} \cup P^{k+1}_p(c) \cup P^{k+1}_q(c)$ spans a simplex. Hence, $(P^{k+1}_p(c), P^{k+1}_q(c))$ is type 2 with $x_0$.
\end{proof}

\begin{proof}[\textbf{Proof of Proposition \ref{prop:fellow travel backward}}]
    When $d_X(c,p)=d_X(c,q)$, the statement follows by Proposition \ref{prop:fellow travel II}. When $d_X(c,p) \neq d_X(c,q)$, we may assume $d_X(c,q)=n$ and $d_X(c,p)=n-1$, where $n \in \NN$, without loss of generality by $d_X(p,q)=1$. Define a simplicial complex $\widetilde{X}$ by adding a new vertex $o'$ to $X$ such that $\lk_X(o')=\{p,q\}$ and by taking the flag completion. The complex $\widetilde{X}$ is finite dimensional and 7-located 5-systolic by Corollary \ref{cor:equiv condition of 7-loc 5-sys}. We have $d_{\widetilde{X}}(c,q)=d_{\widetilde{X}}(c,o')=n$. Also, every geodesic path in $\widetilde{X}$ from $c$ to $o'$ passes through $p$. Hence, $P
    _p^k(c) = P_{o'}^k(c)$ for any $k \in \NNo$ with $k \le n-1$. Thus, the statement follows by applying Proposition \ref{prop:fellow travel II} to $q$ and $o'$.
\end{proof}

\section{Proof of Theorem \ref{thm:intro main}}\label{sec:proof of main theorem}

In this section, we will prove the main theorem of this paper and its corollaries. We are done on the part of 7-located 5-systolic complexes and left to prove the following slight variant of \cite[Proposition 7.1]{Swi06} in Proposition \ref{prop:regular path system}, where we prove that a set of paths in Definition \ref{def:P_R} is regular. This variant might be useful in proving regularity in future (see Remark \ref{rem:how different from Swi06}). See Section \ref{subsec:Biautomaticity} for relevant terminologies.

\begin{defn}\label{def:P_R}
    Let a group $G$ act on a graph $X$. For each $k \in \NNo$, we denote by $\P_k$ the set of all paths in $X$ of length $k$. $G$ acts naturally on $\P_k$. For $k_0 \in \NNo$ and $R \subset \P_{k_0}/G$, we define $\P_R$ to be the set of all paths $\gamma$ in $X$ that satisfies (1) or (2) below; 
    \begin{itemize}
        \item[(1)]
        $|\gamma| \ge k_0$ and for any subpath $\beta$ of $\gamma$ with $|\beta|=k_0$, we have $[\beta] \in R$.
        \item[(2)] 
        $|\gamma|<k_0$.
    \end{itemize}
    Moreover, for $v_0 \in X^{(0)}$, we define $\P_R(v_o) = \{\gamma \in \P_R \mid \gamma_-,\gamma_+ \in Gv_0\}$.
\end{defn}

\begin{rem}\label{rem:how different from Swi06}
    The difference between $\P_R$ in Definition \ref{def:P_R} and in \cite[Section 7]{Swi06} is that we omit the extendability requirement in the second condition of \cite[Section 7]{Swi06}. This change makes it easier to construct a transitive path system even when $k$ is large (see \cite[Section 1]{Swi06} for relevant terminologies).
\end{rem}

\begin{prop}\label{prop:regular path system}
    Let a group $G$ act on a graph $X$ geometrically (i.e. properly discontinuously and cocompactly). Then, for any $k \in \NN$ and $R \subset \P_k/G$, $\P_R$ is regular. Moreover, for any $v_0 \in X^{(0)}$, $\P_R(v_0)$ is regular.
\end{prop}

\begin{proof}
    Define an automaton $\mathcal{M}=(M,m,S_0,S_\Omega)$ over $(G,X)$ as follows. Define $\widetilde{R}$ and $Q$ by
    \begin{align*}
        \widetilde{R} &= \{\gamma \in \P_k \mid [\gamma] \in R\}, \\
        Q &= \{\beta \mid \text{$\exists\,\gamma\in \widetilde{R}$, $\beta$ is an initial subpath of $\gamma$ with $|\beta| < k$}\}.
    \end{align*}
    Define $M^{(0)} = X^{(0)} \sqcup \widetilde{R} \sqcup Q \sqcup \bigsqcup_{i = 1}^{k-1}\P_i$, $S_0 = X^{(0)}$, and $S_\Omega = \widetilde{R} \sqcup \bigsqcup_{i = 1}^{k-1}\P_i$. (Note when $k=1$, $\bigsqcup_{i = 1}^{k-1}\P_i = \emptyset$.)

    Define the set of directed edges of $M$ to be consisting of the following 5 parts. First, for any $v \in X^{(0)}$ and any $e \in \widetilde{R} \sqcup Q \sqcup \bigsqcup_{i = 1}^{k-1}\P_i$ with $|e|=1$ and $v=e_-$, take the directed edge $(v,e)$ from $v$ to $e$. Second, for any $\gamma \in \bigsqcup_{i = 1}^{k-1}\P_i$ with $|\gamma|\ge 2$, express $\gamma$ as $\gamma = \gamma'e$, where $e$ is the final edge of $\gamma$ (i.e. $e_+= \gamma_+$) and we can choose $\gamma' \in \bigsqcup_{i = 1}^{k-1}\P_i$, and take the directed edge $(\gamma',\gamma)$ from $\gamma'$ to $\gamma$. Third, for any $\gamma \in Q$ with $|\gamma|\ge 2$, express $\gamma$ as $\gamma = \gamma'e$, where $e$ is the final edge of $\gamma$ and we can choose $\gamma' \in Q$, and take the directed edge $(\gamma',\gamma)$ from $\gamma'$ to $\gamma$. Fourth, for any $\gamma \in \widetilde{R}$, express $\gamma$ as $\gamma = \gamma'e$, where $e$ is the final edge of $\gamma$ and we can choose $\gamma' \in Q$, and take the directed edge $(\gamma',\gamma)$ from $\gamma'$ to $\gamma$. (The fourth part is empty when $k=1$.) Finally, for any $\gamma \in \P_R$ with $|\gamma|=k+1$, express $\gamma$ as $\gamma = e_1\gamma'e_2$, where $e_1$ and $e_2$ are the first and final edges of $\gamma$ respectively and we can choose $e_1\gamma', \gamma'e_2 \in \widetilde{R}$, and take the directed edge $(e_1\gamma', \gamma'e_2)$ from $e_1\gamma'$ to $\gamma'e_2$. (When $k=1$, $\gamma'$ is a null path.)

    Define a map $m \colon M \to X$ by $m(v)=v$ for any $v \in X^{(0)}$ and $m(\gamma)=\gamma_+$ for any $\gamma \in \widetilde{R} \sqcup Q \sqcup \bigsqcup_{i = 1}^{k-1}\P_i$. We can naturally extend $m$ to edges by defining $m((v,e))=e$, $m((\gamma',\gamma'e))=e$, and $m((e_1\gamma', \gamma'e_2))=e_2$.

    It's straightforward to see that $G$ acts on $M$, $m$ is $G$-equivariant, and we have $\P_R = P(\mathcal{M})$. Note that $X$ is locally finite since the action $G \act X$ is geometric. Hence, $m$ is finite-to-1. Thus, $\P_R$ is regular.

    To show that $\P_R(v_0)$ is regular for any $v_0 \in X^{(0)}$, define $S_0(v_0)=S_0 \cap m^{-1}(G v_0)\,(= G v_0)$ and $S_\Omega(v_0) = S_\Omega \cap m^{-1}(G v_0)$. We can see that $\P_R(v_0)$ is regular by the automaton $(M,m,S_0(v_0),S_\Omega(v_0))$.
\end{proof}

\begin{thm}[Theorem {\ref{thm:intro main}}]\label{thm:main}
    Every group that acts geometrically on a 7-located 5-systolic simplicial complex is biautomatic.
\end{thm}

\begin{proof}
    Let a group $G$ act on a 7-located 5-systolic simplicial complex $X$ geometrically (i.e. properly discontinuously and cocompactly). Let $Y$ be the nebular graph of $X$ (see Definition \ref{def:nebular graph}). The group $G$ acts on $Y$ naturally, and the action $G \act Y$ is geometric by Lemma \ref{lem:nebular graph} (3).
    
    Let $\P_3$ be as in Definition \ref{def:P_R} for $G \act Y$. Define $\widetilde{R} \subset \P_3$ to be the set of all path $(\alpha_0,\cdots,\alpha_3)$ in $Y$ that satisfy Property (L) (see Definition \ref{def:Property (L)}). The set $\widetilde{R}$ is $G$-invariant. Define $R$ by $R = \widetilde{R} / G$. Fix $v_0 \in X^{(0)}$, where we consider $v_0 \in X^{(0)} \subset Y^{(0)}$ by $\iota$ (see Remark \ref{rem:embed into nebular graph}), and let $\P_R(v_0)$ be as in Definition \ref{def:P_R}. Note that $\P_R(v_0)$ is $G$-invariant.

    By Proposition \ref{prop:regular path system}, $\P_R(v_0)$ is regular. By Lemma \ref{lem:proj is admissible}, $\P_R(v_0)$ satisfies the condition (1) of Theorem \ref{thm:Thm1.1 Swi06}. By Lemma \ref{lem:nebular graph} (1), Lemma \ref{lem:directed admissible seq. is proj.}, Proposition \ref{prop:fellow travel forward}, and Proposition \ref{prop:fellow travel backward}, $\P_R(v_0)$ satisfies the conditions (2) and (3) of Theorem \ref{thm:Thm1.1 Swi06}. Thus, $G$ is biautomatic by Theorem \ref{thm:Thm1.1 Swi06}.
\end{proof}

\begin{proof}[\textbf{Proof of Corollary \ref{cor:intro main}}]
    This is all known properties of biautomatic groups. (1) follows from \cite[Theorem 4.8 (1)]{BD19}. (2) and (3) follow from \cite[Main Theorem I, Proposition 3.5]{Eng18}. (4) follows from \cite{GS91b}. (5), (6), (7), and (8) follow from \cite{GS91a}. (9) follows from \cite{Val23}.
\end{proof}

A \emph{CAT(0) triangle-pentagon complex} is a 2-dimensional polyhedral complex with the piecewise Euclidean metric such that every 2-cell is either an equilateral Euclidean triangle of side length 1 or a regular Euclidean pentagon of side length 1 and the induced length metric is CAT(0).

\begin{proof}[\textbf{Proof of Corollary \ref{cor:CAT(0) triangle-pentagon}}]
    This follows from Theorem \ref{thm:intro main} and the result in \cite{Laz26} that every group acting geometrically on a CAT(0) triangle-pentagon complex is 7-located 5-systolic.
\end{proof}

\bibliography{main.bib}
\bibliographystyle{amsalpha}

\vspace{5mm}

\noindent  970 Evans Hall, Department of Mathematics, University of California, Berkeley, CA 94720,
USA.

\noindent E-mail: \emph{koichi.oyakawa@berkeley.edu}
\end{document}